\documentclass{amsart}
\usepackage{mathrsfs}
\usepackage{amssymb,latexsym,amsmath,amsthm,enumitem,mathrsfs}
\usepackage{hyperref}
\usepackage{color}
\usepackage{enumitem}
\usepackage{stmaryrd}
\usepackage{comment}
\usepackage{mathrsfs}
\usepackage{lineno}
\usepackage{bbm}

\usepackage{pgfplots}
\usepackage{graphicx}
\usetikzlibrary{math}

\usepackage{scalerel,stackengine}
\usepackage{tikz}

\usepackage{ esint }% 
\usepackage{graphicx}
\usepackage{amssymb}
\newtheorem{theorem}{Theorem}
\newtheorem{lemma}[theorem]{Lemma}
\newtheorem{proposition}[theorem]{Proposition}

\newtheorem{definition}[theorem]{Definition}
\newtheorem{claim}[theorem]{Claim}

\newtheorem{corollary}[theorem]{Corollary}

\newtheorem{conjecture}[theorem]{Conjecture}

\theoremstyle{definition}

\newtheorem{remark}[theorem]{Remark}

\newcommand{\cD}{\mathcal{D}}
\newcommand{\cE}{\mathcal{E}}

\newcommand{\cS}{\mathcal{S}}

\newcommand{\cT}{\mathcal{T}}

\newcommand{\cQ}{\mathcal{Q}}

\newcommand{\cP}{\mathcal{P}}
\newcommand{\bbA}{\mathbb A}

\newcommand{\Z}{\mathbb Z}

\newcommand{\N}{\mathbb N}
\newcommand{\Rat}{\mathrm{Rat}}
\newcommand{\T}{\mathbb T}

\newcommand{\LL}{\mathbb{L}}

\renewcommand{\S}{\mathbb S}

\newcommand{\mc}{\mathcal}

\def\bp{\mathbf p}

\def\set4{\mathcal I}
\def\tup14{(1,2,3,4)}

\def\eps{\varepsilon}

\newcommand{\bT}{\mathbf{T}}

\newtheorem*{comm*}{Comment}
\newtheorem*{lemma*}{Lemma}

\newcommand{\supp}{\mathrm{supp}\,}

\newcommand{\Span}{\mathrm{span}\,}

\newcommand{\R}{\mathbb{R}}

\newcommand{\de}{\delta} 
\pgfplotsset{compat=1.18}

\newcommand{\dist}{\textup{dist}}

\renewcommand{\large}{\text{large}}

\begin{document}

\begin{abstract}
In 2022, Orponen, Shmerkin, and Wang utilized an $\epsilon$-improvement on Furstenberg set estimates to obtain radial projection estimates in $\R^n$. With the resolution of the Furstenberg set problem in $\R^2$ due to Orponen--Shmerkin and Ren--Wang, we obtain the following. Given $X,Y\subset \R^n$ are Borel sets such that $X$ is not contained in an $m$-plane with $\dim X>m-1$, 
\[
\sup_{x\in X} \dim (\pi_x(Y)) \geq \min\left\{\dim Y, \frac{ \dim X + \dim Y}{2}, m\right\}.
\]
Moreover, given $K\subset \R^n$ Borel and $\Lambda \subset \mathbb{S}^{n-1}$ Borel such that $\Lambda$ is contained in an $(m+1)$-dimensional subspace and supports Frostman measures which are quantitatively nonconcentrated near $m$-dimensional subspaces, we prove 
\[
\sup_{\theta \in \Lambda} \dim P_\theta(K) \geq \min\left\{\dim K, \min_{0\leq k \leq m} \frac{(m-k)\dim K + \max\{\dim \Lambda,k\}}{m+1-k}, m\right\}
\]
where $P_\theta$ is orthogonal projection onto the $(n-1)$-dimensional subspace $\theta^\perp.$ Such estimates were considered by Bourgain for projections onto lines, and by He for projections onto higher codimensional subspaces; our results are a sharp version of He's result for projections onto codimension 1 subspaces. Iterating this estimate, we also obtain lower bounds for projections onto subspaces of higher codimension spanned by directions in $\Lambda$, with an explicit exponent; the key additional input is a radial projection estimate on the sphere.
\end{abstract}

\title[Sharp Radial and Bourgain-type Projection Estimates]{Sharp Higher Dimensional Radial and Bourgain-type Projection Estimates}
\author{Paige Bright}
\author{Kevin Ren}
\author{Hong Wang}
\date{}


\maketitle

\setcounter{tocdepth}{2}

\tableofcontents

\section{Introduction}

\subsection{Radial Projections} \label{sec:intro-radial}

Given $x\in \R^n$, define the radial projection onto $x$ via
\begin{align*}
\pi_x: ~& \R^n \setminus \{x\} \to \mathbb{S}^{n-1} \\
&\pi_x(y) = \frac{y-x}{|y-x|}.
\end{align*}
The study of radial projections has been rapidly developing over the past five years, with connections to a number of problems at the intersection of harmonic analysis and fractal geometry. 

One such problem is known as the $(s,t)$-Furstenberg set problem: a fractal analogue of the Kakeya conjecture. Fixing $s\in [0,1]$ and $t\in [0,2]$, we say a Borel set $F_{s,t}\subset \R^2$ is an $(s,t)$-Furstenberg set if there exists a set of affine lines $\mathcal L$ with $\dim \mathcal L \geq t$ and $\dim (F_{s,t}\cap \ell) \geq s$ for all $\ell \in \mathcal L$. Note that there are a number of equivalent ways to define the Hausdorff dimension of a set of affine lines, e.g. via point-line duality or by using the metric space structure of the set of affine lines in Euclidean space (see \cite[Section 3.16]{mattila_1995}). 

The Furstenberg set problem seeks to find sharp lower bounds to $\dim F_{s,t}$ for all $s,t$.  Orponen--Shmerkin and Ren--Wang resolved the Furstenberg set problem in the plane \cite{orponen2023projections,KWFurstenberg}, showing the sharp bound:
\[
\dim F_{s,t} \geq \min\left\{s + t, \frac{3s+t}{2}, s+1\right\}.
\]
For a thorough survey of the Furstenberg set problem, see \cite{KWFurstenberg}.

Our first main result utilizes the resolution of the $(s,t)$-Furstenberg set problem to obtain improved bounds for radial projections:

\begin{theorem}\label{thm:sharp radial 2D}
    Let $X, Y\subset \R^2$ be Borel sets with $\dim X>0$ and if $X$ is contained in a line $\ell$, $\dim (Y \setminus \ell) = \dim Y.$ Then,
    \begin{equation*}
        \sup_{x\in X} \dim \pi_x(Y) \geq \min\left\{\dim Y, \frac{\dim X + \dim Y}{2},  1\right\}.
    \end{equation*}
\end{theorem}

Theorem \ref{thm:sharp radial 2D} was recently and independently obtained by Cs\"ornyei--Stull \cite{csornyei2025improvedboundsradialprojections} using Kolmogorov complexity as well as the resolution of the $(s,t)$-Furstenberg set problem in the plane. We, on the other hand, follow a thin tubes approach which allows us to obtain higher dimensional radial projection results (Theorem \ref{thm:intro radial nD}). Radial projection estimates in higher dimensions have been considered in \cite{BrightFuRen, orponen2022kaufman,KevinRadialProj}. Using Theorem \ref{thm:sharp radial 2D}, we obtain:

\begin{theorem}\label{thm:intro radial nD}
    Let $1\leq m \leq n-1$ and let $X,Y \subset\R^n$ be Borel sets such that $\dim X,\dim Y>m-1$, and if $X$ is contained in an $m$-plane $P$, $\dim (Y\setminus P ) = \dim Y$. Then,
    \begin{equation} \label{eqn:introradial}
    \sup_{x\in X} \dim \pi_x(Y\setminus \{x\}) \geq \min \left\{\dim Y, \frac{\dim X + \dim Y}{2}, m\right\}.
    \end{equation}
\end{theorem}
(A result with similar numerology except for the setting of orthogonal projections has been proved by \cite{cholak2026}; see the next section for more details.)
Note that as an immediate corollary, one can drop the assumption on the size of $\dim X, \dim Y$. In particular, suppose $X,Y\subset \R^n$ Borel with $\dim X>0$ such that if $X$ is contained in an $m$-plane $P$ $\dim (Y\setminus P ) = \dim Y$.  Then,
    \begin{equation}\label{eqn:intro radial nD-general}
    \sup_{x\in X} \dim \pi_x(Y\setminus \{x\}) \geq \min\left\{\dim Y, \frac{\dim X + \dim Y }{2}, \lceil\min\{\dim X, \dim Y\}\rceil, m\right\}.
    \end{equation}
Thus, if $X$ is not contained in an $m$-plane and $\dim X>m-1$, for any Borel $Y\subset \R^n$,  \eqref{eqn:introradial} holds. 

Under stronger hypotheses on $X$, we obtain the following corollary.

\begin{corollary}\label{cor:intro1}
    Fix an integer $1\leq m \leq n-1$. Let $X,Y\subset \R^n$ Borel sets such that $\dim (X\setminus P^m) = \dim X$ for all affine $m$-planes $P^m \subset \R^n$. Further, let 
    \[
    t = \min \left\{\dim Y, \frac{\dim X + \dim Y}{2}, \lceil \min\{\dim X, \dim Y \}\rceil, m\right\}.
    \]
    Then, for every $\epsilon>0$, the exceptional set $E_\epsilon := \{x\in X : \dim \pi_x(Y\setminus \{x\}) < t-\epsilon\}$ satisfies $\dim (X\setminus E_\epsilon) = \dim X.$ Moreover, if $X = Y$, $X\setminus E_\epsilon$ is not contained in any affine $m$-plane.
\end{corollary}

\begin{proof}
    The proof follows the same as \cite[Corollary 1.2]{orponen2022kaufman}, though we include the argument for the sake of completeness.
    
    Note that the statement is trivial if $\dim X = 0$, so we may assume $\dim X >0$. Assume for the sake of contradiction that $\dim (X\setminus E_\epsilon) < \dim X$. Firstly, this implies that $E_\epsilon$ is not contained in any $m$-plane $P^m \subset \R^n$ since otherwise $$\dim X > \dim (X\setminus E_\epsilon) \geq \dim (X\setminus P^m)= \dim X.$$ Second, $\dim (X\setminus E_\epsilon) < \dim X$ also implies $\dim E_\epsilon = \dim X>0$. Applying \eqref{eqn:intro radial nD-general} to the pair $E_\epsilon,Y$, we obtain 
    \[
    \sup_{x\in E_\epsilon} \dim \pi_x(Y\setminus \{x\}) \geq \min\big\{\dim Y, \frac{\dim E_\epsilon + \dim Y}{2}, \lceil \min\{\dim E_\epsilon, Y\}\rceil, m\big \} = t.
    \]
    Since $\epsilon>0$, this contradicts the definition of $E_\epsilon.$

    Now, let $X=Y$ and suppose for the sake of contradiction that $X\setminus E_\epsilon \subset P^m$ for some affine $m$-plane $P^m.$ By assumption on $X$, there exists an $x\in X\setminus P^m$. Moreover, since $\pi_x\bigr|_{P^m}$ is locally bilipschitz for such $x$, 
    \[
    \dim \pi_x(X \setminus \{x\}) \geq \dim \pi_x(X\setminus E_\epsilon) \geq \dim (X\setminus E_\epsilon) = \dim X.
    \]
    Therefore, $x\in X\setminus E_\epsilon$ which is a contradiction.
\end{proof}

The proof of Theorem \ref{thm:intro radial nD} is implied by the following thin tubes statement which may be of independent interest.

\begin{theorem}\label{intro-thm:thin tubes nD}
    Let $s, t \in (m-1, n)$, and suppose $\mu, \nu$ are probability measures supported in $\R^n$ with $\cE_s (\mu), \cE_t (\nu) < \infty$. If $\mu, \nu$ don't simultaneously give full measure to any $m$-plane, then $(\mu, \nu)$ has $\sigma$-thin tubes for all $\sigma < \min \{ t, \frac{s+t}{2}, m \}$.
\end{theorem}

\begin{remark}
    Let us note here that the proof of this result was also obtained independently by Liang \cite{Liang-radial} using nearly identical methods. He also consider applications which we omit here that may be of independent interest.
\end{remark}

Theorem \ref{intro-thm:thin tubes nD} also has a counterpart for radial projections on the sphere. For $\theta_0\in\S^{n-1}$, let $P_{\theta_0}$ denote orthogonal projection onto $\theta_0^\perp$, and let
\[
p_{\theta_0}:\S^{n-1}\setminus\{\pm\theta_0\}\to\S^{n-1}\cap\theta_0^\perp,\qquad p_{\theta_0}(\theta):=\frac{P_{\theta_0}(\theta)}{|P_{\theta_0}(\theta)|},
\]
be radial projection on the sphere from $\theta_0$. Thus $p_{\theta_0}(\theta)$ is the unit vector in $\theta_0^\perp$ pointing towards $\theta$, and the fibers of $p_{\theta_0}$ are the open half great circles from $\theta_0$ to $-\theta_0$. Thus, the role of tubes containing a point is played by neighborhoods of great circles through $\theta_0$, that is, of $2$-dimensional subspaces $\Gamma\ni\theta_0$; see Definition \ref{def:sphere-thin-tubes}.

\begin{corollary}\label{intro-cor:thin tubes sphere}
Let $n\geq3$, $1\leq m\leq n-2$ and $s,t\in(m-1,n-1)$, and let $\mu,\nu$ be Borel probability measures on $\S^{n-1}$ with $\cE_s(\mu),\cE_t(\nu)<\infty$. If $\mu(V)=0$ for every $(m+1)$-dimensional subspace $V\subset\R^n$, then $(\mu,\nu)$ has $\sigma$-thin great circle tubes for all $\sigma<\min\{t,\frac{s+t}{2},m\}$. In particular,
\[
\sup_{\theta_0\in\supp\mu}\dim p_{\theta_0}\big(\supp\nu\setminus\{\pm\theta_0\}\big)\geq\min\left\{t,\frac{s+t}{2},m\right\}.
\]
\end{corollary}

The gnomonic projection $\theta\mapsto(\theta_1/\theta_n,\dots,\theta_{n-1}/\theta_n)$ maps great circles to lines and $(m+1)$-dimensional subspaces to affine $m$-planes of $\R^{n-1}$, and Corollary \ref{intro-cor:thin tubes sphere} follows from Theorem \ref{intro-thm:thin tubes nD} in $\R^{n-1}$ in this way; see Section \ref{sec:highdimRadProj}.

\subsection{Orthogonal Projections}

Radial projections have also been connected to orthogonal projections which are classically studied. Let $\theta \in \mathbb{S}^{n-1}$ and let $P_\theta: \R^n \to \mathbb{R}^{n-1}$ denote the orthogonal projection onto the $(n-1)$-dimensional subspace $\theta^\perp$. By the Marstrand--Mattila projection theorem, for almost every $\theta \in \mathbb{S}^{n-1}$, $\dim P_\theta(K) = \min\{\dim K, n-1\}$. Exceptional set estimates seek to quantify how often the orthogonal projection of $K$ can be smaller. 

Given $0< s \leq \min\{\dim K, n-1\}$, let
\[
E_s(K) := \{\theta \in \mathbb{S}^{n-1} : \dim P_\theta(K)<s\}.
\]
Upper bounds to $\dim E_s(K)$ are referred to as \textit{exceptional set estimates}. In \cite{orponen2023projections,KWFurstenberg}, Orponen--Shmerkin and Ren--Wang obtain the sharp exceptional set estimate in the plane proving a conjecture of Oberlin \cite[(1.8)]{Oberlin_2012}. They showed:

\begin{theorem}[Theorem 1.2, \cite{KWFurstenberg}] \label{rw:sharpESEplane}
    Given $K \subset \R^2$ Borel and $0< s \leq \min\{\dim K ,1\}$,
    \[
    \dim E_s(K) \leq \max\{2s - \dim K , 0\}.
    \]
\end{theorem}

Obtaining sharp exceptional set estimates in higher dimensions is of great interest. Using the sharp exceptional set example in the plane and Theorem \ref{rw:sharpESEplane}, recent work of Cholak et al. \cite{cholak2026} obtains sharp estimates for $\dim E_s(K)$ in all dimensions. In particular, for orthogonal projections onto hyperplanes, they prove \cite[Section 3.4]{cholak2026}: For all $0 < s \leq \min\{\dim K , n-1\}$,
\begin{equation} \label{intro:cholakeqn}
\dim E_s(K) \leq \max\{2s - \dim K, \lceil s \rceil - 1\}.
\end{equation}
Notice that \eqref{intro:cholakeqn} is formally equivalent to the following statement: Given an integer $1\leq m \leq n-1$, and $\Lambda \subset \mathbb{S}^{n-1}$ and $K\subset \R^n$ Borel with $\dim \Lambda>m-1$, 
\begin{equation}\label{intro:cholakequiveqn}
\sup_{\theta \in \Lambda} \dim P_\theta(K) \geq \min\left\{\dim K, \frac{\dim K + \dim \Lambda}{2}, m \right\}.
\end{equation}

Our second main result recovers \eqref{intro:cholakequiveqn} as a special case. In particular, we obtain sharp orthogonal projection estimates under weaker conditions on $\Lambda$: we only require that $\Lambda$ supports Frostman measures which are quantitatively nonconcentrated near hyperplanes (or, more generally, near $m$-dimensional subspaces); see Definition \ref{def:nonconcentrated}. 
Given $s \in (0,n-1], t\in (0,n]$, and $0 \leq k \leq n-1$, let 
\[
\beta_{n,k}(t,s) := t + \frac{-t + \max\{s-k,0\} + k}{n-k}
\]
and set
\begin{equation}\label{intro:beta-definition}
\beta_n(t,s) := \min\{t, n-1,\min_{0 \leq k \leq n-1} \beta_{n,k}(t,s)\}.
\end{equation}
One can verify that $\beta_n(t,s)$ takes value $t$ if $s\geq t$, and $\beta_{n,\lfloor s \rfloor}(t,s)$ or $\beta_{n,\lfloor s\rfloor + 1}(t,s)$ for all $s<t$. Note that $\beta_n$ is continuous and nondecreasing in each of its arguments.

\begin{definition}\label{def:nonconcentrated}
Let $1\leq m\leq n-1$, $s>0$, $\kappa>0$, and $C\geq 1$. For a subspace $W\subset \R^n$ and $r>0$, let $W^{(r)}:=\{x\in \R^n:\dist(x,W)\leq r\}$. A Borel probability measure $\sigma$ on $\S^{n-1}$ is \emph{$(s,\kappa,C)$-nonconcentrated on $m$-planes} if
\begin{equation}\label{eq:sigma-nonconc}
\sigma(B(\theta,r))\leq Cr^{s} \quad \text{ and } \quad \sigma(W^{(r)})\leq Cr^{\kappa}
\end{equation}
for all $\theta\in \S^{n-1}$, all $r>0$, and all $m$-dimensional subspaces $W\subset \R^n$. A Borel set $\Lambda\subset \S^{n-1}$ with $\dim \Lambda>0$ is \emph{nonconcentrated on $m$-planes} if for every $0<s<\dim\Lambda$ there exist $\kappa>0$, $C\geq 1$, and a Borel probability measure $\sigma$ with $\sigma(\Lambda)=1$ which is $(s,\kappa,C)$-nonconcentrated on $m$-planes.
\end{definition}

\begin{remark}\label{rmk:automatic-nonconc}
If $\dim \Lambda>m-1$, then $\Lambda$ is nonconcentrated on $m$-planes. Indeed, given $m-1<s<\dim \Lambda$, Frostman's lemma provides a Borel probability measure $\sigma$ supported on $\Lambda$ with $\sigma(B(\theta,r))\lesssim r^{s}$. If $W$ is an $m$-dimensional subspace and $r<1/2$, then $W^{(r)}\cap \S^{n-1}$ is contained in the $2r$-neighborhood of the great $(m-1)$-sphere $W\cap \S^{n-1}$, which can be covered by $\lesssim r^{-(m-1)}$ balls of radius $2r$. Hence $\sigma(W^{(r)})\lesssim r^{s-(m-1)}$, so \eqref{eq:sigma-nonconc} holds with $\kappa=s-(m-1)$.
\end{remark}

Using a Kaufman potential and Mattila slicing argument, we obtain:

\begin{theorem} \label{introthm:nDOrthProj}
    Let $s\in (0,n-1]$, $\kappa>0$, $C\geq 1$, and let $\sigma$ be a Borel probability measure on $\S^{n-1}$ which is $(s,\kappa,C)$-nonconcentrated on $(n-1)$-planes. Then for every Borel set $K\subset \R^n$,
    \[
    \dim P_\theta(K)\geq \beta_n(\dim K, s) \quad \text{ for $\sigma$-a.e. } \theta\in \S^{n-1}.
    \]
    Consequently, if $\Lambda\subset \S^{n-1}$ is a Borel set which is nonconcentrated on $(n-1)$-planes, then for every Borel $K\subset\R^n$,
    \[
    \sup_{\theta \in \Lambda} \dim P_\theta(K) \geq \beta_n(\dim K, \dim \Lambda).
    \]
\end{theorem}

\begin{remark}
    Note that if $s = 0$, 
    \[
    \beta_n(t,s) = \frac{n-1}{n} t.
    \]
    While this is the bound one would expect from the Loomis--Whitney inequality, the condition $\dim \Lambda>0$ is necessary. Indeed, one can find $A,B\subset \R$ with $\dim A = \dim B = 0$ such that $K = A \times B$ satisfies $\dim K \geq 1$. Then, taking $\Lambda = \{e_1,e_2\}$, for all $\theta \in \Lambda$, $\dim P_\theta(K) = 0$ whereas $\beta_2(\dim K , 0) \geq \frac{1}{2}$.
\end{remark}

\begin{remark}\label{rmk:hyperplane-counterexample}
The nonconcentration hypothesis in Theorem \ref{introthm:nDOrthProj} cannot be replaced by the qualitative assumption that $\Lambda$ is not contained in a hyperplane through the origin (together with $\dim \Lambda>0$). Let $0=N_0<N_1<N_2<\cdots$ be integers with $N_j/N_{j-1}\to\infty$, and for $i\in\{1,2,3\}$ let $A_i$ be the set of $x=\sum_{\ell\geq 1}x_\ell 2^{-\ell}\in[0,1]$, $x_\ell\in\{0,1\}$, such that $x_\ell=0$ whenever $N_{j-1}<\ell\leq N_j$ for some $j\equiv i \pmod 3$. Set
\[
K=A_1\times A_2\times A_3\subset \R^3 \quad\text{ and }\quad \Lambda=(\S^2\cap\{x_3=0\})\cup\{e_3\}.
\]
Then $\Lambda$ is not contained in any plane through the origin and $\dim\Lambda=1$. One can check that $\dim K=2$. On the other hand, if $j\equiv i\pmod 3$, then $A_i$ is covered by $2^{N_{j-1}}$ dyadic intervals of length $2^{-N_j}$. Hence for $j\equiv 1\pmod 3$,
\[
|P_{e_3}(K)|_{2^{-N_j}}=|A_1\times A_2|_{2^{-N_j}}\lesssim 2^{N_j+N_{j-1}},
\]
and for $\theta=(\theta_1,\theta_2,0)\in\Lambda$, $P_\theta(K)$ is isometric to $L_\theta(A_1\times A_2)\times A_3$ with $L_\theta(a,b)=-\theta_2a+\theta_1b$, so that for $j\equiv 0\pmod 3$,
\[
|P_\theta(K)|_{2^{-N_j}}\lesssim 2^{N_j}\cdot 2^{N_{j-1}}.
\]
Thus every projection in a direction of $\Lambda$ has lower box dimension at most $1$, and
\[
\sup_{\theta\in\Lambda}\dim P_\theta(K)\leq 1<\tfrac32=\beta_3(2,1).
\]
This is consistent with Theorem \ref{introthm:nDOrthProj}: any measure on $\Lambda$ with $\sigma(B(\theta,r))\lesssim r^{s}$ for some $s>0$ gives full measure to the great circle $\{x_3=0\}$, so $\Lambda$ is not nonconcentrated on $2$-planes.
\end{remark}

Via an integralgeometric argument akin to \cite[Proposition 4.3]{orponen2022kaufman}, we obtain the following corollary of Theorem \ref{introthm:nDOrthProj}. Its second statement concerns projections onto subspaces of higher codimension spanned by directions in $\Lambda$, and is obtained by iterating Theorem \ref{introthm:nDOrthProj}. For $\theta_0,\dots,\theta_j\in\S^{n-1}$, let $P_{\theta_0,\dots,\theta_j}:\R^n\to\langle\theta_0,\dots,\theta_j\rangle^\perp$ denote orthogonal projection onto the orthogonal complement of their span, so that for $j=0$ this is the projection $P_{\theta_0}$ onto $\theta_0^\perp$. The corresponding exponent is defined recursively. Given $n\geq2$, $0\leq j\leq n-2$, $s\in(0,n-1]$ and $t\in[0,n]$, let $t_0:=t$,
\begin{equation}\label{eq:iterated-exponent}
t_{i+1}:=\beta_{n-i}\big(t_i,\min\{s,n-1-i\}\big)\qquad(0\leq i\leq j),
\end{equation}
where $\beta_{n-i}$ is given by \eqref{intro:beta-definition} with $n$ replaced by $n-i$, and set $\beta_n^{(j)}(t,s):=t_{j+1}$. Thus $\beta_n^{(0)}=\beta_n$, and $\beta_n^{(j)}$ is continuous and nondecreasing in each argument. Each step of the recursion projects out one more direction, inside the orthogonal complement of the previous ones, where the dimension of the ambient space has dropped.

\begin{corollary} \label{introthm:nDOrthProjGeneral-j}
    Let $1\leq m \leq n-1$, let $U\subset \R^n$ be an $(m+1)$-dimensional subspace, let $s\in (0,m]$, $\kappa>0$, $C\geq 1$, and let $\sigma$ be a Borel probability measure on $\S^{n-1}$ with $\sigma(U)=1$ which is $(s,\kappa,C)$-nonconcentrated on $m$-planes. Then for every Borel set $K\subset \R^n$,
    \[
    \dim P_\theta(K)\geq \beta_{m+1}(\dim K, s) \quad \text{ for $\sigma$-a.e. } \theta\in \S^{n-1}.
    \]
    Moreover, if $\Lambda\subset U\cap \S^{n-1}$ is a Borel set which is nonconcentrated on $m$-planes, then for every Borel $K\subset \R^n$ and every $0\leq j\leq m-1$,
    \[
    \sup_{\theta_0,\dots,\theta_j \in \Lambda} \dim P_{\theta_0,\dots,\theta_j}(K) \geq \beta_{m+1}^{(j)}(\dim K, \dim \Lambda).
    \]
\end{corollary}

By Remark \ref{rmk:automatic-nonconc}, when $\dim \Lambda >m-1$ the set $\Lambda$ is nonconcentrated on $m$-planes, and moreover
\begin{equation} \label{eqn:cholakrecovered}
\beta_{m+1}(\dim K , \dim \Lambda) := \min\left\{\dim K , \frac{\dim K + \dim \Lambda}{2}, m\right\}.
\end{equation}
Thus, the case $j=0$ of Corollary \ref{introthm:nDOrthProjGeneral-j} recovers \eqref{intro:cholakequiveqn} for $m=n-1$, and for $m<n-1$ whenever $\Lambda$ is contained in an $(m+1)$-dimensional subspace. Moreover, it is no coincidence that \eqref{eqn:cholakrecovered} is similar to that of \eqref{eqn:introradial}. We illustrate the sharpness of Corollary \ref{introthm:nDOrthProjGeneral-j} for $j=0$, and as a consequence obtain the sharpness of Theorem \ref{thm:intro radial nD}, in Section \ref{sec:sharpexamples}.

For $j\geq1$, the exponent $\beta_{m+1}^{(j)}$ can be computed explicitly. Indeed, let $k:=\lfloor s\rfloor$ with $k\leq n-2$, so that $k\leq s<k+1$. By Proposition \ref{prop:iterated-closed}, if $0\leq j\leq n-2-k$ and $0\leq t\leq n$, then
\[
\beta_n^{(j)}(t,s)=\min\left\{t,\ s+\frac{(n-k-1-j)(t-s)}{n-k},\ (k+1)+\frac{(n-k-2-j)(t-k-1)}{n-k-1}\right\},
\]
while for $n-2-k<j\leq n-2$ we have $\beta_n^{(j)}(t,s)=\min\{\beta_n^{(n-2-k)}(t,s),\,n-1-j\}$. In particular, if $s<\min\{t,1\}$ and $t+(n-1)s\leq n$, then at scale $\delta$, with $|\Lambda|=\delta^{-s}$ and $|K|=\delta^{-t}$ the numbers of $\delta$-balls needed to cover $\Lambda$ and $K$, the bound of Corollary \ref{introthm:nDOrthProjGeneral-j} corresponds to the count $|\Lambda|^{\frac{j+1}{n}}|K|^{\frac{n-1-j}{n}}$. The second statement of Corollary \ref{introthm:nDOrthProjGeneral-j} for $j\geq1$ is proved in Section \ref{sec:iterated} by induction on $j$. Besides Theorem \ref{introthm:nDOrthProj}, the main input is Corollary \ref{intro-cor:thin tubes sphere}, which guarantees that radial projection on the sphere from a typical direction $\theta_0\in\Lambda$ preserves the nonconcentration of $\Lambda$.

We also record the following consequence of Corollary \ref{introthm:nDOrthProjGeneral-j}.

\begin{corollary}\label{cor:orth-exceptional}
    Let $1\leq m\leq n-1$, let $U\subset\R^n$ be an $(m+1)$-dimensional subspace, let $K \subset \R^n$ be Borel, let $\Lambda \subset U\cap\mathbb{S}^{n-1}$ be a Borel set which is nonconcentrated on $m$-planes, and let $0\leq j\leq m-1$. Then, for every $\epsilon>0$, the exceptional set
    \[
    E_\epsilon := \{\theta_0 \in \Lambda : \dim P_{\theta_0,\dots,\theta_j}(K) < \beta_{m+1}^{(j)}(\dim K, \dim \Lambda)-\epsilon \text{ for all } \theta_1,\dots,\theta_j\in\Lambda\}
    \]
    satisfies $\dim (\Lambda \setminus E_\epsilon) = \dim \Lambda$.
\end{corollary}

For $j=0$, $E_\epsilon$ is the set of $\theta\in\Lambda$ with $\dim P_\theta(K)<\beta_{m+1}(\dim K,\dim\Lambda)-\epsilon$. For $j\geq1$, Corollary \ref{cor:orth-exceptional} says that almost every direction of $\Lambda$, in the sense of dimension, can be completed to a tuple $\theta_0,\dots,\theta_j\in\Lambda$ satisfying the bound of Corollary \ref{introthm:nDOrthProjGeneral-j}. We prove Corollary \ref{cor:orth-exceptional} in Section \ref{sec:integralgeometric}.

In fact, Theorem \ref{introthm:nDOrthProj} will follow by proving the following discretized statement.

\begin{theorem} \label{introthm:discretized-OP}
Let $n\geq 2, \kappa>0, s\in (0, n-1], t\in (0, n]$. For any $\epsilon>0$,  there exists  $\eta>0$ such that the following holds for all $\delta>0$ sufficiently small.  Suppose $\Lambda\subset \S^{n-1}$ is a $(\delta, s, \delta^{-\eta})$-set and for any hyperplane $\Sigma$ through the origin, and any $r\in [\delta, 1]$, 
\begin{equation}\label{introeq: nonconcentrationkappa}
	|\Lambda \cap \Sigma^{(r)}|_{\delta} \leq \delta^{-\eta} r^{\kappa} |\Lambda|_{\delta}.
\end{equation}
Suppose $E\subset \R^{n}$ is a $(\delta, t, \delta^{-\eta})$-set, then there exists a set  $\Lambda' \subset \Lambda, |\Lambda'|\geq (1-\delta^{20\eta})|\Lambda|_{\delta}$ such that for any $F\subset E$ with $|F|_{\delta}\geq \delta^{\eta}|E|_{\delta}$ and any $\theta\in \Lambda'$, we have 
\[
|P_{\theta} F|_{\delta}\geq \delta^{-\beta}
\]
where $\beta=\beta_{n}(t,s)-\epsilon$ and $\beta_n(t,s)$ is as defined in \eqref{intro:beta-definition}.
\end{theorem}

\begin{remark}
    Notice that when $s>n-2,$ \eqref{introeq: nonconcentrationkappa} immediately holds with $\kappa = s-(n-2)$. In this way,  Theorem \ref{introthm:discretized-OP} is a discretized analogue of \eqref{intro:cholakequiveqn} when $m=n-1$. It would be interesting to know whether such a discretized statement holds for all other choices of $m$, perhaps by an extension of our methods.
\end{remark}

Theorem \ref{introthm:discretized-OP} is a sharp higher dimensional Bourgain-type projection estimate \cite{Bourgain2010}. Such estimates were considered by Bourgain for projections onto lines, and by He to higher rank situations \cite{He2020}. We prove the sharpness of Theorem \ref{introthm:discretized-OP} in Section \ref{sec:sharpexamples}.

\subsection{Discretized slicing}
We wish to emphasize that Theorem \ref{introthm:discretized-OP} is new, even in the case $s > n-2$, whereas the Hausdorff dimensional statement \eqref{intro:cholakequiveqn} was proven by \cite{cholak2026}. The argument of Cholak et al. relies on the Marstrand--Mattila slicing theorem, which they use to slice the set of directions by hyperplanes through the origin; this step is not discretized. We instead slice the set of directions \emph{radially}, by $2$-planes through a fixed typical direction, and we prove the required slicing estimate at a single scale. In the language of $(\delta,s)$-sets, it reads as follows.

\begin{theorem}[Discretized radial slicing]\label{introthm:discslicing}
Let $n\geq 2$ and $s\in(n-1,n]$. There exists $C=C(n,s)\geq 1$ such that for every $\epsilon>0$ the following holds for all $\delta>0$ sufficiently small. Let $E_1,E_2\subset B^n(0,1)$ be $(\delta,s,\delta^{-\epsilon})$-sets with $\dist(E_1,E_2)\gtrsim 1$. Then there exists $E_1'\subset E_1$ with $|E_1'|_\delta\geq(1-\delta^\epsilon)|E_1|_\delta$ such that for every $x\in E_1'$ there is a family $\cT_x$ of $\delta$-tubes through $x$ with the following properties:
\begin{enumerate}
\item for every $T\in\cT_x$, the set $2T\cap E_2$ contains a $(\delta,s-(n-1),\delta^{-C\epsilon})$-set $Y(T)$ with
\[
\delta^{n-1+C\epsilon}|E_2|_\delta\leq|Y(T)|_\delta\leq\delta^{n-1-C\epsilon}|E_2|_\delta;
\]
\item the slices cover almost all of $E_2$: $\big|\bigcup_{T\in\cT_x}Y(T)\big|_\delta\geq(1-\delta^\epsilon)|E_2|_\delta$.
\end{enumerate}
\end{theorem}

In words: seen from almost every point of $E_1$, almost all of $E_2$ is covered by radial slices which are $(\delta,s-(n-1))$-sets of the expected size $\approx\delta^{n-1}|E_2|_\delta$. This is a radial analogue of the Marstrand--Mattila slicing theorem for slices by lines, according to which typical line slices of an $s$-dimensional set have dimension $s-(n-1)$. Theorem \ref{introthm:discslicing} is a reformulation of Corollary \ref{cor: radialslicing} below, which in turn follows from Proposition \ref{prop: radialslicing}. Its proof is elementary: it only uses Orponen's radial projection theorem \cite{OrponenRadProjSmoothness} and a Mattila-type slicing argument.

Using Theorem \ref{introthm:discslicing} in place of the Marstrand--Mattila slicing theorem, we can thus obtain the discretized Theorem \ref{introthm:discretized-OP}. (We also point out that the radial projection theorem of \cite{KevinRadialProj} is also discretized, so we can directly use in the proof as well.)

\subsection{Outline of Paper}

In Section \ref{sec:prelim}, we provide preliminaries that we will utilize throughout the paper, including notation and definitions. In Section \ref{sec:RadProj}, we cover estimates on radial projections. We begin by covering the necessary estimates on discretized Furstenberg sets \cite[Theorem 4.1]{KWFurstenberg} and radial projections \cite[Corollary 2.18]{orponen2022kaufman}. We prove the planar result (Theorem \ref{thm:sharp radial 2D}) in Section \ref{sec:2DRadProj}, and outline how the higher dimensional result (Theorem \ref{thm:sharp radial nD}) follows in Section \ref{sec:highdimRadProj}, where we also deduce the thin tubes estimate on the sphere (Corollary \ref{intro-cor:thin tubes sphere}). In Section \ref{sec:OrthProj} we cover estimates on orthogonal projections. In Section \ref{sec:DiscSlicing} we prove a discretized radial slicing result via Kaufman potential and Mattila slicing arguments that in turn imply Theorem \ref{introthm:discretized-OP}. Then, in Section \ref{sec:nDproj} we utilize (discretized versions of) the sharp Furstenberg set estimate and exceptional set estimates in the plane to obtain Theorem \ref{introthm:discretized-OP}. In Section \ref{sec:integralgeometric} we deduce Theorem \ref{introthm:nDOrthProj} from Theorem \ref{introthm:discretized-OP} by a discretization argument, and then deduce the first statement of Corollary \ref{introthm:nDOrthProjGeneral-j} from Theorem \ref{introthm:nDOrthProj} using an integralgeometric argument. In the same section, we iterate Theorem \ref{introthm:nDOrthProj}, using Corollary \ref{intro-cor:thin tubes sphere}, to prove the second statement of Corollary \ref{introthm:nDOrthProjGeneral-j} for projections onto subspaces of higher codimension. Finally, in Section \ref{sec:sharpexamples} we construct examples showing that Theorem \ref{introthm:nDOrthProj}, Corollary \ref{introthm:nDOrthProjGeneral-j}, and Theorem \ref{thm:intro radial nD} are sharp. That section also contains the lattice construction underlying these examples, and shows that the discretized Theorem \ref{introthm:discretized-OP} is sharp.

\subsection{Acknowledgments}
We thank Pablo Shmerkin for many helpful discussions, including the suggestion that discretized slicing might work for Proposition \ref{prop: radialslicing}. K.R. was supported by an NSF GRFP fellowship. P.B. was supported by the Swedish Research Council under grant no. 2021-06594 while the author was in residence at Institut Mittag-Leffler in Djursholm, Sweden during the semester/year of 2026. She is grateful to the organizers of the research program \textit{Interactions between fractal geometry, harmonic analysis, and dynamical systems} for the opportunity to take part in this program. 

\subsection{AI Use Statement}
AI was only used for grammatical and typesetting corrections throughout the paper except for finding the example in Remark \ref{rmk:hyperplane-counterexample}.

\section{Preliminaries} \label{sec:prelim}

We let $\mathcal P(B)$ denote the family of Borel probability measures on a metric space $B$ (usually $\R^n$ or a ball $B^n \subset \R^n$). Given $\mu \in \mathcal P(B)$, let $\mathcal E_s(\mu)$ denote the $s$-energy of $\mu$ given by 
\[
\mathcal E_s(\mu) = \iint |x-y|^{-s} \,\mathrm{d}\mu(x)\mathrm{d}\mu(y).
\]

Our theorems regarding radial projections will follow from thin tubes estimates, introduced in \cite{shmerkin2021distance}.
If $X,Y \subset \R^n$ and $G\subset X \times Y$, for $(x,y) \in X \times Y$ write 
\[
G|_x:=\{ y\in Y: (x,y)\in G\} \quad \text{ and }\quad  G|^y:=\{ x\in X: (x,y)\in G\}.
\]
Note that if $G\subset \mathbb{R}^n\times \mathbb{R}^n$ is a Borel set, so are $G|_x$ and $G|^y$. We can now define thin tubes.

\begin{definition}[Thin tubes] 
    Let $K, \sigma\geq 0$ and $c\in (0,1]$. Let $\mu, \nu\in \cP(\mathbb{R}^n)$ with $X:=\supp(\mu)$ and $Y:=\supp(\nu)$. We say that $(\mu, \nu)$ has $(\sigma, K, c)$-thin tubes if there exists a Borel set $G\subset X\times Y$ with $(\mu\times \nu) (G)\geq c$ with the following property. If $x\in X$, then 
    \begin{equation}\label{eq: thin tubes}
    \nu(T\cap G|x)\leq K \cdot r^\sigma \text{ for all } r>0 \text{ and all } r\text{-tubes } T \text{ containing } x. 
    \end{equation}
    We also say that $(\mu, \nu)$ has $\sigma$-thin tubes if $(\mu,\nu)$ has $(\sigma, K, c)$-thin tubes for some $K, c>0$. 
\end{definition}

In particular, as noted in \cite[Remark 2.3]{orponen2022kaufman}, if $\mu,\nu \in \mathcal P(\R^n)$ has $\sigma$-thin tubes with $X = \mathrm{spt}(\mu)$ and $Y = \mathrm{spt}(\nu)$, then 
\begin{equation}\label{thintubes-to-radial}
\sup_{x\in X} \dim \pi_x(Y \setminus \{x\}) \geq \sigma.
\end{equation}

On the sphere, the role of tubes is played by neighborhoods of great circles. For a linear subspace $\Gamma\subset\R^n$ and $r>0$, we write $\Gamma^{(r)}:=\{x\in\R^n:\dist(x,\Gamma)\leq r\}$.

\begin{definition}[Thin great circle tubes]\label{def:sphere-thin-tubes}
    Let $K, \sigma\geq 0$ and $c\in (0,1]$. Let $\mu,\nu$ be Borel probability measures on $\S^{n-1}$ with $X:=\supp(\mu)$ and $Y:=\supp(\nu)$. We say that $(\mu,\nu)$ has $(\sigma,K,c)$-thin great circle tubes if there exists a Borel set $G\subset X\times Y$ with $(\mu\times\nu)(G)\geq c$ with the following property. If $\theta_0\in X$, then
    \[
    \nu(\Gamma^{(r)}\cap G|_{\theta_0})\leq K\cdot r^\sigma \text{ for all } r>0 \text{ and all $2$-dimensional subspaces } \Gamma\subset\R^n \text{ containing } \theta_0.
    \]
    We also say that $(\mu,\nu)$ has $\sigma$-thin great circle tubes if $(\mu,\nu)$ has $(\sigma,K,c)$-thin great circle tubes for some $K,c>0$.
\end{definition}

To obtain such thin tubes estimates, and throughout the paper, we will need the notion of $(\de, s, C)$-sets. Given $A$ is a subset of a metric space $B$, let $|A|_\de$ denote the $\de$-covering number of $A$ for $\de>0$---the least number of $\de$-balls needed to cover $A.$ We can now define $(\de,s,C)$-sets.

\begin{definition}[$(\delta, s, C)$-set] \label{defn:delta, s-set}
     For $\delta\in 2^{-\mathbb{N}}$, $s\in [0,n]$ and $C>0$, a non-empty bounded set $A\subset \mathbb{R}^n$ is called a $(\delta, s, C)$-set  if 
     \[
     |A\cap B(x,r)|_{\delta} \leq C r^{s} |A|_{\delta}, \quad \forall x\in \mathbb{R}^n, r\in [\delta, 1].
     \] 
     Moreover, a set $A$ which is a union of $\delta$-cubes is a \emph{Katz--Tao $(\delta,s,C)$-set} if 
     \[
     |A\cap B(x,r)|_\delta\leq C(r/\delta)^s
     \]
     for all $x$ and $r\in[\delta,1]$
\end{definition}

Lastly, to apply (discretized) Furstenberg set estimates, we will also need the notion of dyadic cubes and tubes.

\begin{definition}[Dyadic $\de$-cubes]
    For $\delta\in 2^{-\mathbb{N}}$, denote by $\cD_{\delta}(\mathbb{R}^n)$ denote the family of standard dyadic $\de$-cubes in $\mathbb{R}^n$. If $\cP\subset \mathbb{R}^n$, denote 
    \[
    \cD_{\delta}(\cP):=\{ Q\in \cD_{\delta} (\R^n): Q\cap \cP\neq \emptyset\}.
    \]
    We abbreviate $\cD_{\delta}:=\cD_{\delta}([0,1)^n)$ for $n\geq 0$.  If $\delta <\Delta\in 2^{-\mathbb{N}}$ and $p\in \cD_{\delta}$, let $p^{\Delta}$ denote the dyadic cube $\bp \in \cD_{\Delta}$ containing $p$. 
\end{definition}

This also allows us to define the \textit{dyadic} covering number of a set.

\begin{definition}\label{defn:covering number}
    For a bounded set $P \subset \R^n$ and $\delta \in 2^{-\mathbb{N}}$, define the dyadic $\delta$-covering number
    \begin{equation*}
        |P|_\delta := |\cD_\delta (P)|.
    \end{equation*}
\end{definition}

Note that $|P|_{\delta}$ is comparable (up to a universal constant factor) to the least number of $\delta$-balls needed to cover $P$. (The latter is the more common definition of a covering number.) Correspondingly, if $\cP\subset \cD_{\delta}$ is a set of dyadic cubes, we say that $\cP$ is a $(\delta, s, C)$-set if the union  of $\delta$-cubes in $\cP$ is a $(\delta, s, C)$-set in the sense of Definition \ref{defn:delta, s-set} and we use $|\cP|$ to denote the number of dyadic cubes in $\cP$ and $|\cP|_{\Delta}:=|\cD_{\Delta}(P)|$ (hence $|\cP|_{\delta}=|\cP|$). 

We similarly define dyadic tubes.

\begin{definition}[Dyadic $\delta$-tubes]\label{def: dyadictubes}
    For $\delta\in 2^{-\mathbb{N}}$, a \emph{dyadic $\delta$-tube} is a set of the form $T=\bigcup_{x\in p} \mathbf{D}(x)$, where $p\in \cD_{\delta}([-1,1]\times \mathbb{R}),$ and $\mathbf{D}$ is the \emph{point-line duality map}
\[
\mathbf{D}(a,b):=\{ (x,y)\in \mathbb{R}^2: y=ax+b\}\subset \mathbb{R}^2
\]
sending the point $(a,b)\in \mathbb{R}^2$ to a corresponding line in $\mathbb{R}^2$. Abusing the notation, we abbreviate $\mathbf{D}(p):=\bigcup_{x\in p} \mathbf{D}(x).$ The collection of all dyadic $\delta$-tubes is denoted 
\[
\cT^{\delta}:=\{ \mathbf{D}(p): p\in \mathcal{D}_{\delta}([-1,1]\times \mathbb{R})\}.
\]
A finite collection of dyadic $\delta$-tubes $\{\mathbf{D}(p)\}_{p\in \cP}$ is called a $(\delta, s, C)$-set if $\cP$ is a $(\delta, s, C)$-set. If $\delta<\Delta\in 2^{-\mathbb{N}}$ and $T\in \cT^{\delta}$, let $T^{\Delta}$ denote the dyadic tube $\bT\in \cT^{\Delta}$ containing $T$. 
\end{definition}

For a set of dyadic $\delta$-tubes $\cT$ and $\delta< \Delta\in 2^{-\mathbb{N}}$,  define the dyadic $\Delta$-covering number $|\cT|_{\Delta}:=|\cD_{\Delta}(\cT)|$ where $\cD_{\Delta}(\cT):=\{ \bT\in \cT^{\Delta}: \exists T\in \cT, \bT=T^{\Delta}\}$. When $\delta=\Delta$, sometimes we omit the subscript $\Delta$ from $|\cT|_{\Delta}$. 

Dyadic tubes are only used in the plane. In $\R^n$ with $n\geq 3$ (Section \ref{sec:OrthProj}), a \emph{$\delta$-tube} is the $\delta$-neighbourhood of a line, intersected with $B^n(0,2)$, and a family of $\delta$-tubes through a common point is called a $(\delta,s,C)$-set if its set of directions is a $(\delta,s,C)$-set in $\S^{n-1}$. 

Finally, throughout Section \ref{sec:OrthProj} we use the following notions of uniformity. For $A,B>0$ and $\delta\in2^{-\N}$ we write $A\lessapprox_\delta B$, or $A\lessapprox B$, if for every $\epsilon>0$ there is $C_\epsilon$ (depending also on $n$ and the other fixed parameters) with $A\leq C_\epsilon\delta^{-\epsilon}B$, and $A\approx B$ if $A\lessapprox B\lessapprox A$.

\begin{definition}[Uniform sets]\label{def: uniform}
Let $T\in\N$, $\Delta:=2^{-T}$, $m\in\N$ and $\delta:=\Delta^m$. A set $P\subset\R^n$ which is a union of dyadic $\delta$-cubes is called \emph{$\{\Delta^j\}_{j=0}^m$-uniform}, or simply \emph{uniform}, if there are numbers $N_0,\dots,N_{m-1}\geq1$ such that
\[
|P\cap Q|_{\Delta^{j+1}}=N_j\qquad\text{for all }0\leq j\leq m-1\text{ and all }Q\in\cD_{\Delta^j}(P).
\]
The \emph{branching function} of a uniform set $P$ is the piecewise linear function $f_P:[0,m]\to[0,nm]$ with $f_P(0)=0$ and $f_P(j+1)-f_P(j)=\frac{1}{T}\log_2N_j$; equivalently, $|P|_{\Delta^j}=2^{Tf_P(j)}$. A \emph{uniform refinement} of a set $P$ is a uniform subset $P'\subset P$ with $|P'|_\delta\gtrapprox|P|_\delta$.
\end{definition}

Every union $P$ of dyadic $\delta$-cubes has a uniform subset $P'$ with $|P'|_\delta\geq(2T)^{-m}|P|_\delta$ (see e.g.\ \cite{orponen2022hausdorff}). Given $\epsilon>0$ and taking $T=T(\epsilon)$ large, $(2T)^{-m}\geq\delta^{\epsilon}$, so every such $P$ has a uniform refinement. In the proofs below we always allow such losses. The same notions apply to sets of directions in $\S^{n-1}$ and to families of tubes (via their direction sets and the dyadic $\Delta^j$-tubes containing them). We call a shading $Y(T)\subset T$ \emph{uniform} if it is uniform as a subset of $\R^n$, and we say that a family of shadings has a \emph{common branching function} if they are all uniform with the same $f$.

\section{Radial Projections} \label{sec:RadProj}

In this section, we obtain improved radial projection estimates in $\R^n.$

\subsection{In the plane} \label{sec:2DRadProj}

In the plane, we prove the following thin tubes result.

\begin{corollary}\label{cor:thin tubes 2D}
    Let $s, t \in (0, 2)$, and suppose $\mu, \nu\in \mathcal P(\R^2)$ are measures which satisfy the $s$-dimensional and $t$-dimensional Frostman condition respectively, or alternatively $\cE_s (\mu), \cE_t (\nu) < \infty$. If $\mu, \nu$ don't simultaneously give full measure to any line, then $(\mu, \nu)$ has $\sigma$-thin tubes for all $0 \leq \sigma < \min \{ t, \frac{s+t}{2}, 1 \}$.
\end{corollary}

We prove Corollary~\ref{cor:thin tubes 2D} as a consequence of the following Furstenberg set estimate. 

\begin{definition}
    Fix $\delta\in 2^{-\mathbb{N}}, s\in [0,1], C>0,$ and $M\in \mathbb{N}$. We say that a pair $(\mathcal{P}, \mathcal{T})\subset \mathcal{D}_{\delta}\times \mathcal{T}^{\delta}$ is a $(\delta, s, C, M)$\emph{-nice configuration} if for every $p\in \mathcal{P}$ there exists a $(\delta, s, C)$-set $\mathcal{T}(p)\subset \mathcal{T}$ with $|\mathcal{T}(p)|\sim M$ and such that $T\cap p\neq \emptyset$ for all $T\in \mathcal{T}(p)$. 
\end{definition}

\begin{theorem}[Theorem 4.1, \cite{KWFurstenberg}]\label{Thm: Furstenberg}
   For every $\eps > 0$, there exists $\eta = \eta(\eps,s,t) > 0$ such that the following holds for any $ \delta < \delta_0(s, t, \epsilon)$. Let $(\cP, \cT)$ be a $(\delta, s, \delta^{-\eta}, M)$-nice configuration with $s\in (0, 1]$, and let $\cP$ be a $(\delta, t, \delta^{-\eta})$-set with $t\in (0, 2]$. Then
    \[
    |\cT|_{\delta} \gtrsim_\eps \delta^{-\min\{t,\frac{s+t}{2},1\}+\eps} M.
    \]
\end{theorem}

We briefly recall the following two results from \cite{orponen2022kaufman} that we will use to deal with two special cases in the proof of Corollary \ref{cor:thin tubes 2D}.

\begin{corollary}[Corollary 2.25, \cite{orponen2022kaufman}] \label{cor: OSWradialproj}
    Let $s\in (0,1]$, and let $\mu,\nu \in \mathcal P(\R^2)$ be measures which satisfy the $s$-dimensional Frostman condition $\mu(B(x,r)) \lesssim r^s$ and $\nu(B(x,r)) \lesssim r^s$ for all $x\in \R^2$ and $r>0$. Assume that $\mu(\ell) \nu(\ell) <1$ for every line $\ell \subset \R^2$. Then $(\mu,\nu)$ has $\sigma$-thin tubes for all $0 \leq \sigma < s$.
\end{corollary}

\begin{theorem}[Theorem 3.17, \cite{orponen2022kaufman}] \label{oswThm1.2}
    Let $s\in [0,2]$, $t\in (1,2]$, and $\mu,\nu$ satisfy the $s$-dimensional and $t$-dimensional Frostman condition respectively, or alternatively $\mathcal E_s(\mu),\mathcal E_t(\nu) < \infty$. Then $(\mu, \nu)$ has $\sigma$-thin tubes for every $0 \leq \sigma < \min\{s+t-1,1\}$.
\end{theorem}

\begin{proof}[Proof of Corollary~\ref{cor:thin tubes 2D}]
Without loss of generality, we may assume $\mu$ is $s$-Frostman and $\nu$ is $t$-Frostman, and $\mathrm{dist}(\supp \mu, \supp \nu) \geq c_0$ for some $c_0>0$. The first condition follows as given $\mathcal{E}_s(\mu),\mathcal E_t(\nu) <\infty$, for all $\epsilon>0$ there exist Borel sets $A,B$ with $\mu(A) \geq 1-\epsilon$ and $\nu(B) \geq 1-\epsilon$ such that $\mu|_A,\nu|_B$ satisfy the $u$-Frostman condition. The second condition follows as given $\mathcal{E}_s(\mu)< \infty$, there exists $p_1,p_2\in \supp \mu$ distinct. Thus, fixing any $q\in \supp \nu$, $q \neq p_i$ for some $i$. Then, one can take $c_0 = |p_i - q|/3$, $A = B(p_i,c_0)$, and $B = B(q,c_0)$. By the definition of support, $\mu(A),\nu(B)>0$. Thus, we can consider $\mu':= \frac{\mu|_A}{\mu(A)}$ and $\nu' := \frac{\nu|_B}{\nu(B)}$. 

Finally, we claim that up to making $A$ or $B$ slightly smaller, $\mu'(\ell) \nu'(\ell)<1$. If $\nu'(\ell)<1$ for all lines $\ell$, the claim holds. Otherwise, take $\ell$ such that $\nu'(\ell) = 1$. Since $\mu(\ell)\nu(\ell)<1$, at least one of $\mu(\ell)<1,\nu(\ell)<1$ holds. So, without loss of generality, assume $\mu(\ell) < 1.$ Thus, $\mu(\{x : \mathrm{dist}(x, \ell)>\eta\}) >0$ for some $\eta>0$ by the monotone convergence theorem. Therefore, replacing $A$ by $A' := \{x\in \supp \mu : \mathrm{dist}(\cdot, \ell)>\eta\}$, $\mathrm{dist}(A',B)\geq \eta$ and $\mu'(\ell) = 0$ by construction. Since $\nu'$ gives all of its mass to $\ell$, this concludes the proof of the claim. Thus, without loss of generality, assume $\mu$ is $s$-Frostman, $\nu$ is $t$-Frostman, and $\mathrm{dist}(\supp \mu, \supp \nu)\geq c_0$.

    The case $s\geq t$ follows directly from Corollary~\ref{cor: OSWradialproj}. Indeed, fix $\sigma <u < \min\{t,1\}$. Then, $\mu|_A,\nu|_B$ satisfy the $u$-Frostman condition. Moreover, since $\mu,\nu$ don't simultaneously give full measure to any line, $\mu'(\ell)\nu'(\ell) < 1$ for every line $\ell \subset \R^2$ (taking $\epsilon$ sufficiently small). Therefore, applying Corollary~\ref{cor: OSWradialproj} to $\mu'=\frac{\mu|_A}{\mu(A)}$ and $\nu' = \frac{\nu|_B}{\nu(B)}$, it follows that $(\mu',\nu')$ have $\sigma$-thin tubes. It follows directly that $(\mu,\nu)$ thus have $\sigma$-thin tubes. Since $\sigma< \min\{t,1\}$ was arbitrary, this completes the case $s\geq t$. So, we can assume $s < t$. Then, the case $2 \leq s+t$ follows from Theorem \ref{oswThm1.2}.

    Therefore, we only need consider the case where $s+t< 2$ and $s<t$, in which we want to show $(\mu,\nu)$ has $\sigma$-thin tubes for all $\sigma < \frac{s+t}{2}$. By Corollary~\ref{cor: OSWradialproj}, $(\nu,\mu)$ has $(s-\eps, K, c)$-thin tubes for any small $\eps>0$ and some $K=K(\eps, s)$. In other words, given $X:=\supp (\mu)$  and $Y:= \supp (\nu)$, there exists $G\subset X\times Y$ Borel with $\mu\times \nu (G)\geq c$ such that $\mu(T\cap G|^y) \leq K r^{s-\eps}$  for all $r>0$ and all $r$-tubes $T$ containing $y$. Then, for any $x\in X$, define 
      \[
      \cT_x^\de:=\{ T\in \cT^{\delta}: \nu(T\cap G|_x)\geq \delta^{\sigma} \}
      \]
    and 
    \[
    H_\de := \{(x,y) \in G : y\in T \text{ for some } T\in \mathcal T_x^\de\}.
    \]

\begin{claim} \label{radproj-claim}
    For sufficiently small $\epsilon>0$, there exists $\de_0 = \de_0(\epsilon, s, t, \sigma, K, c_0)>0$ such that 
    \[
    (\mu \times \nu)(H_\de) \leq \epsilon |\log \de|^{-2} \quad \text{ for every dyadic } \de \in (0,\de_0).
    \]
\end{claim}

We will prove this claim by reaching a contradiction with the Furstenberg set estimate, but let us see why this claim completes the proof. In particular, we verify that $(\mu,\nu)$ have $\sigma$-thin tubes. By shrinking $\de_0$ if necessary, we may assume that $\sum_{j > \log \de_0^{-1}} j^{-2} \leq 1$. Setting
\[
G' = G\setminus \bigcup_{\de < \de_0 \text{ dyadic}} H_\de,
\]
by the claim, 
\[
\mu \times \nu (G') \geq c - \sum_{j > \log \de_0^{-1}} \epsilon j^{-2} \geq c-\epsilon.
\]
Given $x\in X$, let $r\in (0,1]$ and $T$ be an $r$-tube with $x\in T$. If $r< \de_0$ is dyadic, $T\notin \cT_x^r$; otherwise, $y\in T\cap G|_x$ would have $(x,y) \in H_r.$ Hence, 
\[
\nu(T \cap G'|_x) \leq \nu(T\cap G|_x)< r^\sigma.
\]
If $r\geq \de_0$, then trivially
\[
\nu (T\cap G'|_x) \leq 1 \leq \de_0^{-\sigma} r^\sigma.
\]
For general $r$, $r$ lies between two dyadic scales and $T$ is contained in a tube of the next dyadic scale up, giving at worst a factor of $2^\sigma$. Thus, $(\mu,\nu)$ has $(\sigma, 2^\sigma \max\{1,\de_0^{-\sigma}\},c-\epsilon)$-thin tubes. Sending $\epsilon \searrow 0$ and $\sigma\nearrow \frac{s+t}{2}$ completes the proof. Thus, it suffices to prove the claim. \end{proof}

\begin{proof}[Proof of Claim \ref{radproj-claim}]
Suppose that the claim fails, and fix a dyadic $\de < \de_0$ such that $(\mu \times \nu)(H_\de) > \epsilon |\log \de|^{-2}:=\rho$. Let $H := H_\de$ and $\cT_x := \cT_x^\de$. 

Since $\mathrm{dist}(X,Y)\geq c_0$, the sets $\{T \cap G|_x\}_{T\in \cT_x}$ have multiplicity $\lesssim_{c_0} 1$. We refer to this as bounded multiplicity throughout the proof. Thus, since these tubes are contained in $H|_x$, it follows that 
\[
1\geq \nu(H|_x)\gtrsim \sum_{T\in \cT_x} \nu(T \cap G|_x) \geq |\cT_x|\de^\sigma.
\]
Therefore, for all $x\in X$, $|\cT_x|\lesssim \de^{-\sigma}$. Since $\mu(H|^y) \leq 1$, the set $$Y_1 := \{y\in Y : \mu(H|^y) \geq \rho/2\}$$ satisfies $\nu(Y_1)\geq \rho/2.$ Setting $H' := H\cap (X\times Y_1)$, it follows that $(\mu \times \nu)(H')\geq\rho/2$, so the set $$X_1 := \{x\in X: \nu(H'|_x)\geq \rho/4\}$$ satisfies $\mu(X_1)\geq \rho/4.$

Fix $x\in X_1$. Since $H'|_x = \bigcup_{T\in \cT_x} (T\cap G|_x \cap Y_1)$, bounded multiplicity gives 
\[
\sum_{T\in \cT_x} \nu(T\cap G|_x \cap Y_1)\gtrsim \nu(H'|_x) \geq \rho/4.
\]
Moreover, since $|\cT_x|\lesssim \de^{-\sigma},$ the set of tubes with $\nu(T\cap G|_x\cap Y_1)< c\rho \de^{\sigma}$ contribute at most $|\cT_x|\cdot c\rho \de^\sigma \lesssim c\rho$ which is at most half of the sum for some suitable $c>0$. Thus, discarding some tubes as necessary, we may assume $\nu(T\cap G|_x \cap Y_1)\in [c\rho \de^\sigma,1]$ for all $T\in \cT_x$. Pigeonholing, there exists a dyadic $u=u(x) \geq c\rho \de^\sigma$ and $\cT_x^u \subset \cT_x$ with 
\[
\nu(T\cap G|_x \cap Y_1) \sim u \quad \text{ for all $T\in \cT_x^u$}
\]
and 
\begin{equation} \label{eqn:radialstep}
|\cT_x^u|u \gtrsim \rho |\log \de|^{-1}.
\end{equation}
Pigeonholing over all choices of $u$, we may fix a single dyadic $u \geq c\rho \de^\sigma$ and a set $X_2 \subset X_1$ with $\mu(X_2) \gtrsim \rho |\log \de|^{-1}$ such that \eqref{eqn:radialstep} holds for all $x\in X_2.$

Let $\cT := \bigcup_{x\in X_2} \cT_x^u$ and let 
\[
w(T) = \mu(\{x\in X_2 : T\in \cT_x^u\}).
\]
Notice
\[
\sum_{T\in \cT} w(T) = \int_{X_2} |\cT_x^u|\,\mathrm{d}\mu(x).
\]
Given $\cT_x^u \subset \cT_x$, $|\cT_x^u|$ satisfies \eqref{eqn:radialstep}, and $\mu(X_2)\gtrsim \rho |\log \de|^{-1}$, it follows that 
\[
\frac{\rho^2}{u |\log \de|^2} = \frac{\rho}{|\log \de|} \cdot \frac{\rho}{u|\log \de} \lesssim  \int_{X_2} |\cT_x^u|\,\mathrm{d}\mu(x) \lesssim \de^{-\sigma}.
\]
So, pigeonholing, there exists a dyadic $w\in [\de^2 \rho^2 u^{-1} |\log \de|^{-2},1]$ and $\cT^w\subset \cT$ with $w(T) \sim w$ such that 
\begin{equation} \label{radial:step3}
\frac{\rho^2}{u |\log \de|^3} \lesssim |\cT^w| w \lesssim \de^{-\sigma.}
\end{equation}

Set 
\[
B := \{(x,y) \in X_2 \times Y_1 : \exists T\in \cT_x^u \cap \cT^w \text{ with } y\in T \cap G|_x\}.
\]
By bounded multiplicity again, 
\[
\mu \times \nu(B) \sim |\cT^w| w u \gtrsim \frac{\rho^2}{|\log \de|^3} := \rho_1 .
\]
We now pigeonhole in $y$. Letting $Y_2 = \{y \in Y: \mu(B|^y) \geq \rho_1/2\}$, as before, $\nu(Y_2)\geq \rho_1/2$ and
\[
\sum_{T\in \cT^w, y\in T} \mu(T\cap B|^y)\geq \mu(B|^y) \geq \rho_1/2.
\]
Thus, arguing as before and discarding some tubes as necessary, for all $y$ there exists dyadic $\lambda(y) \in [c\rho_1 \de, K \de^{s-\epsilon}]$ such that 
\[
\cT(y) := \{T \in \cT^w : y\in T, \mu(T\cap B|^y) \sim \lambda(y)\}, \quad \lambda(y) |\cT(y)|\gtrsim \rho_1|\log\de|^{-1}.
\]
Pigeonholing in $\lambda(y)$ and $|\cT(y)|$,  there exists $Y_3 \subset Y_2$ with $|\cT(y)|\sim M$ for all $y\in Y_3$ and 
\begin{equation}\label{eqn:radialstep2}
\nu(Y_3)\gtrsim \frac{\rho_1}{|\log \de|^2}, \quad \lambda M \gtrsim \rho_1|\log \de|^{-1}.
\end{equation}

We claim that $\cT(y)$ is a $(\de,s-\epsilon,C')$-set for all $y\in Y_3$. To see this, let $r\in [\de,1]$ and $T_0$ be an $r$-tube containing $y$. By bounded multiplicity again, 
\[
|\{T \in \cT(y) : T\subset T_0\}| \cdot \lambda \lesssim \mu(T_0 \cap G|^y) \leq K r^{s-\epsilon}.
\]
Therefore,
\[
|\{T \in \cT(y) : T\subset T_0\}| \lesssim \frac{K}{\lambda M} r^{s-\epsilon} |\cT(y)|.
\]
By \eqref{eqn:radialstep2}, the claim follows for any $C' \lesssim K\rho_1^{-1} |\log \de| \sim K \epsilon^{-2} |\log \de|^8$. Moreover, we claim that $Y_3$ contains a $(\de,t,C'')$-set. This follows immediately as $\nu$ is $t$-Frostman and $\nu(Y_3)\gtrsim \rho_1 |\log \de|^{-2}$ by construction. Therefore, there exists a $(\de,t,C'')$-set $\mathcal P \subset \mathcal D_\de(Y_3)$ for $C'' \lesssim \epsilon^{-2} |\log \de|^{O(1)}.$ 

Note that both $C'$ and $C''$ are at most $\de^{-\eta}$. Thus, since $s-\epsilon \in (0,1]$ and $t\in (0,2]$, the pair $(\mathcal P, \bigcup_{y\in \mathcal P}\cT(y))$ is a $(\de, s-\epsilon, \de^{-\eta}, M)$-nice configuration with $\mathcal P$ a $(\de, t, \de^{-\eta})$-set. Therefore, applying Theorem \ref{Thm: Furstenberg} and $s + t < 2$, it follows that 
\[
|\cT^w| \geq \bigr|\bigcup_{y\in \mathcal P} \cT(y) \bigr| \gtrsim_\epsilon \de^{-\frac{s+t}{2} + \epsilon}M.
\]
Fixing $T\in \cT(y)$, notice by bounded multiplicity that 
\[
\lambda \sim \mu(T\cap B|^y) \leq \sum_{T'\in \cT^w: T'\subset C(c_0)T } w(T') \lesssim w
\]
for sufficiently large $C(c_0)$. Thus, follows by \eqref{radial:step3} and \eqref{eqn:radialstep2} that
\[
\de^{-\frac{s+t}{2} + \epsilon} \cdot \frac{\rho_1}{w |\log \de|} \lesssim |\cT^w| \lesssim \frac{\de^{-\sigma}}{w} \implies \epsilon^2 \lesssim |\log \de|^8 \de^{\frac{s+t}{2} - \sigma -\epsilon}.
\]
This is a contradiction for $\epsilon$ sufficiently small.
\end{proof}

Let us now show that Corollary \ref{cor:thin tubes 2D} implies Theorem \ref{thm:sharp radial 2D} following the proof of \cite[Theorem 2.28]{orponen2022kaufman}.

\begin{proof}[Proof of Theorem \ref{thm:sharp radial 2D}]
We do case work on whether or not $X$ is contained in a line. If $X$ is contained in the line $\ell,$ then by assumption $\dim (Y\setminus \ell) = \dim Y.$ Thus, given $s < \dim X$ and $t< \dim Y$, $\mu,\nu$ be $s$-Frostman and $t$-Frostman with $\supp \mu \subset X \subset \ell$ and $\supp \nu \subset (Y\setminus \ell)$. By construction, $\mu$ and $\nu$ do not simultaneously give full measure to any line. Therefore, $(\mu,\nu)$ has $\sigma$-thin tubes for all $0 \leq \sigma < \min\{t,\frac{s+t}{2},1\}$. Since $s,t,\sigma$ were arbitrary, this completes the proof. 

Thus, we may assume $X$ is not contained in a line. Abbreviate $$t' := \min\{\dim Y, \frac{\dim X + \dim Y}{2}, 1\}.$$ We may assume $t'>0$ as otherwise there is nothing to prove. We first take care of the special case where 
\[
\sup_{\ell \in \mathcal A(2,1)} \dim (Y\cap \ell) \geq t'.
\]
Given this, for all $\epsilon>0$ there exists a line $\ell_\epsilon\subset \R^2$ such that $\dim (Y \cap \ell_\epsilon) \geq t'- \epsilon.$ Since $X$ is not contained in a line, we may choose $x_\epsilon\in X\setminus \ell_\epsilon$ for which 
\[
\sup_{x\in X}\dim \pi_x(Y\setminus \{x\}) \geq \sup_{\epsilon>0} \dim \pi_{x_\epsilon} (Y \cap \ell_\epsilon) = \sup_{\epsilon>0} \dim (Y\cap \ell_\epsilon) \geq t'.
\]

Otherwise, we may assume there exists $\epsilon_0>0$ such that 
\begin{equation} \label{t'-epsilon0}
\dim (Y\cap \ell) \leq t' - \epsilon_0 \quad \forall \ell \in \mathcal A(2,1).
\end{equation}
Thus, fix $s < \dim X$, $t' - \epsilon_0 <t < \dim Y$, and let $\mu,\nu\in\mathcal P(\R^2)$ with $\supp \mu\subset X$ and $\supp \nu \subset Y$ satisfying the $s$-dimensional and $t$-dimensional Frostman condition respectively. If $\mu(\ell) = 1$ for some line $\ell \subset \R^2$, then it follows from \eqref{t'-epsilon0} that $\nu(\ell) = 0$. In particular, $\nu(K) >0$ for some compact $K\subset \R^2 \setminus \ell$. Therefore, by Corollary \ref{cor:thin tubes 2D}, $(\mu|_\ell, \nu|_K)$ has $\sigma$-thin tubes for all $\sigma < \min\{t, \frac{s + t}{2},1\}$. In particular, by \eqref{thintubes-to-radial}, $\sup_{x\in X} \dim \pi_x(Y\setminus \{x\}) \geq \min\{t, \frac{s+ t}{2},1\}$. Sending $s\nearrow\dim X$, $t\nearrow \dim Y$ completes this case.

Finally, assume $\mu (\ell) < 1$ for all lines $\ell\subset \R^2$. Thus, for all $\ell$, $\mu(\ell)\nu(\ell) < 1$ for all lines $\ell$. Thus, by Corollary \ref{cor:thin tubes 2D}, $(\mu,\nu)$ has $\sigma$-thin tubes for all $\sigma < \min\{t, \frac{s+ t}{2},1\}$. As before, this completes the proof.
\end{proof}

\subsection{Higher dimensions} \label{sec:highdimRadProj}

\begin{theorem}\label{thm:sharp radial nD}
    Let $1\leq m \leq n-1$ and let $X,Y \subset\R^n$ be Borel sets such that $\dim X,\dim Y>m-1$, and if $X$ is contained in an $m$-plane $P$, $\dim (Y\setminus P ) = \dim Y$. Then,
    \begin{equation} 
    \sup_{x\in X} \dim \pi_x(Y\setminus \{x\}) \geq \min \left\{\dim Y, \frac{\dim X + \dim Y}{2}, m\right\}.
    \end{equation}
\end{theorem}

\begin{remark}
    While preparing this manuscript, we learned of another paper by Yudong Liang independently proving Theorem \ref{thm:sharp radial nD}.
\end{remark}

Again, we deduce Theorem \ref{thm:sharp radial nD} from a thin tubes version.

\begin{corollary}\label{cor:thin tubes nD}
    Let $s, t \in (m-1, n)$, and suppose $\mu, \nu$ are probability measures supported in $\R^n$ such that $\cE_s (\mu), \cE_t (\nu) < \infty$. If $\mu, \nu$ don't simultaneously give full measure to any $m$-plane, then $(\mu, \nu)$ has $\sigma$-thin tubes for all $\sigma <  \min \{ t, \frac{s+t}{2}, m\}$.
\end{corollary}

The argument is exactly the same as in \cite[Section 4]{orponen2022kaufman}, except with the stronger two-dimensional radial projection result Theorem \ref{thm:sharp radial 2D}, combined with the following slicing estimate of Ren that is exactly \cite[Proposition 4.7]{orponen2022kaufman} except the range for $s$ is loosened to $s \in (n-2, n]$. For $V\in G(n,2)$ and $x\in\R^n$, let $\mu_{V,x},\nu_{V,x}$ denote the sliced measures of $\mu,\nu$ on the affine $2$-plane $x+V$; they are defined for $(\gamma_{n,2}\times\mu)$-almost every $(V,x)$ where $\gamma_{n,2}$ is the natural measure on the affine Grassmanian, see \cite[Chapter 10]{mattila_1995}.

\begin{proposition}[{\cite[Corollary 1.2]{KevinRadialProj}}]\label{prop:slicing}
    Let $s \in (n-2, n]$, then there exists $\eps(s, n) > 0$ such that the following holds. Let $\mu, \nu$ be Borel probability measures on $\R^n$ with disjoint supports that satisfy:
    \begin{itemize}
        \item $\cE_s (\mu), \cE_s (\nu) < \infty$;
        
        \item $\dim \supp (\nu) < s + \eps(s, n)$;
        
        \item $\mu(H) \nu(H) < 1$ for all affine $(n-1)$-planes $H \subset \R^n$.
    \end{itemize}
    Then there exist subsets $A, B \subset \R^n$ with $\mu(A), \nu(B) > 0$ such that the following holds for the restrictions $\mu' = \mu|_A$, $\nu' = \nu|_B$. For almost every affine 2-plane $V \subset \R^n$, if the sliced measures $\mu'_{V,x}$, $\nu'_{V,x}$ on $W=x+V$ are non-trivial, then they don't simultaneously give full measure to any line. In other words,
    \begin{equation*}
        (\gamma_{n,2} \times \mu') \{ (V, x) : \mu'_{V,x} (\ell) \nu'_{V,x} (\ell) = \lVert \mu'_{V,x}\rVert \lVert\nu'_{V,x}\rVert > 0 \text{ for some } \ell \in \bbA(V + x, 1) \} = 0.
    \end{equation*}
\end{proposition}

We briefly sketch the argument to prove Theorem \ref{thm:sharp radial nD}, and note that the details are carefully worked out in \cite[Propositions 3.3 and 3.4]{Liang-radial}. First, by a similar argument as of \cite[Proposition 4.3]{orponen2022kaufman}, it suffices to prove the special case $m = n-1$. By the Marstrand--Mattila slicing theorem and Proposition \ref{prop:slicing}, for some restrictions $\mu', \nu'$ of $\mu, \nu$ to subsets of positive measure, we have $\cE_{s-(n-2)} (\mu'_W), \cE_{t-(n-2)} (\nu'_W) < \infty$ and the sliced measures $\mu'_W$, $\nu'_W$ don't simultaneously give full measure to any line, for $(\mu \times \gamma_{n,2})$-almost all affine 2-planes $W \subset \R^n$ such that $\mu'_W, \nu'_W \neq \emptyset$. Thus, by Corollary \ref{cor:thin tubes 2D}, we have that $(\mu'_W, \nu'_W)$ have $\min\{ t - (n-2), \frac{s+t}{2} - (n-2), 1 \}$-thin tubes. Now by \cite[Theorem 6.7]{shmerkin2021distance}, we get that $(\mu', \nu')$ have $\min \{ t, \frac{s+t}{2}, n-1 \}$-thin tubes. This means $(\mu, \nu)$ also have $\min \{ t, \frac{s+t}{2}, n-1 \}$-thin tubes, as desired.

We conclude this section by deducing Corollary \ref{intro-cor:thin tubes sphere} from Corollary \ref{cor:thin tubes nD}. We restate it here for the convenience of the reader.

\begin{corollary}\label{cor:thin tubes sphere}
Let $n\geq3$, $1\leq m\leq n-2$ and $s,t\in(m-1,n-1)$, and let $\mu,\nu$ be Borel probability measures on $\S^{n-1}$ with $\cE_s(\mu),\cE_t(\nu)<\infty$. If $\mu(V)=0$ for every $(m+1)$-dimensional subspace $V\subset\R^n$, then $(\mu,\nu)$ has $\sigma$-thin great circle tubes for all $\sigma<\min\{t,\frac{s+t}{2},m\}$. In particular,
\[
\sup_{\theta_0\in\supp\mu}\dim p_{\theta_0}\big(\supp\nu\setminus\{\pm\theta_0\}\big)\geq\min\left\{t,\frac{s+t}{2},m\right\}.
\]
\end{corollary}

\begin{proof}
Fix $0<\sigma<\min\{t,\frac{s+t}{2},m\}$, and write $X:=\supp\mu$ and $Y:=\supp\nu$. We first place ourselves in a chart in which great circles become lines. Since every line through $0$ is contained in an $(m+1)$-dimensional subspace, $\mu$ has no atoms, so $X$ is infinite. Choose $\theta_2\in Y$, and then $\theta_1\in X$ with $\theta_1\neq\pm\theta_2$. Choose a sign $\varepsilon\in\{\pm1\}$ with $\langle\theta_1,\varepsilon\theta_2\rangle\geq0$, so that $e:=(\theta_1+\varepsilon\theta_2)/|\theta_1+\varepsilon\theta_2|$ satisfies $\langle\theta_1,e\rangle>0$ and $\langle\varepsilon\theta_2,e\rangle>0$. After a rotation we may assume $e=e_n$, and we may then choose $c_0\in(0,1/4)$ and closed caps $B_1\ni\theta_1$ and $B_2\ni\theta_2$ of positive radius with $B_1\cup\varepsilon B_2\subset\{\theta_n\geq4c_0\}$. Then $\mu(B_1),\nu(B_2)>0$. Let
\[
g:\{\theta\in\S^{n-1}:\theta_n\geq c_0\}\to\R^{n-1},\qquad g(\theta):=\Big(\frac{\theta_1}{\theta_n},\dots,\frac{\theta_{n-1}}{\theta_n}\Big)
\]
be the gnomonic projection, which is bilipschitz with constants depending on $c_0$. If $V\subset\R^n$ is a linear subspace of dimension $\ell+1$, then $g$ maps $V\cap\S^{n-1}$ into the affine $\ell$-plane $\{x\in\R^{n-1}:(x,1)\in V\}$, and conversely every affine $\ell$-plane $P\subset\R^{n-1}$ is of this form, with $V$ the span of $\{(x,1):x\in P\}$. In particular, $g$ maps great circles into lines.

Let $\mu_1:=g_\#(\mu|_{B_1})/\mu(B_1)$ and $\nu_1:=g_\#\big((\varepsilon\,\cdot)_\#(\nu|_{B_2})\big)/\nu(B_2)$, where $(\varepsilon\,\cdot)$ denotes the map $\theta\mapsto\varepsilon\theta$. Since $g$ is bilipschitz, $\cE_s(\mu_1),\cE_t(\nu_1)<\infty$. If $P\subset\R^{n-1}$ is an affine $m$-plane and $V$ is the corresponding $(m+1)$-dimensional subspace, then $\mu_1(P)\leq\mu(V)/\mu(B_1)=0$. Hence $\mu_1$ and $\nu_1$ do not simultaneously give full measure to any $m$-plane, and since $m\leq(n-1)-1$ and $s,t\in(m-1,n-1)$, Corollary \ref{cor:thin tubes nD} in $\R^{n-1}$ shows that $(\mu_1,\nu_1)$ has $(\sigma,K_1,c_1)$-thin tubes for some $K_1,c_1>0$, with a Borel set $G_1$. Let
\[
G:=\{(\theta_0,\theta)\in(B_1\cap X)\times(B_2\cap Y):(g(\theta_0),g(\varepsilon\theta))\in G_1\},
\]
so that $(\mu\times\nu)(G)=\mu(B_1)\nu(B_2)(\mu_1\times\nu_1)(G_1)\geq c_1\mu(B_1)\nu(B_2)$.

It remains to verify the tube condition. Let $\theta_0\in X$, $r>0$, and let $\Gamma\ni\theta_0$ be a $2$-dimensional subspace. We may assume $\theta_0\in B_1$, since otherwise $G|_{\theta_0}=\emptyset$, and $r<c_0$, since otherwise the bound is trivial after enlarging the constant. Note that $\Gamma^{(r)}$ is invariant under $\theta\mapsto-\theta$. If $\theta\in\Gamma^{(r)}\cap G|_{\theta_0}$, then $\varepsilon\theta\in\Gamma^{(r)}$ and $(\varepsilon\theta)_n\geq4c_0$, so the nearest point $\theta^*$ of $\Gamma\cap\S^{n-1}$ to $\varepsilon\theta$ satisfies $|\varepsilon\theta-\theta^*|\leq2r$ and $\theta^*_n\geq c_0$. Since $g$ is Lipschitz on $\{\theta_n\geq c_0\}$, it follows that $g(\varepsilon\theta)$ lies within distance $O(r)$ of the line containing $g(\Gamma\cap\S^{n-1}\cap\{\theta_n\geq c_0\})$, which passes through $g(\theta_0)$. As $g(B_1\cup\varepsilon B_2)$ is bounded, $g(\varepsilon\theta)$ lies in an $O(r)$-tube $T$ containing $g(\theta_0)$, and $T$ does not depend on $\theta$. Hence
\[
\nu(\Gamma^{(r)}\cap G|_{\theta_0})\leq\nu(B_2)\,\nu_1\big(T\cap G_1|_{g(\theta_0)}\big)\lesssim K_1r^\sigma,
\]
so $(\mu,\nu)$ has $\sigma$-thin great circle tubes.

Finally, suppose that $(\mu,\nu)$ has $(\sigma,K,c)$-thin great circle tubes with a set $G$. By Fubini's theorem, there is $\theta_0\in X$ with $\nu(G|_{\theta_0})>0$. Letting $r\to0$ in the tube condition shows that $\nu(G|_{\theta_0}\cap\{\pm\theta_0\})=0$, so by inner regularity there is a compact set $F\subset G|_{\theta_0}\setminus\{\pm\theta_0\}$ with $\nu(F)>0$. If $\theta\in F$ and $\phi\in\S^{n-1}\cap\theta_0^\perp$ satisfy $|p_{\theta_0}(\theta)-\phi|\leq r$, then with $\Gamma:=\langle\theta_0,\phi\rangle$,
\[
\dist(\theta,\Gamma)=|P_{\theta_0}(\theta)|\dist\big(p_{\theta_0}(\theta),\R\phi\big)\leq r.
\]
Hence $(p_{\theta_0})_\#(\nu|_F)(B(\phi,r))\leq\nu(\Gamma^{(r)}\cap G|_{\theta_0})\leq Kr^\sigma$, so $\dim p_{\theta_0}(F)\geq\sigma$, and $p_{\theta_0}(F)\subset p_{\theta_0}(Y\setminus\{\pm\theta_0\})$. Letting $\sigma\nearrow\min\{t,\frac{s+t}{2},m\}$ completes the proof.
\end{proof}

\section{Orthogonal Projections} \label{sec:OrthProj}

\subsection{Discretized Slicing} \label{sec:DiscSlicing}

The following proposition that shows discretized slicing is surprising, yet the proof is elementary---only making use of Orponen's radial projection theorem and a Mattila slicing argument.

For a set $A$, let $\mu|_A$ denote the restriction of $\mu$ to $A$, and $\mu_A = \frac{1}{\mu(A)} \mu|_A$ denote the normalized restriction to $A$. We use the standard normalized surface-area measure for $\mathbb{S}^{n-1}$. Suppose $\T$ is a set of convex sets and, to simplify the notation, let $\cup \T$ denote $\bigcup_{T\in \T} T$. 

We prove a discretized slicing theorem for radial projections that will be used for improved orthogonal projection estimates. 
\begin{proposition}\label{prop: radialslicing}
	Let $s\in(n-1,n], \epsilon>0$ and $\mu_i$ be Borel probability measures on $B^n(0,1)$ with $\mc{E}_s(\mu_i)\leq \delta^{-\epsilon}$, for $i=1,2$,  and $\dist (\supp \mu_1, \supp \mu_2)\sim 1$.   Then there exist  constants $C_s, C_l, C_e>1$ depending only on $n$ and $s$  such that the following holds for $\delta>0$ sufficiently small. 
	
	For each $x\in \supp \mu_1$, let $\cT_x$ be a set of $\delta$-tubes through $x$ (that is, $\delta$-neighborhoods of lines through $x$, intersected with $B^n(0,2)$) such that each $\delta$-ball in $\supp\mu_2$ intersects  at least one and $\lesssim 1$ many $\delta$-tubes in $\cT_x$.  	Let 
	\begin{equation} \label{eq: Txbad}
		\cT_x^{\mathrm{bad}}=\{ T\in \cT_x: \mu_2(T)< \delta^{n-1+C_s\epsilon}, \mu_2(4T)> \delta^{n-1-C_l\epsilon}, \text{ or } \mc{E}_{s-(n-1)} (\mu_{2, 2T})\geq \delta^{-C_e\epsilon}\}.
		\end{equation}
		Then there exists $E \subset \supp \mu_1$, $\mu_1(E)\geq 1-\delta^{\epsilon}$ such that for any $x\in E$,
        \[
        \mu_2(\cup\cT_x^{\mathrm{bad}}) \leq \delta^{\epsilon}.
        \]
\end{proposition}
\begin{proof}
	For each $x\in \supp \mu_1$, define 
	\[
	\cT_x^{\mathrm{small}}:=\{ T\in \cT_x: \mu_2(T) \leq \delta^{(n-1)+C_s\epsilon}\},
	\]
	\[
	\cT_x^{\mathrm{large}}:=\{ T\in \cT_x: \mu_2(4T) \geq \delta^{(n-1)-C_l \epsilon}\}, 
	\]
	\[
	\cT_x^{\mathrm{energetic}}:=\{ T\in \cT_x: \mc{E}_{s-(n-1)} (\mu_{2, 2T})\geq \delta^{-C_e \epsilon}\},
	\]
	\[
	\cT_x^{\mathrm{dual}}:=\{ T\in \cT_x:  \exists \rho \in (\delta, 1) \text{ such that } \mu_1(N_\rho T) > \rho^{n-1} \delta^{-C_d\epsilon}\}
	\]
	where $C_d>1$ is a constant to be determined. 
	
	By definition, 
	\[
	\cT_x^{\mathrm{bad}} \subset \cT_x^{\mathrm{small}}\bigcup \cT_x^{\mathrm{large}} \bigcup \cT_x^{\mathrm{energetic}}, 
	\]
	we introduced $\cT_x^{\mathrm{dual}}$ because we are going to bound $\cup \cT_x^{\mathrm{energetic}}$ by 
	\begin{equation}\label{eq: Tenergetic}
	\cup \cT_x^{\mathrm{energetic}} \subset \left( \cup (\cT_x^{\mathrm{energetic}}  \setminus  \cT_x^{\mathrm{dual} })\right)  \bigcup \left( \cup \cT_x^{\mathrm{dual}} \right).
	\end{equation}
	
	First,  for any $x\in \supp \mu_1$, we can  bound $\cup \cT_x^{\mathrm{small}}$ by 
	\begin{equation}\label{eq: small}
	\mu_2(\cup\cT_x^{\mathrm{small}}) \lesssim |\cT_x| \cdot \delta^{(n-1)+C_s\epsilon} \lesssim \delta^{C_s\epsilon}, 
	\end{equation}
	since $|\cT_x|\lesssim\delta^{-(n-1)}$ by the bounded overlap of the tubes in $\cT_x$ on $\supp\mu_2$.
	
	Second, to bound $\mu_2(\cup \cT_x^{\large})$, we shall apply Orponen's radial projection theorem \cite[(3.6)]{OrponenRadProjSmoothness}: for any $2(n-1)-s<t< n-1$, there exists $p\in (1,2)$ (here $p$ is explicit and depends only on $s, t,n$, see \cite[(3.5)]{OrponenRadProjSmoothness}) such that 
	\begin{equation}\label{eq: Lpradialproj}
		\int \|\pi_x \#\mu_{2, x}\|_{L^p(\S^{n-1})}^p \mathrm{d}\mu_1(x) \lesssim \mc{E}_t(\mu_1)^{1/2p} \mc{E}_s(\mu_2)^{1/2}.
	\end{equation}
	The left-hand side of \eqref{eq: Lpradialproj} is $\geq \mu_2(\cup \cT_x^{\mathrm{\large}}) \cdot \delta^{-C_l \epsilon (p-1)}$ and the right-hand side is $\lesssim \delta^{-\epsilon (1+1/p)/2}$ since $\mc{E}_t(\mu_1)\lesssim \mc{E}_s(\mu_1)$ for $t<n-1<s$. 
	Hence, by Markov's inequality, outside a set $E_2$ of measure $\mu_1(E_2) \leq \delta^{2\epsilon}$, 
	\begin{equation}\label{eq: large}
	\mu_2( \cup \cT_x^{\mathrm{large}}) \lesssim \delta^{\epsilon [-2 - (1+1/p)/2+ C_l(p-1)]  }\leq \delta^{2\epsilon}
	\end{equation}
	if we choose $C_l$ sufficiently large depending on $p$. 

	To bound $\cT_x^{\mathrm{energetic}}$, recalling \eqref{eq: Tenergetic}, we first bound $\cT_x^{\mathrm{dual}}$ by Orponen's radial projection theorem and Fubini. Now we turn to the details. For any $y\in \supp \mu_2$, let $\cT_y$ be the set of $\delta$-tubes through $y$ such that each $\delta$-ball in $\supp \mu_1$  intersects at least one and $\lesssim 1$ many $\delta$-tubes in $\cT_y$ and define
	\[
	\cT_y^{\mathrm{large}} :=\{ T\in \cT_y:   \exists \rho \in (\delta, 1) \text{ such that } \mu_1(N_\rho T)   > \rho^{n-1} \delta^{-C_d\epsilon}\}.
	\]
	Then 
	\[
	\cT_{1} :=\bigcup_{y\in \supp \mu_2} \cT_y^{\mathrm{large}} = \bigcup_{x\in \supp \mu_1} \cT_x^{\mathrm{dual}}.
	\]
	Let 
	\[ \Omega = \{ (x,y)\in \supp \mu_1\times \supp \mu_2: \exists T\in \cT_1  \text{ such that both } x, y\in T\}. \]
	Then Orponen's radial projection theorem (the roles of $\mu_1$ and $\mu_2$ are switched from \eqref{eq: Lpradialproj})
	\[
		\int \|\pi_y \# \mu_{1,y} \|_{L^p(\S^{n-1})}^p \mathrm{d}\mu_2(y) \lesssim \mc{E}_{s}(\mu_2)^{1/2p} \mc{E}_s(\mu_1)^{1/2}
	\]
	implies that when $C_d$ is a sufficiently large constant (depending on $p$, which in term depends on $s$ and $n$), 
	\[
	\mu_1\times \mu_2(\Omega) \leq \delta^{10\epsilon}. 
	\]
By Fubini, we have 
\begin{equation}\label{eq: dual}
	\mu_1(E_1) \leq \delta^{7\epsilon} \quad \text{ where } E_1:=\{x: \mu_2(\cup\cT_x^{\mathrm{dual}} ) > \delta^{2\epsilon} \}. 
\end{equation}

Finally, we bound the remaining term. Letting
\[
\cT_x^{\mathrm{remain}}= \cT_x^{\mathrm{energetic}}\setminus (\cT_x^{\mathrm{dual}}\cup \cT_x^{\mathrm{small}}\cup \cT_x^{\mathrm{large}}),
\]
we are going to show that 
\[
	\mu_2(\cup \cT_x^{\mathrm{remain}}) \leq \delta^{2\epsilon}
\]
for all $x$ outside a set of $\mu_1$-measure at most $\delta^{2\epsilon}$, provided $C_e\geq 2C_s+C_d+C_l+5$.
	For any $x\in \supp \mu_1$, recall $\mu_{2}|_{2T}$ is $\mu_2$ restricted on $2T$, and define 
\[
f(x)=\sum_{T\in \cT_x^{\mathrm{remain}}} \mc{E}_{s-(n-1)} (\mu_{2}|_{2T}).
\]
Let $\varphi(x,y,z)= 1$ if there exists $T\in \cT_x^{\mathrm{remain}}$ such that $y,z\in 2T$ and $\varphi(x,y,z)=0$ otherwise.  Then for a fixed pair $(y,z)\in \supp \mu_2\times \supp \mu_2$, 
\[
	\int \varphi(x,y,z) \mathrm{d}\mu_1(x) \lesssim  \frac{\delta^{n-1 - C_d\epsilon}}{|y-z|^{n-1}}. 
\]  
	We have 
\begin{align*}
	\int  f(x) \mathrm{d}\mu_1(x)  & \lesssim \iiint \frac{\mathrm{d}\mu_2(y) \mathrm{d}\mu_2(z)}{|y-z|^{s-(n-1)}}  \varphi(x,y,z) \mathrm{d}\mu_1(x) \\
	&\lesssim  \delta^{n-1-C_d\epsilon} \iint \frac{\mathrm{d}\mu_2(y)\mathrm{d}\mu_2(z)}{|y-z|^s}\\
	&\lesssim \delta^{n-1-C_d\epsilon} \mc{E}_s(\mu_2)\lesssim \delta^{n-1-(C_d+1)\epsilon}.
\end{align*}
By Markov's inequality, outside an exceptional set $E_1'$ of $\mu_1$-measure $\leq \delta^{2\epsilon}$, 
\begin{equation}\label{eq: fx}
f(x) \lesssim \delta^{n-1 - (C_d+3)\epsilon}.
\end{equation}
Recall $\mu_{2, 2T} =\frac{\mu_{2}|_{2T}}{\mu_2(2T)}$. Since $T\in \cT_x^{\mathrm{remain}}$ implies $T\in\cT_x^{\mathrm{energetic}}$ and $T\notin \cT_x^{\mathrm{small}}$, we have 
\[
\mc{E}_{s-(n-1)} (\mu_{2}|_{2T}) =\mu_2(2T)^{2} \mc{E}_{s-(n-1)} (\mu_{2, 2T}) \geq  \delta^{2(n-1) +(2C_s-C_e) \epsilon}.
\]
Comparing with \eqref{eq: fx}, this implies 
\[
	 |\cT_x^{\mathrm{remain}}|_{\delta} \lesssim  \delta^{-(n-1) +(C_e -2C_s -C_d-3)\epsilon}.
\]
Since $T\in \cT_x^{\mathrm{remain}}$ implies $T\notin \cT_x^{\mathrm{large}}$, each such $T$ satisfies $\mu_2(T)\leq\mu_2(4T)<\delta^{n-1-C_l\epsilon}$, and therefore 
\begin{equation}\label{eq: remain}
	\mu_2(\cup \cT_x^{\mathrm{remain}})\lesssim \delta^{(C_e-2C_s-C_d-C_l-3)\epsilon}\leq \delta^{2\epsilon} \qquad (x\notin E_1'). 
\end{equation}
The conclusion follows by combining \eqref{eq: small}, \eqref{eq: large}, \eqref{eq: dual} and \eqref{eq: remain}, with $E:=\supp\mu_1\setminus(E_1\cup E_1'\cup E_2)$: indeed, $\mu_1(E_1\cup E_1'\cup E_2)\leq\delta^{7\epsilon}+2\delta^{2\epsilon}\leq\delta^\epsilon$, and for $x\in E$ we have $\cT_x^{\mathrm{bad}}\subset\cT_x^{\mathrm{small}}\cup\cT_x^{\mathrm{large}}\cup\cT_x^{\mathrm{dual}}\cup\cT_x^{\mathrm{remain}}$, so that $\mu_2(\cup\cT_x^{\mathrm{bad}})\lesssim\delta^{C_s\epsilon}+3\delta^{2\epsilon}\leq\delta^\epsilon$ for $\delta$ small, provided $C_s\geq 2$. 
\end{proof}

We interpret Proposition~\ref{prop: radialslicing} in terms of $(\delta, s)$-sets. 
\begin{corollary}\label{cor: radialslicing}
	Let $s\in (n-1, n], \epsilon>0$. Then there exists $C=C(s,n)>1$ such that the following holds for all $\delta>0$ sufficiently small. 
	
	Let $E_1, E_2\subset B^n(0,10)$ be $(\delta, s, \delta^{-\epsilon})$-sets with $\dist(E_1, E_2)\sim 1$. Then there exists $E_1'\subset E_1, |E_1'|_{\delta}\geq (1-\delta^{\epsilon})|E_1|_{\delta}$ such that for all $x\in E_1'$, there exists a set $\cT_{x, \mathrm{good}}$ of $\delta$-tubes passing through $x$ such that for each $T\in \cT_{x,\mathrm{good}}$, $2T\cap E_2$ contains a $(\delta, s-(n-1), \delta^{-C\epsilon})$-set $Y(T)$, which is a union of $\delta$-balls, with 
	\begin{enumerate}
\item \label{it: sizeYT} $ |Y(T)|_{\delta} \in (\delta^{n-1+C\epsilon}|E_2|_{\delta}, \delta^{n-1-C\epsilon}|E_2|_{\delta})$, 
\item \label{it: YTmajor} $|(E_2\cap 2T) \setminus Y(T)|_{\delta}\leq \delta^{\epsilon} |Y(T)|_{\delta}$, 
\item \label{it: goodfraction} $|\bigcup_{T\in \cT_{x, \mathrm{good}}}Y(T)|_{\delta} \geq (1-\delta^{\epsilon})|E_2|_{\delta}$. 
\end{enumerate}
\end{corollary}
\begin{proof}
	Let $\mu_i$ be the uniform probability measure on $E_i$, for $i=1,2$. Then $\mc{E}_s(\mu_i) \lesssim  \delta^{-\epsilon} \log (1/\delta) \leq \delta^{-2\epsilon}$.  Apply Proposition~\ref{prop: radialslicing} to $(\mu_1, \mu_2)$ with $2\epsilon$ in place of $\epsilon$ to find a set $E_1'\subset E_1$, $\mu_1(E_1')\geq 1-\delta^{2\epsilon}$ such that for any $x\in E_1'$, the set $\cT_{x,\mathrm{bad}}$ defined in \eqref{eq: Txbad} satisfies 
	\[
	\mu_2(\cup\cT_{x, \mathrm{bad}}) \leq \delta^{2\epsilon}. 
	\]
	Let $C= 20C_e$ (from the proof of Proposition~\ref{prop: radialslicing}, $C_e> C_s, C_l$). Let $\cT_x$ be a family of $\delta$-tubes through $x$ as in Proposition~\ref{prop: radialslicing} whose union covers $E_2$, define $\cT_{x,\mathrm{good}}=\cT_x\setminus \cT_{x, \mathrm{bad}}$. For each $T\in \cT_{x, \mathrm{good}}$, let 
	\begin{equation}\label{eq: YT}
		Y(T):=\{ y: \exists \text{ a }\delta\text{-ball } p\subset 2T \text{ containing }y \text{ and } \int \frac{\mathrm{d}\mu_{2, 2T}(z)}{|y-z|^{s-(n-1)} } \leq \delta^{-8C_e\epsilon}\}.
	\end{equation}
We have 
\begin{equation} \label{eq: largeshading}
	\mu_{2, 2T}(Y(T))\geq 1-\delta^{ 4C_e\epsilon}
	\end{equation}
	 since 
		\[
		\int \frac{\mathrm{d}\mu_{2, 2T}(y) \mathrm{d}\mu_{2, 2T}(z)}{|y-z|^{s-(n-1)}} \leq \delta^{-2C_e\epsilon}.
		\]
		(by Markov's inequality, the complement of $Y(T)$ has $\mu_{2,2T}$-measure at most $\delta^{8C_e\epsilon}\cdot\delta^{-2C_e\epsilon}=\delta^{6C_e\epsilon}$). This shows Conclusion~\eqref{it: YTmajor}.
The shading $Y(T)$ also satisfies the nonconcentration condition 
\begin{equation}\label{eq: ball}
	\mu_{2, 2T}(Y(T)\cap B_\rho) \leq \rho^{s-(n-1)} \delta^{-10C_e\epsilon}.
\end{equation}
To see this, if there exists $B_{\rho}$ such that $\mu_{2,2T}(Y(T)\cap B_\rho) > \rho^{s-(n-1)} \delta^{-10C_e\epsilon}$, then by pigeonholing, there exists $y\in Y(T)\cap B_\rho$, 
		\[
		\mu_{2, 2T}(B(y, \rho)\cap Y(T)) \geq \frac{1}{10} \mu_{2, 2T}(Y(T)\cap B_\rho) \gtrsim \rho^{s-(n-1)} \delta^{-10C_e\epsilon}. 
		\]
		By the definition of $Y(T)$, we have the contradiction
		\[
 \delta^{-10C_e\epsilon} \lesssim \frac{\mu_{2, 2T}(B(y,\rho))}{\rho^{s-(n-1)}} \\
  \leq \int_{B(y, \rho)} \frac{\mathrm{d}\mu_{2,2T}(z)}{|y-z|^{s-(n-1)}} \leq \delta^{-8C_e\epsilon}. 
		\]
		
	Since $Y(T)$ is a union of $\delta$-balls, \eqref{eq: largeshading} and  \eqref{eq: ball} imply 
	\begin{align*}
		|Y(T)\cap B_\rho|_{\delta} & \approx \frac{|Y(T)\cap B_\rho|}{\delta^n} = \frac{\mu_2 (Y(T)\cap B_\rho)\cdot |E_2|}{ \delta^n } \\
		& \lesssim \rho^{s-(n-1)} \delta^{-10C_e\epsilon} \frac{\mu_2(Y(T))\cdot |E_2|}{\delta^n} \approx \rho^{s-(n-1)} \delta^{-10C_e\epsilon} |Y(T)|_{\delta}. 
	\end{align*}
	Thus $Y(T)$ is a $(\delta, s-(n-1), \delta^{-C\epsilon})$-set. 
	
	Conclusion~\ref{it: sizeYT} is satisfied since $T\notin \cT_{x, \mathrm{bad}}$, see \eqref{eq: Txbad} for the definition. 
	
	To show Conclusion~\ref{it: goodfraction}, it suffices to prove 
	\[
	|(E_2\cap 2T)\setminus Y(T)|_{\delta} \lesssim \delta^{n-1 +2\epsilon}|E_2|_{\delta}
	\]
	since, as the tubes in $\cT_x$ cover $E_2$, $|\cT_x|\lesssim\delta^{-(n-1)}$, and $\mu_2(\cup\cT_{x,\mathrm{bad}})\leq\delta^{2\epsilon}$, 
	\[
	|\bigcup_{T\in \cT_{x,\mathrm{good}}} Y(T)|_{\delta} \geq |E_2|_{\delta} - \big|E_2\cap\textstyle\bigcup\cT_{x,\mathrm{bad}}\big|_\delta - \sum_{T\in \cT_{x, \mathrm{good}}} |(E_2\cap 2T)\setminus Y(T)|_{\delta} \geq (1-\delta^{\epsilon}) |E_2|_{\delta}. 
	\]
	Indeed, by \eqref{eq: largeshading}, we have 
	\[
	|(E_2\cap 2T)\setminus Y(T)|\leq \delta^{4C_e\epsilon} |2T\cap E_2|.
	\]
	Since any $y\in (E_2\cap 2T)\setminus Y(T)$ implies the $\delta$-ball in $E_2$ containing $y$ is contained in $4T\cap E_2$, we have 
	\begin{align*}
		|(E_2\cap 2T)\setminus Y(T)|_{\delta} & \lesssim \delta^{4C_e\epsilon} \mu_2(4T) |E_2|_{\delta} \\
		&\lesssim \delta^{n-1 -2C_l \epsilon +4C_e\epsilon} |E_2|_{\delta} \lesssim \delta^{n-1 + 2\epsilon}|E_2|_{\delta}.
			\end{align*}
This finishes the proof. 
\end{proof}

\subsection{Improved orthogonal projection estimates} \label{sec:nDproj}

We begin by recalling the notation of our main orthogonal projection result. For any $\theta\in \S^{n-1}$, let $P_{\theta}: \R^n\rightarrow \theta^{\perp}\simeq \mathbb{R}^{n-1}$ denote orthogonal projection onto $\theta^\perp$.  Given $s\in (0, n-1], t\in (0, n]$, and $0\leq k\leq n-1$, let $$\beta_{n, k}(t,s):= t+\frac{-t+\max\{s-k, 0\}+k}{n-k}$$ and let 
\begin{equation} \label{eq: beta}
	\beta_n(t,s):= \min \{ t, \min_{0 \leq k \leq n-1} \beta_{n,k}(t,s)\}.\end{equation} 
	
\begin{theorem}\label{thm: proj}
Let $n\geq 2, \kappa>0, s\in (0, n-1], t\in (0, n]$. For any $\epsilon>0$,  there exists  $\eta>0$ such that the following holds for all $\delta>0$ sufficiently small.  Suppose $\Lambda\subset \S^{n-1}$ is a $(\delta, s, \delta^{-\eta})$-set and for any hyperplane $\Sigma$ through the origin, and any $r\in [\delta, 1]$, 
\begin{equation}\label{eq: nonconcentrationkappa}
	|\Lambda \cap \Sigma^{(r)}|_{\delta} \leq \delta^{-\eta} r^{\kappa} |\Lambda|_{\delta}.
\end{equation}
Suppose $E\subset \R^{n}$ is a $(\delta, t, \delta^{-\eta})$-set, then there exists a set  $\Lambda' \subset \Lambda, |\Lambda'|\geq (1-\delta^{20\eta})|\Lambda|_{\delta}$ such that for any $F\subset E$ with $|F|_{\delta}\geq \delta^{\eta}|E|_{\delta}$ and any $\theta\in \Lambda'$, we have 
\[
|P_{\theta} F|_{\delta}\geq \delta^{-\beta}
\]
where $\beta=\beta_{n}(t,s)-\epsilon$ and $\beta_n(t,s)$ is as defined in \eqref{eq: beta}.
\end{theorem}

\noindent We prove a closely related theorem, which is easier to induct than Theorem~\ref{thm: proj}. 

\begin{theorem}\label{thm: proj2}
	Let $n\geq 2, \kappa>0, s\in (0, n-1], t\in (0, n]$ and $\gamma > t - \beta_n(t,s)$. Then  there  exist a constant $C>1$ and  $\eta=\eta_n>0$ such that the following holds for $\delta>0$ sufficiently small.
	Let $E\subset \R^n$ be a  union of $\delta$-balls. Suppose $\Lambda\subset \S^{n-1}$ is a $(\delta, s, \delta^{-\eta})$-set and for any hyperplane $\Sigma$ through the origin, and any $r\in [\delta, 1]$, \eqref{eq: nonconcentrationkappa} holds.  Suppose there is $E'\subset E$, $|E'|_{\delta}\geq \delta^{\eta}|E|_{\delta}$ and through each $x\in E'$, there is a $(\delta, s, \delta^{-\eta})$-set $\cT_x$ of $\delta$-tubes whose direction set $\Lambda_x\subset \Lambda$ satisfies $|\Lambda_x|_{\delta}\geq \delta^{\eta}|\Lambda|_{\delta}$.  
	Suppose for each $T\in \cT_x$,  there is a  $(\delta, \gamma, \delta^{-\eta})$-set $Y(T)\subset T\cap E$ with $|Y(T)|_{\delta} \geq \delta^{\eta} |T\cap E|_{\delta}$. 
Then 
	\[
		|E|_{\delta} \geq \delta^{-t}. 
	\]
\end{theorem}

We are going to prove Theorem~\ref{thm: proj2} by induction on dimensions. The base case is when $n=2$. Note that in the $n=2$ case, the assumption \eqref{eq: nonconcentrationkappa} is vacuous. We prove a more general version  (in which the shadings are only assumed to lie in a larger set $E_0$) as a separate lemma using Furstenberg set estimates. 

\begin{lemma}\label{lem: basecase}
	Let $ \kappa>0, s\in (0, 1], t\in (0, 2]$ and $\gamma > t - \beta_2(t,s)$. Then  there  exist a constant $C>1$ and  $\eta>0$ such that the following holds for $\delta>0$ sufficiently small.
Let $E\subset E_0 \subset \R^2$ be uniform  unions of $\delta$-balls with $|E|_{\delta} \geq \delta^{\eta} |E_0|_{\delta}$. Through  each $x\in E$, there is a $(\delta, s, \delta^{-\eta})$-set $\cT_x$ of $\delta$-tubes, whose direction set $\Lambda_x$ is contained in a fixed uniform set $\Lambda\subset\S^1$ with $|\Lambda_x|_\delta\geq\delta^\eta|\Lambda|_\delta$.  Suppose for each $T\in \cT_x$,  $T\cap E_0$ contains a $(\delta, \gamma, \delta^{-\eta})$-set $Y(T)$. Then 
\begin{equation}
    |E|_{\delta} \geq \delta^{-t+\gamma} |Y(T)|_{\delta}. 
\end{equation}
\end{lemma}
 
\begin{proof}[Proof of Lemma~\ref{lem: basecase}]	
	 Applying a multi-scale decomposition (\cite[Theorem 2.13]{demeter2024szemer}), for any $\eta_1$, there exists $\epsilon_1>0$ such that the following holds for all $\eta>0$ and $\delta>0$ sufficiently small.  We are going to choose $\eta$ such that $\eta\ll \eta_1\epsilon_1$ and then choose $\eta_1$ so that we  can apply the Furstenberg sets estimate with error $\epsilon$.  We can find scales 
	\[
	1= \rho_1 > \cdots > \rho_J > \rho_{J+1}=\delta 
	\]
	such that 
	\begin{enumerate}
		\item for each $Q\in \cD_{\rho_j}$, $\phi_Q (E\cap Q)$ is a $(\rho_{j+1}/\rho_j, \sigma_j, (\rho_j/\rho_{j+1})^{-\eta_1})$-set, $j=1, \dots, J$,
		\item  $\rho_{j+1}/\rho_j \leq \delta^{\epsilon_1}$, 
		\item  \label{it: increasing} $\sigma_1< \cdots < \sigma_J$.
		\item \label{it: partition}  $\Pi_{j=1}^J (\rho_{j+1}/\rho_j)^{-\sigma_j +\eta_1}\lessapprox_\delta  |E|_{\delta} \lessapprox_{\delta} \Pi_{j=1}^J (\rho_{j+1}/\rho_j)^{-\sigma_j -\eta_1}$.
	\end{enumerate}
	For each $x\in E$, up to replacing $\cT_x$ by a  $\gtrapprox_{\delta}$-refinement, we may assume that $\cT_x$ is uniform.  For each $q\in \cD_{\rho_2}(E)$, let  $\widetilde\cT_q$ denote the set of distinct $\rho_2$-tubes covering $\bigcup_{x\in q\cap E}\cT_x$, then $\widetilde\cT_q$ is a $(\rho_2, s, \delta^{-2\eta})$-set.   Let $\widetilde\cT=\bigcup_{q\in \cD_{\rho_2}(E)} \widetilde \cT_q$. 
	
	Apply the Furstenberg sets estimate at scale $\rho_2$, we have 
	\begin{equation}\label{eq: Furstenberglowerbound}
		\#\widetilde\cT \geq \rho_2^{-\min \{ \sigma_1 , \frac{\sigma_1 +s}{2}, 1 \} +\epsilon} |\widetilde\cT_q|_{\rho_2}. 
	\end{equation}
	By double counting and since both $E$ and $E_0$ are uniform, we have 
    \[
 \#\widetilde \cT \cdot |Y(T_{\rho_2})|_{\rho_2} \lessapprox_{\delta} |E_0|_{\rho_2} |\widetilde\cT_q|_{\rho_2} \lessapprox_{\delta} \delta^{-\eta} \rho_2^{-\sigma_1 -\eta_1} |\widetilde\cT_q|_{\rho_2}. 
	\]
    Indeed, the left-hand side is comparable to the number of pairs $(\widetilde T,B)$ with $\widetilde T\in\widetilde\cT$ and $B\in\cD_{\rho_2}(E_0)$ meeting the shading of $\widetilde T$. Such a $\widetilde T$ meets $B$ and its direction lies in $\Lambda$ at resolution $\rho_2$, so for fixed $B$ there are $\lesssim|\Lambda|_{\rho_2}$ of them. Since $\Lambda$ is uniform and $|\Lambda_x|_\delta\geq\delta^\eta|\Lambda|_\delta$, we have $|\Lambda|_{\rho_2}\leq\delta^{-\eta}|\Lambda_x|_{\rho_2}\lesssim\delta^{-\eta}|\widetilde\cT_q|_{\rho_2}$. This gives the first inequality. The second follows from $|E|_\delta\geq\delta^\eta|E_0|_\delta$, the uniformity of $E$ and $E_0$, and the definition of $\sigma_1$.
    Combined with \eqref{eq: Furstenberglowerbound}, this implies 
\begin{equation}
    \label{eq: doublecountingYT}
    \rho_2^{-\min \{\sigma_1, \frac{\sigma_1+s}{2}, 1\} +\epsilon} \cdot |Y(T_{\rho_2})|_{\rho_2} \lessapprox_\delta \delta^{-\eta} \rho_2^{-\sigma_1-\eta_1}. 
\end{equation}
This implies 
	\[
	\sigma_1 > t
	\]
  since $|Y(T_{\rho_2})|_{\rho_2}\geq \rho_2^{-\gamma}\delta^{\eta}$, and since $\sigma\mapsto\sigma-\beta_2(\sigma,s)=\max\{0,\frac{\sigma-s}{2},\sigma-1\}$ is nondecreasing, and strictly increasing where it is positive. Indeed, as $\rho_2\leq\delta^{\epsilon_1}$, \eqref{eq: doublecountingYT} gives $\sigma_1-\beta_2(\sigma_1,s)\geq\gamma-\epsilon-\eta_1-O(\eta/\epsilon_1)$, which is $>t-\beta_2(t,s)$ for $\epsilon,\eta_1,\eta$ sufficiently small; hence $\sigma_1>t$. In fact,  we have the even stronger bound 
    \begin{equation}\label{eq: strongerbd}
\rho_2^{-\sigma_1} \geq \rho_2^{-t+\gamma} |Y(T_{\rho_2})|_{\rho_2}
    \end{equation}
    since otherwise 
    \[
    \rho_2^{-t+\gamma} \geq \rho_2^{-\min \{\sigma_1, \frac{\sigma_1+s}{2}, 1\}+\epsilon}, 
    \]
    which is a contradiction to $\sigma_1>t$ when $\epsilon, \eta_1$ are sufficiently small.

   Iterate the argument with $\rho_{j+1}/\rho_j$ in place of $\rho_2/\rho_1=\rho_2$ to obtain analogues of \eqref{eq: doublecountingYT},  
    we have 
    \begin{equation}\label{eq: doublecountingYTj}
(\rho_{j+1}/\rho_j)^{-\min\{\sigma_j, \frac{\sigma_j+s}{2}, 1\}+\epsilon} \cdot \frac{|Y(T_{\rho_{j+1}})|_{\rho_{j+1}}}{ |Y(T_{\rho_{j+1}})|_{\rho_j}} \lessapprox_{\delta}  (\rho_{j+1}/\rho_j)^{-\sigma_{j}-\eta_1}.
    \end{equation}

Let $j_0$ be the smallest $j$ such that $\sigma_j \geq 2-s$. Then for any $j\geq j_0$, we have 
\begin{equation}\label{eq: largej}
    (\rho_{j+1}/\rho_j)^{-\sigma_j} \geq (\rho_{j+1}/\rho_j)^{-t+\gamma}  \frac{|Y(T_{\rho_{j+1}})|_{\rho_{j+1}}}{ |Y(T_{\rho_{j+1}})|_{\rho_j}}.
\end{equation}
Indeed, by \eqref{eq: doublecountingYTj} and $\sigma_j\geq2-s$,
\[
\frac{|Y(T_{\rho_{j+1}})|_{\rho_{j+1}}}{|Y(T_{\rho_{j+1}})|_{\rho_j}}
\;\lessapprox_\delta\;(\rho_{j+1}/\rho_j)^{-\sigma_j+1-\eta_1-\epsilon}.
\]
Substituting this into \eqref{eq: largej} and comparing exponents, we see that
\eqref{eq: largej} holds if $\sigma_j\ge t-\gamma+\sigma_j-1$.  This is guaranteed by the assumption
$\gamma>t-\beta_2(t,s)$, since $\beta_2(t,s)=\min\{t,1,\tfrac{s+t}{2}\}\le 1$.

When $\sigma_j < 2-s$, \eqref{eq: doublecountingYTj} becomes 
\begin{equation}\label{eq: smallj}
(\rho_{j+1}/\rho_j)^{-\frac{\sigma_j+s}{2} +\epsilon} \cdot \frac{|Y(T_{\rho_{j+1}})|_{\rho_{j+1}}}{ |Y(T_{\rho_{j+1}})|_{\rho_j}} \lessapprox_{\delta} (\rho_{j+1}/\rho_j)^{-\sigma_j-\eta_1}. 
\end{equation}
Multiplying \eqref{eq: smallj} for $j=1, \cdots, j_0-1$ and using 
$|Y(T_{\rho_{j+1}})|_{\rho_j} \leq |Y(T_{\rho_j})|_{\rho_j}$, we have 
\[
\rho_{j_0}^{-\frac{\sigma+s}{2}+\epsilon} |Y(T_{\rho_{j_0}})|_{\rho_{j_0}} \lessapprox_\delta \rho_{j_0}^{-\sigma}
\]
where $\sigma$ is defined as $\rho_{j_0}^{-\sigma}=\Pi_{j=1}^{j_0-1} (\rho_{j+1}/\rho_j)^{-\sigma_j}$. 
Similar analysis as before and use the fact that $|Y(T_{\rho_{j_0}})|_{\rho_{j_0}} \geq \rho_{j_0}^{-\gamma}\delta^{\eta}$, we have 
\[
\rho_{j_0}^{-\sigma} \geq \rho_{j_0}^{-t+\gamma} |Y(T_{\rho_{j_0}})|_{\rho_{j_0}}.
\]
Together with \eqref{eq: largej}, we get the desired estimate.  
\end{proof}
Next, we prove Theorem~\ref{thm: proj2} by induction using Lemma~\ref{lem: basecase} as base case and applying Corollary~\ref{cor: radialslicing} (the consequence of the radial slicing theorem) and the discretized radial projection theorem of \cite{KevinRadialProj} (Theorem~\ref{thm: Ren} below). 

We record two ingredients for the case $s\leq n-2$. The first is the bookkeeping of the exponents in the induction on dimension.

\begin{lemma}\label{lem: betadescent}
Let $n\geq3$, $s\in(0,n-2]$, $t\in(0,n]$, and $u\leq\beta_n(t,s)$. Then
\[
u-\beta_{n-1}(u,s)\leq t-\beta_n(t,s).
\]
\end{lemma}

\begin{proof}
Since $s\leq n-2$, we have $\beta_{n-1,n-2}(u,s)=n-2$ and $\beta_{n,n-1}(t,s)=n-1$, so $\beta_{n-1}(u,s)=\min\{u,\min_{0\leq k\leq n-2}\beta_{n-1,k}(u,s)\}$. We show that each entry is at least $2u-t+(\beta_n(t,s)-u)$, which is equivalent to the claim. For the entry $u$ this reads $t\geq\beta_n(t,s)$. For $0\leq k\leq n-2$, put $a:=\max\{s-k,0\}+k$. By direct computation,
\[
\beta_{n-1,k}(u,s)-(2u-t)=(t-u)+\frac{a-u}{n-1-k}=\frac{n-k}{n-1-k}\big(\beta_{n,k}(t,s)-u\big).
\]
Since $u\leq\beta_n(t,s)\leq\beta_{n,k}(t,s)$ and $\frac{n-k}{n-1-k}\geq1$, the right-hand side is at least $\beta_{n,k}(t,s)-u\geq\beta_n(t,s)-u$.
\end{proof}

The second is Ren's discretized radial projection theorem. For an $(r_0,k)$-plate $H$ (the $r_0$-neighborhood of an affine $k$-plane) and a measure $\mu$, we say $H$ is \emph{$c$-concentrated on $\mu$} if $\mu(H)\geq c$.

\begin{theorem}[{\cite[Theorem 1.13]{KevinRadialProj}}]\label{thm: Ren}
Let $d\geq2$, $k\in\{1,\dots,d-1\}$, $k-1<\sigma<s\leq k$ and $\epsilon>0$. There exist $N,K_0\geq1$, depending on $\sigma,s,k$, and $\eta_R=\eta_R(\epsilon)>0$ such that the following holds. Fix $r_0\leq1$ and $K\geq K_0$. Let $\mu_0,\mu_1$ be $\sim1$-separated measures on $B^d(0,1)$ with $\mu_i(B^d(0,1))\leq1$ and $\mu_i(B(z,r))\leq C_ir^s$ for all $z$ and $r\leq1$. Let $\mathcal A$ be the set of pairs $(z_0,z_1)\in\supp\mu_0\times\supp\mu_1$ lying in some $(r_0,k)$-plate which is $K^{-1}$-concentrated on $\mu_0$ or on $\mu_1$. Then there is a set $B\subset\supp\mu_0\times\supp\mu_1$ with $(\mu_0\times\mu_1)(B)\lesssim K^{-\eta_R}$ such that for every $z_0\in\supp\mu_0$ and every $r$-tube $T\ni z_0$,
\[
\mu_1\big(T\setminus(\mathcal A|_{z_0}\cup B|_{z_0})\big)\lesssim\frac{K^N}{r_0^{\sigma-(k-1)+N\epsilon}}\,r^{\sigma}.
\]
The implicit constants depend on $C_0,C_1,\sigma,s,k$.
\end{theorem}

\begin{proof}[Proof of Theorem~\ref{thm: proj2}]
We first handle the case $n=2$ by Lemma~\ref{lem: basecase}. Indeed, after the reductions of Step 1 below, the case $n=2$ is the case $E_0=E$ of Lemma~\ref{lem: basecase}, with $\Lambda$ as the common direction set, applied with $t$ replaced by a slightly larger $t'$ satisfying $\gamma>t'-\beta_2(t',s)$. Hence, we may assume $n>2$. We are going to apply Corollary~\ref{cor: radialslicing} when $s>n-2$ and Theorem~\ref{thm: Ren} when $s\leq n-2$ to reduce Theorem~\ref{thm: proj2} to the $(n-1)$-dimensional case. 

\medskip

\medskip

\noindent \emph{Step 1. Initial reduction.}

\medskip

We start with some initial reductions.  After pigeonholing, we may assume that $\Lambda$ is uniform: replace $\Lambda$ by the set of $\theta$ such that $|\{ x\in E': \theta\in \Lambda_x\}|_{\delta}\gtrapprox \delta^{\eta} |E'|_{\delta}$, then replace $\Lambda$ by its uniform refinement and replace $E'$ by the set of $x$ such that $|\Lambda_x\cap \Lambda|_{\delta}\gtrapprox |\Lambda_x|_{\delta}$ and replace $\Lambda_x$ by $\Lambda_x\cap \Lambda$ and $\cT_x$ accordingly.

For each $x\in E'$, we can find a subset $\Lambda_x'\subset \Lambda_x$ such that 
\begin{enumerate} 
\item $|\Lambda_x'|_{\delta} \gtrapprox |\Lambda_x|_{\delta}$. 
\item $\Lambda_x'$ is contained in a cap $\tau_x$ of radius $d(\tau_x) \leq 1/2$ and for any cap $\tau\subset \tau_x$ with radius $d(\tau) \leq 1000^{-s} d(\tau_x)$, $|\tau\cap \Lambda_x'|_{\delta} \leq |\Lambda_x|_{\delta}/100$. 
\item for any $T\in \cT_x$ with direction in $\Lambda_x'$, $|T\cap E|_{\delta} \sim M(x)$. 
\end{enumerate}

By pigeonholing, there is a  dyadic number $M$ and common cap $\tau_0$ of radius $d_0 = d(\tau_0)$  between $\delta^{2\eta/s}$ and $1/2$ such that for a $\gtrapprox_{\delta} \delta^{n\eta}$-fraction of $x\in E'$, $M(x)\sim M$, $\tau_x\subset \tau_0$ and their radii $d(\tau_x)\sim d_0$.  To simplify the notation, we use $E'$ to denote this $\gtrapprox_{\delta} \delta^{n\eta}$-fraction. After possibly applying a rotation and rescaling, we may assume $\tau_0$ is centered at $(0,\dots, 0, 1)$ and its radius is $\sim 1$. Slightly abusing the notation, we  use  $\Lambda_x$ to denote the image of $\Lambda_x'$ under the rotation and rescaling and use $\delta$ to denote $\delta/d_0$, which is at most a factor of $\delta^{2\eta/s}$ from the original $\delta$.  Note $\Lambda_x$ becomes slightly smaller, so we replace $2n\eta$ by $\eta$ such that $\Lambda_x$ is a $(\delta, s, \delta^{-\eta})$-set and $|\Lambda_x|_{\delta}\geq \delta^{\eta}|\Lambda|_{\delta}$.

Replace $Y(T)$ by a uniform refinement $Y_0(T)\subset Y(T), |Y_0(T)|_{\delta}\gtrapprox |Y(T)|$. Pigeonhole to find a common branching function $f_0$ such that $Y_0(T)$ satisfies 
\[
\sum_{x\in E'} \sum_{T\in \cT_x'}  |Y_0(T)|_{\delta} \gtrapprox \sum_{x\in E'} \sum_{T\in \cT_x}  |Y(T)|_{\delta}, 
\]
where $\cT_x'$ is the set of $T\in \cT_x$ whose shading $Y_0$ has branching function $f_0$.  To simplify the notation, we continue to use   $\cT_x$ to denote $\cT_x'$. 

 Start with $j=1$.  For  $r_j = \delta^{1-j \eta} $and each $T_{r_j} \in \cT_{r_j}:=\cup_{x\in E'} \cT_{x, r_j}$, find a uniform shading $Y(T_{r_j})$ (which is a union of $r$-balls) such that
\[
	\sum_{x\in T_{r_j}\cap E'} \sum_{T\in \cT_x[T_{r_j}]} |Y(T_{r_j})\cap Y_{j-1}(T)|_{\delta} \gtrapprox 	\sum_{x\in T_{r_j}\cap E'} \sum_{T\in \cT_x[T_{r_j}]} |Y(T)|_{\delta}. 
\]

Pigeonhole to find a common branching function   $f_j$ such that 
\begin{equation}\label{eq: pigeonholeshading}
	\sum_{x\in E'} \sum_{T_{r_j}\in \cT_{x, r_j}'} \sum_{T\in \cT_x[T_{r_j}]} |Y(T_{r_j})\cap Y_{j-1}(T)|_{\delta} \gtrapprox 	\sum_{x\in T_{r_j}\cap E'} \sum_{T\in \cT_x[T_{r_j}]} |Y(T)|_{\delta}
\end{equation}
where $\cT_{x, r_j}'$ is the set of $T_{r_j}\in \cT_{x, r_j}$ whose shading $Y(T_{r_j})$ has  branching function $f_j$. For each such $T_{r_j}$ and $T\in \cT_x[T_{r_j}]$, define $Y_j(T) = Y_{j-1}(T)\cap Y(T_{r_j})$. Increase $j$ by $1$ and stop when $r_j \approx 1$. 

Replace $Y(T)$ by $Y_J(T)$ for $r_J\approx 1$ and replace $\cT_x$  by the set of $T\in \cT_x$ such that $|Y(T)|_{\delta}\gtrapprox \delta^{\eta}|T\cap E|_{\delta}$,  $\Lambda_x$ by the direction set of the new $\cT_x$,  and $E'$ by  the set of $x$ with $|\Lambda_x|_{\delta}\gtrapprox \delta^{\eta} |\Lambda|_{\delta}$. Then \eqref{eq: pigeonholeshading} implies $|E'|_{\delta}\gtrapprox |E|_{\delta}$. Finally, replace $E'$ by its uniform refinement.

\medskip

\noindent \emph{Step 2. Connection to radial projection.}

\medskip

Let $\Phi: \S^{n-1}\rightarrow \mathbb{R}^{n-1}$ be  $(v_1, \dots, v_n) \mapsto (v_1/v_n, \dots, v_{n-1}/v_n)$. Then $\Phi$ is well-defined and bilipschitz on $\tau_0$ and $\Phi(\tau_0)\subset [-2, 2]^{n-1}$. Let $\Theta=\Phi(\Lambda)$. In addition, for any hyperplane $\Sigma_0=\{ \mathbf{v} \in \R^n: a_1v_1+\cdots +a_nv_n=0 \}$ through the origin, there is  a corresponding hyperplane $\Sigma=\{\mathbf{w}\in \R^{n-1}: a_1w_1+ \cdots a_{n-1}w_{n-1} +a_n=0\}$ in $\R^{n-1}$ such that for any $\delta\leq r\leq 1$, 
\begin{equation}\label{eq: equivalence}
	\Theta \cap \Sigma^{(r)} \subset \Phi( \Lambda\cap \Sigma_0^{(4r)} )\subset  \Theta\cap \Sigma^{(16r)}. 
\end{equation}
This will be used in Step 5 to show that no plate is concentrated when we apply Theorem~\ref{thm: Ren}. 

Similarly, for any $2$-plane $S\subset \R^{n}$ through the origin, there is a corresponding line $l$ in $\R^{n-1}$ such that for any $\delta\leq r\leq 1$, 
\begin{equation}\label{eq: equivalenceline}
	\Theta \cap l^{(r)} \subset \Phi( \Lambda\cap S^{(4r)} )\subset  \Theta\cap l^{(16r)}. 
\end{equation}
In other words, given two directions $\mathbf{v}_1 \neq  \mathbf{v}_2\in \Lambda$, the $2$-plane they span corresponds to  a line $l$ passing through both  $\Phi(\mathbf{v}_1)$ and $\Phi(\mathbf{v}_2)$. If $\angle (\mathbf{v}_1,  \mathbf{v}_2) \sim 1$, then the $\delta$-neighborhood of the $2$-plane they span corresponds to approximately the $\delta$-tube in $\R^{n-1}$ through $\Phi(\mathbf{v}_1), \Phi(\mathbf{v}_2)\in \Theta$.

\medskip

\noindent \emph{Step 3. Pigeonholing.}

\medskip
Define a graph $H\subset E'\times \Lambda \times \Lambda$ by 
$$(x,  \theta_1, \theta_2)\in H \text{   if  } \theta_1, \theta_2\in \Lambda_{x} \text{    and } \angle (\theta_1, \theta_2)\gtrsim 1. $$
For each $x\in E'$, let $H_x= \{ (\theta_1, \theta_2) \in \Lambda_x, \angle (\theta_1, \theta_2)\gtrsim 1 \}$. Then by Step 1, we have $|H_x|_{\delta} \gtrsim |\Lambda_x|_{\delta}^2$, and therefore $|H|_{\delta} \gtrsim \delta^{3\eta}|\Lambda|_{\delta}^2 |E|_{\delta}.$

Applying a hypergraph refinement lemma (\cite[Lemma 8.1]{WangZahlStickyKakeya}) to $H$ we obtain a uniformly dense refinement $H'\subset H$ with $|H'|_{\delta} \gtrsim |H|_{\delta}$. 
Define $\Pi_{x}: H \rightarrow E'$ to the $x$-coordinate and $\Pi_{\theta_j}: H\rightarrow \Lambda$ to the $\theta_j$--coordinate. We define $ \Pi_{\theta_1, \theta_2}, \Pi_{x, \theta_j}$ accordingly. 

Replace $\Lambda$ by $\Pi_{\theta_1}(H')=\Pi_{\theta_2}(H')$ (since the roles of $\theta_1$ and $\theta_2$ are symmetric) and let $E_1=\Pi_{x}(H')$.
\medskip 

\noindent \emph{Step 4. Radial projection and induction on scales when $s>n-2$.}

\medskip

Cover $\Pi_{\theta_1, \theta_2}(H')$ by $\{\Lambda_{1, k}\times \Lambda_{2, k}\}_{k=1, \dots, O(1)}$ such that $\dist (\Lambda_{1, k}, \Lambda_{2, k}) \sim 1$ for each $k$. Apply Corollary~\ref{cor: radialslicing} to $\Phi(\Lambda_{1, k})$ and $\Phi(\Lambda_{2,k})$  with $10\eta$ in place of $\epsilon$ to obtain $\Lambda_{1, k'}, |\Lambda_{1, k}'|_{\delta} \geq (1-\delta^{10\eta}) |\Lambda_{1,k}|_{\delta}$ satisfying Conclusions $(1)-(3)$ of \ref{cor: radialslicing}. 

By combining the information for $k=1, \dots, O(1)$, there exists $\theta_1 \in \Lambda$ such that there exists $\Lambda_2\subset \Lambda$, $|\Lambda_2|_{\delta}\geq ( 1-\delta^{9\eta}) |\Lambda|_{\delta}$ such that  for any $\theta_2\in \Lambda_2$, the $\delta$-neighborhood  $\widetilde\theta_2$ of the 2-plane  spanned by $\theta_1$ and $\theta_2$ satisfies 
\begin{enumerate}[label= (\Alph*)]
	\item $\Lambda_2\cap \widetilde \theta_2$ is a $(\delta, s-(n-2), \delta^{-C\eta})$-set and 
	$$  \delta^{n-2+C\eta} |\Lambda|_{\delta} \leq |\Lambda_2\cap \widetilde\theta_2|_{\delta} \leq   \delta^{n-2-C\eta} |\Lambda|_{\delta} $$
	for some absolute constant $C$, 
	\item  $|(\Lambda \cap \widetilde \theta_2) \setminus \Lambda_2|_{\delta} \leq \delta^{10\eta} |\widetilde \theta_2\cap \Lambda_2|_{\delta}$. 
\end{enumerate}
Since $|\Lambda_2|\geq (1-\delta^{9\eta}) |\Lambda|_{\delta}$ and $|\Pi_{\theta_2} (H'\cap E'\times \{\theta_1\} \times \Lambda)|_{\delta} \geq \delta^{3\eta}|\Lambda|_{\delta}$,  after pigeonholing, we can find $\Lambda_2'\subset \Lambda_2 \cap \Pi_{\theta_2} (H'\cap E'\times \{\theta_1\} \times \Lambda)  $ such that $|\Lambda_2'|_{\delta} \gtrsim \delta^{3\eta}|\Lambda_2|_{\delta}$ and for any $\theta_2\in \Lambda_2'$, the corresponding $\widetilde \theta_2$ satisfies 
\begin{enumerate}[label=(\alph*)]
	\item 
	 $\Lambda_2'\cap \widetilde \theta_2$ is a $(\delta, s-(n-2), \delta^{-C\eta})$-set and 
	 	$$  \delta^{n-2+2C\eta} |\Lambda|_{\delta} \leq |\Lambda_2'\cap \widetilde\theta_2|_{\delta} \leq   \delta^{n-2-2C\eta} |\Lambda|_{\delta}, $$
	\item  $|\widetilde \theta_2\cap \Lambda_2'|_{\delta}\gtrapprox \delta^{3\eta} |\widetilde \theta_2\cap \Lambda|_{\delta}$. 
\end{enumerate}
\noindent For this fixed $\theta_1$, let $P$ denote the orthogonal projection from $\mathbb{R}^n$ to $\theta_1^{\perp}$. 
For any $\theta, \theta' \in \Lambda_2'$,  we say that $\theta \sim \theta'$ if  $\widetilde \theta \approx \widetilde \theta'$.   
 
 By the uniformity of $H'$, for each $\theta\in \Lambda_2'$, 
 \[
|E_{\theta_1, \theta}|_{\delta} \gtrapprox \delta^{6\eta} |E|_{\delta} \text{ where }  E_{\theta_1, \theta}:=	\Pi_{x} ( H' \cap E' \times \{ (\theta_1, \theta)\}). 
 \]
By double counting, there exists $E_{\widetilde \theta}$ with $|E_{\widetilde \theta }|_{\delta} \gtrapprox \delta^{12\eta}|E|_{\delta}$ such that for each $x\in E_{\widetilde \theta}$, 
\begin{equation}\label{eq: theta2d}
|\{ \theta\in \Lambda_2': \theta \subset \widetilde \theta \text{ and } x \in E_{\theta_1, \theta} \}|_{\delta} \gtrapprox \delta^{2C\eta} \delta^{n-2}|\Lambda_2|_{\delta}. 
\end{equation}
By pigeonholing, up to replacing $E_{\widetilde\theta}$ by a $\gtrapprox 1$-fraction, we can assume in addition 
\begin{enumerate}
	\item  $E_{\widetilde\theta} \subset \bigsqcup_{S\in \cS_{\widetilde\theta}}S$, each $S$ is of the form $\widetilde\theta +x$, 
	\item  $|E_{\widetilde\theta}\cap S|_{\delta} \gtrapprox \delta^{2C\eta} |E\cap S|_{\delta}$ and  $|E_{\widetilde\theta}\cap S|_{\delta}$ is approximately the same as $S$ varies in $\cS_{\widetilde \theta}$. 
\end{enumerate}

Now we analyze the structure of $E_{\widetilde \theta}\cap S$. Let $0< \epsilon$ be a parameter to be determined. 

We now verify the assumptions of Lemma~\ref{lem: basecase}. It suffices to show that $E_{\widetilde\theta}\cap S$ contains two uniform sets  $E_S\subset E_{S}', |E_S|_{\delta}\geq \delta^{C\eta} |E_{S}'|_{\delta}$ such that for each $x\in E_S$, there is a $(\delta, s', \delta^{-C\eta})$-set of tubes $\cT_{x,S}$ contained in $S$  with $s'=s-(n-2)$ and for each $T\in \cT_{x, S}$, $|T\cap E_{S}'\cap Y(T)|_{\delta} \geq \delta^{C\eta}|Y(T)|_{\delta}$, which contains a $(\delta, \gamma, \delta^{-2C\eta})$-set.  To see this, let $E_S'$ be a $\gtrapprox_\delta 1$-uniform refinement of $E_{\widetilde \theta}\cap S$. By Items $(1)$ and $(2)$, let $E_{\widetilde\theta}' =\sqcup_{S\in \mathcal{S}_{\widetilde\theta}} E_{S}'$. Let $$X=\{ (x, \theta):  \theta\in \Lambda_2'\cap \widetilde\theta, x\in E_{\widetilde\theta}'\cap E_{\theta_1, \theta}\},$$ then \eqref{eq: theta2d} and $|E_{\widetilde\theta}|_{\delta} \gtrapprox \delta^{12\eta}|E|_{\delta}$ implies that 
\[
|X|_{\delta} \gtrapprox_\delta \delta^{3C\eta} \delta^{n-2} |\Lambda_2|_{\delta}  \cdot |E|_{\delta}\gtrapprox_{\delta} \delta^{3C\eta} |\Lambda_2'\cap \widetilde\theta|_{\delta} \cdot |E|_{\delta}. 
\]

For a $\gtrapprox \delta^{3C\eta}$-fraction of $\theta \in \Lambda_2'\cap \widetilde \theta$, there exists a set $\cT_{\theta}$ of $\delta$-tubes  in direction $\theta$ such that for each $T\in \cT_{\theta}$, $T\cap E_{\widetilde\theta}'\cap E_{\theta_1, \theta}\subset Y(T)$ (by the definition of $E_{\theta_1, \theta}$),  $$|T\cap E_{\widetilde \theta}'\cap E_{\theta_1, \theta}|_{\delta}\gtrapprox \delta^{C\eta} |Y(T)|_{\delta}\gtrapprox \delta^{2C\eta} |T\cap E|_{\delta}$$ and $$|E_{\widetilde \theta}'\cap \cup_{T\in \cT_{\theta}}T|_{\delta} \gtrapprox \delta^{2C\eta}|E_{\widetilde\theta}'|_{\delta} \gtrapprox \delta^{3C\eta}|E|_{\delta}.$$

By double counting, for a $\gtrapprox \delta^{C\eta}$-fraction of $S\in \cS_{\widetilde \theta}$, we can find a uniform set $E_{S}\subset E_{S}'$ such that for each $x\in E_S$, there is a set $\cT_{x,S}$ with $|\cT_{x,S}|_{\delta}\gtrapprox \delta^{4C\eta}|\Lambda_2'\cap \widetilde \theta|_{\delta}$ and  each $T\in \cT_{x, S}$ lies in $\cT_{\theta}$ where $\theta$ is the direction of $T$ as claimed. The directions of all these tubes lie in the common set $\Lambda_2'\cap\widetilde\theta$, which we may take uniform, and $|\cT_{x,S}|_\delta\gtrapprox\delta^{4C\eta}|\Lambda_2'\cap\widetilde\theta|_\delta$; this is the common-direction hypothesis of Lemma~\ref{lem: basecase}. Thus, by applying Lemma~\ref{lem: basecase} when $\eta$ is sufficiently small compared to $\epsilon>0$, 
\begin{equation}\label{eq: EtildethetaS}
	|E_{\widetilde\theta}\cap S|_{\delta} \gtrapprox  \delta^{2C\eta} |E\cap S|_{\delta} \gtrapprox \delta^{-(\gamma +s -(n-2))+ \epsilon}  |Y(T)|_{\delta}. 
\end{equation}

Let $L=P(S)$. 
Since $E_{\widetilde\theta} \subset  E'$  and $|E_{\widetilde\theta}\cap S|_{\delta} \gtrapprox \delta^{2C\eta} |E\cap S|_{\delta}$
and each $\delta$-tube  $T_{\theta_1}$ in direction $\theta_1$ intersecting $E_{\widetilde\theta}$ satisfies   $|T_{\theta_1}\cap E|_{\delta} \sim M$ (given that any $x\in E_{\widetilde\theta}$ satisfies $x\in E_{\theta_1, \theta}$ for some $\theta$ and so $\theta_1\in \Lambda_x$), we can find a uniform set   $Y(L)\subset P(E_{\widetilde\theta}\cap S)$ such that 
\begin{equation} 
	|P^{-1} (Y(L))\cap E_{\widetilde\theta}|_{\delta}\gtrapprox \delta^{2C\eta} |E_{\widetilde\theta} \cap S|\gtrapprox \delta^{4C\eta} |E\cap S|_{\delta}, 
	\end{equation} and 
\begin{equation}
	|Y(L)|_{\delta} \gtrapprox \delta^{4C\eta} |P(E_{\widetilde\theta} \cap S)|_{\delta} \gtrapprox \delta^{-(\gamma+s-(n-2))+\epsilon}. 
	\end{equation}
	To see this, since $|E_{\widetilde\theta}\cap S|_{\delta} \gtrapprox \delta^{2C\eta} |E\cap S|_{\delta}$, for a $\gtrapprox \delta^{2C\eta}$-fraction of $ y \in P(E_{\widetilde\theta}\cap S)$, $|P^{-1}(y) \cap E_{\widetilde\theta}|_{\delta} \geq \delta^{2C\eta} |P^{-1}(y) \cap E|_{\delta} \sim M$. Let $Y(L)\subset P(E_{\widetilde\theta}\cap S)$ be a uniform refinement of this $\gtrapprox \delta^{2C\eta}$-fraction.

 Apply \cite[Theorem 2.13]{demeter2024szemer} to $Y(L)$ to find a scale $\rho \in (\delta^{1-\tau(\epsilon)}, 1)$ such that $Y(L)$ is a $(\delta/\rho, \gamma^*, (\delta/\rho)^{-\epsilon})$-set  between scales $\delta$ and $\rho$, with $\gamma^* \geq \gamma+s-(n-2) -\epsilon$.  

By pigeonholing and Item $(A)$, there exist a common scale $\rho$  and $E''\subset E_1$ (recall $E_1\subset E'\subset E$) with $ |E''|_{\delta} \gtrapprox \delta^{4C\eta} |E|_{\delta}$ such that the following holds
\begin{enumerate}
	\item let $\LL$ denote the set of $L$ such that the corresponding $Y(L)$ defined in the previous paragraph is a $(\delta/\rho, \gamma^*, (\delta/\rho)^{-\epsilon})$-set  between scale $\delta$ and $\rho$, with $\gamma^* \geq \gamma+s-(n-2)-\epsilon$, 
	\item for each $x\in E''$,  $\Gamma_x:=\{ L\in \LL: P(x)\in Y(L)\}$ has $|\Gamma_x|_{\delta} \geq \delta^{-(n-2)+5C\eta}$. 
\end{enumerate}

Let $F'=P (E'')$ and $F=P(E_1)$, then $|F'|_{\delta}\gtrapprox \delta^{4C\eta}|F|_{\delta}$. After pigeonholing and possibly refining $F'$, we may assume that for each  $B_{\rho}\subset N_\rho (F')$, $|B_\rho \cap F'|_{\delta} \gtrapprox \delta^{4C\eta} |B_\rho\cap F|_{\delta}$.  Through each point $y\in F'$, there is a set $\LL_y$ of $\delta$-tubes $L$ such that $|\LL_y|_{\delta} \geq \delta^{-(n-2)+5C\eta}$ and for each $L\in \LL_y$, $L\cap B(y,\rho)$  is a $(\delta/\rho, \gamma^*, (\delta/\rho)^{-\epsilon})$-set.   Applying induction on dimension, 
\[
	|B_\rho \cap F|_{\delta} \gtrapprox (\delta/\rho)^{-\gamma^* - (n-2) +C\epsilon}.
\]
Then
\[
|E'\cap T_\rho|_{\delta} \gtrapprox (\delta/\rho)^{-\gamma^* - (n-2)+C\epsilon} |Y(T)|_{\delta}. 
\]
Since $E',  Y(T_\rho)$ are uniform, this implies 
\[
	|E'\cap B_\rho|_{\delta} \gtrapprox  (\delta/\rho)^{-(\gamma +s) +(C+1)\epsilon } \frac{ |Y(T)|_{\delta}}{|Y(T_\rho)|_\rho}. 
\]

By induction on scales (or by iterating the process until $\rho\geq \delta^{\epsilon}$), 
\[
|E'|_{\delta}\gtrapprox |E'|_\rho \cdot |E'\cap B_\rho|_\delta \gtrapprox \delta^{-(\gamma+s) + 2C\epsilon} |Y(T)|_\delta \geq \delta^{-(2\gamma+s) +2C\epsilon}\geq \delta^{-t}. 
\]
Since $\beta_n(t,s)\leq\beta_{n,n-2}(t,s)= \frac{s+t}{2}$ when $s>n-2$, we have $\gamma>t-\beta_n(t,s)\geq\frac{t-s}{2}$, and $\gamma > \frac{t-s}{2}$ implies $2\gamma +s -2C\epsilon>t$ when $\epsilon>0$ is sufficiently small. This covers all three regimes $\beta_n(t,s)=t$, $\frac{s+t}{2}$ and $n-1$.

\medskip 

\noindent \emph{Step 5. Radial projection and induction on scales when $s \leq n-2$.}

\medskip

The proof of the case $s\leq n-2$ follows essentially the same argument as the case $s>n-2$ except that we apply Theorem~\ref{thm: Ren} instead of Corollary~\ref{cor: radialslicing} and for each $L\in \LL$, $Y(L)$ is a $(\delta/\rho, \gamma^*, (\delta/\rho)^{-\epsilon})$-set between scales $\delta$ and $\rho$, with $\gamma^*\geq\gamma-\epsilon$. By induction on dimension, for any $t^*$ satisfying 
\begin{equation} \label{eq: t*}
	\gamma^* > t^* -\beta_{n-1}( t^*,s') \text{ when } \eta>0 \text{ is sufficiently small, } 
	\end{equation}
\[
	|F \cap B_\rho|_{\delta} \gtrapprox (\delta/\rho)^{-t^*}
\]
Since $\gamma>t-\beta_{n}(t, s)$, Lemma~\ref{lem: betadescent} implies that there exists $t^*$ satisfying \eqref{eq: t*} and $t^* +\gamma>t+C\epsilon$. Therefore, by induction on scales as at the end of Step 4, $$|E|_{\delta} \geq \delta^{-t^*-\gamma+C\epsilon}\geq \delta^{-t}.$$ 

We now give the details. Throughout, $\epsilon>0$ is small depending on $n,s,t,\kappa$ and the margin $\gamma-(t-\beta_n(t,s))>0$, and $\eta$ is small depending on $\epsilon$. Fix $s'\in(\lceil s\rceil-1,s)$ with $s-s'\leq\epsilon$, and put $k_0:=\lceil s\rceil$. Then $k_0-1<s'<s\leq k_0\leq n-2$.

We first show that the directions in $\Lambda$ span thin tubes in the chart, in a discretized sense. Let $\Lambda_{1,k}\times\Lambda_{2,k}$ be one of the $O(1)$ products from Step 4 that contains a $\gtrsim1$ proportion of $\Pi_{\theta_1,\theta_2}(H')$, and let $\mu_1,\mu_2$ be the normalized counting measures on the $\delta$-neighbourhoods of $\Phi(\Lambda_{1,k})$ and $\Phi(\Lambda_{2,k})$ in $\R^{n-1}$. Since $\Lambda$ is a $(\delta,s,\delta^{-\eta})$-set and $|\Lambda_{i,k}|_\delta\gtrsim\delta^{3\eta}|\Lambda|_\delta$, these are $\sim1$-separated measures satisfying $\mu_i(B(z,r))\lesssim\delta^{-4\eta}r^s$. Since $k_0\leq n-2$, every $(r_0,k_0)$-plate in $\R^{n-1}$ lies in $\Sigma^{(r_0)}$ for an affine hyperplane $\Sigma\subset\R^{n-1}$. So by \eqref{eq: equivalence} and \eqref{eq: nonconcentrationkappa} its $\mu_i$-mass is at most $\delta^{-4\eta}(16r_0)^\kappa$. Let $\eta_R=\eta_R(\epsilon)$ be as in Theorem~\ref{thm: Ren} and put
\[
K:=\delta^{-A\eta},\qquad A:=20/\eta_R,\qquad r_0:=\delta^{(A+5)\eta/\kappa}.
\]
Then no $(r_0,k_0)$-plate is $K^{-1}$-concentrated on $\mu_1$ or $\mu_2$ for $\delta$ small, so the set $\mathcal A$ in Theorem~\ref{thm: Ren} (with $d=n-1$, $k=k_0$, $\sigma=s'$) is empty. We obtain $B$ with $(\mu_1\times\mu_2)(B)\lesssim\delta^{20\eta}$ such that for every $z\in\supp\mu_1$ and every $r$-tube $T\ni z$, $r\in[\delta,1]$,
\begin{equation}\label{eq: Renapplied}
\mu_2(T\setminus B|_z)\lesssim K^Nr_0^{-(s'-(k_0-1)+N\epsilon)}\,r^{s'}\leq\delta^{-C_0\eta}r^{s'},
\end{equation}
where $C_0$ depends on $n,s,\kappa,\epsilon$.

We now fix the direction $\theta_1$ along which we project, avoiding the exceptional set $B$. By Fubini, $\mu_2(B|_z)\leq\delta^{10\eta}$ for all $z$ outside a set of $\mu_1$-measure at most $\delta^{10\eta}$. Since $\Pi_{\theta_1}(H')\cap\Lambda_{1,k}$ has proportion $\gtrsim\delta^{3\eta}$ in $\Lambda_{1,k}$, we may fix $\theta_1\in\Pi_{\theta_1}(H')\cap\Lambda_{1,k}$ with $\mu_2(B|_{\Phi(\theta_1)})\leq\delta^{10\eta}$. Let $\Lambda^\flat:=\{\theta\in\Lambda_{2,k}:\Phi(\theta)\notin B|_{\Phi(\theta_1)}\}$, and for $x\in E'$ let $\Lambda_x^\flat:=\{\theta\in\Lambda^\flat:(x,\theta_1,\theta)\in H'\}$. We have $|\Pi_{\theta_2}(H'\cap E'\times\{\theta_1\}\times\Lambda)|_\delta\geq\delta^{3\eta}|\Lambda|_\delta$, and $H'$ is uniformly dense. So removing the directions in $B|_{\Phi(\theta_1)}$ costs only a $\lessapprox\delta^{6\eta}$-proportion of the triples $(x,\theta_1,\theta)\in H'$. As in Step 4, after discarding a small part of $E'$, the set $E_{\theta_1}$ of $x$ with $\Lambda_x^\flat\neq\emptyset$ satisfies $|E_{\theta_1}|_\delta\gtrapprox\delta^{6\eta}|E|_\delta$, and $|\Lambda_x^\flat|_\delta\gtrapprox\delta^{6\eta}|\Lambda|_\delta$ for $x\in E_{\theta_1}$.

Next we show that, after projecting along $\theta_1$, the remaining directions still form an $s'$-dimensional set satisfying \eqref{eq: nonconcentrationkappa}. Let $P$ be the orthogonal projection onto $\theta_1^\perp\cong\R^{n-1}$ and $\omega(\theta):=P\theta/|P\theta|\in\S^{n-2}$. Since $\angle(\theta_1,\theta)\gtrsim1$ for $\theta\in\Lambda^\flat$ (Step 3), $\omega$ is Lipschitz on $\Lambda^\flat$, and $\omega(\theta)=\omega(\theta')$ if and only if $\theta,\theta'$ span the same $2$-plane with $\theta_1$. By \eqref{eq: equivalenceline}, the preimage under $\omega$ of an $r$-ball in $\S^{n-2}$ is contained in $\Phi^{-1}(T)$ for a $Cr$-tube $T\ni\Phi(\theta_1)$. So \eqref{eq: Renapplied} gives
\[
|\{\theta\in\Lambda^\flat:\omega(\theta)\in B(\omega_0,r)\}|_\delta\lesssim\delta^{-C_0\eta}r^{s'}|\Lambda|_\delta\qquad(\omega_0\in\S^{n-2},\ r\in[\delta,1]).
\]
After pigeonholing, we may assume that every $\delta$-cap of $\Omega:=\omega(\Lambda^\flat)$ has $\sim m$ preimages in $\Lambda^\flat$ for a common dyadic $m$ (refining the $\Lambda_x^\flat$ accordingly, at a $\gtrapprox1$ cost). Then:
\begin{itemize}
\item $\Omega$ is a $(\delta,s',\delta^{-C\eta})$-set.
\item $\Omega_y:=\omega(\Lambda_x^\flat)$, where $y=P(x)$, satisfies $|\Omega_y|_\delta\gtrapprox\delta^{C\eta}|\Omega|_\delta$.
\item If $\Sigma'\subset\theta_1^\perp$ is a hyperplane through the origin, then $\omega(\theta)\in\Sigma'^{(r)}$ implies $\theta\in(\Sigma'\oplus\R\theta_1)^{(Cr)}$. So \eqref{eq: nonconcentrationkappa} for $\Lambda$ gives \eqref{eq: nonconcentrationkappa} for $\Omega\subset\S^{n-2}$, with $\delta^{-C\eta}$ in place of $\delta^{-\eta}$ and the same $\kappa$.
\end{itemize}

We now project the tubes and their shadings. Let $x\in E_{\theta_1}$ and $\theta\in\Lambda_x^\flat$. Let $T\in\cT_x$ be the tube in direction $\theta$, and let $S$ be the $\delta$-neighbourhood of the $2$-plane $x+\Span(\theta_1,\theta)$, intersected with $B^n(0,2)$. Then $L:=P(S)$ is a $\sim\delta$-tube in $\R^{n-1}$ through $y=P(x)$ in direction $\omega(\theta)$. Since $P|_T$ is bi-Lipschitz, $P(Y(T))\subset L$ is a $(\delta,\gamma,\delta^{-C\eta})$-set. Let $E_\sharp\subset E$ be the union of the shadings $Y(T)$, $T\in\cT_x$, $x\in E_{\theta_1}$, and put $F:=P(E_\sharp)$. Let $Y(L)$ be a uniform refinement of $L\cap F=P(E_\sharp\cap S)$ containing a $\gtrapprox1$ proportion of it. Then $|Y(L)|_\delta\gtrapprox|L\cap F|_\delta$ and $|Y(L)|_\delta\gtrapprox|P(Y(T))|_\delta\geq\delta^{-\gamma+C\eta}$. Apply \cite[Theorem 2.13]{demeter2024szemer} to $Y(L)$ as in Step 4. Its branching exponents are increasing and their average is at least $\gamma-C\eta/\epsilon$, so there is a scale $\rho\in(\delta^{1-\tau(\epsilon)},1)$ such that $Y(L)$ is a $(\delta/\rho,\gamma^*,(\delta/\rho)^{-\epsilon})$-set between scales $\delta$ and $\rho$ with $\gamma^*\geq\gamma-\epsilon$. By pigeonholing we may take $\rho$ common to all $L$ in a $\gtrapprox\delta^{C\eta}$ proportion of the configuration.

Finally, we apply the induction on dimension inside $\rho$-balls and conclude by induction on scales. Let $C_1$ be a large constant and $t^*:=t-\gamma+C_1\epsilon$. Since $\gamma>t-\beta_n(t,s)$, for $\epsilon$ small we have $t^*\leq\beta_n(t,s)$. Lemma~\ref{lem: betadescent} and the inequality $\beta_{n-1}(t^*,s')\geq\beta_{n-1}(t^*,s)-(s-s')$ then give
\[
t^*-\beta_{n-1}(t^*,s')\leq t-\beta_n(t,s)+\epsilon<\gamma-\epsilon\leq\gamma^*,
\]
which is \eqref{eq: t*}. Let $F':=P(E_{\theta_1})$, and consider a $\rho$-ball $B_\rho$. After rescaling by $\rho^{-1}$, the following data satisfy the hypotheses of Theorem~\ref{thm: proj2} in $\R^{n-1}$ at scale $\delta/\rho$, with $(s,t,\gamma)$ replaced by $(s',t^*,\gamma^*)$ and $\eta$ by $C\epsilon$:
\begin{itemize}
\item the points $y\in F'\cap B_\rho$;
\item the tubes $L$ through them with directions in $\Omega_y$;
\item the shadings $Y(L)\cap B_\rho$.
\end{itemize}
The direction set $\Omega$ satisfies \eqref{eq: nonconcentrationkappa} by the discussion of projected directions above, at the coarser resolution $\delta/\rho$ after the uniformization of Step 1. Hence, by induction on dimension, $|F\cap B_\rho|_\delta\gtrapprox(\delta/\rho)^{-t^*}$. Each $y\in F'$ is $P(x)$ for some $x\in E_{\theta_1}$, and $\theta_1\in\Lambda_x$, so the fibre $P^{-1}(y)\cap E$ contains the shading of the $\theta_1$-tube through $x$. Since $E$ and the shadings are uniform, as in Step 4 this gives
\[
|E\cap P^{-1}(B_\rho)|_\delta\gtrapprox(\delta/\rho)^{-t^*+C\epsilon}\frac{|Y(T)|_\delta}{|Y(T_\rho)|_\rho}.
\]
By induction on scales,
\[
|E|_\delta\gtrapprox\delta^{-t^*+2C\epsilon}|Y(T)|_\delta\geq\delta^{-(t^*+\gamma)+3C\epsilon}=\delta^{-t-(C_1-3C)\epsilon}\geq\delta^{-t}
\]
once $C_1\geq3C$.
\end{proof}

Finally, we prove Theorem~\ref{thm: proj} using Theorem~\ref{thm: proj2}. 
\begin{proof}[Proof of Theorem~\ref{thm: proj}]
	Suppose Theorem~\ref{thm: proj} is true for some $\beta =\beta^*$ with $\eta_0>0$ in place of $\eta$ (here $\beta^*=0$ holds trivially, since $|P_\theta F|_\delta\geq1$), then Theorem~\ref{thm: proj2} implies there exists $\eta>0$ so that Theorem~\ref{thm: proj} holds for $\beta=\beta^*+\eta$. For $\beta^*+\eta\leq\beta_n(t,s)-\epsilon$, the parameter $\gamma=t-\beta$ used below satisfies $\gamma\geq t-\beta_n(t,s)+\epsilon$. So the gain $\eta$ can be chosen uniformly in $\beta^*$, depending only on $n,s,t,\kappa,\epsilon$, and finitely many steps reach $\beta=\beta_n(t,s)-\epsilon$. 
	
	We proceed with a proof by contradiction. Suppose Theorem~\ref{thm: proj} does not hold for some $E$ and $\Lambda$ for $\beta=\beta^*+\eta$. Let $\Lambda_{\mathrm{bad}}$ be the set of $\theta$ such that there is $E_{\theta}\subset E$ satisfying 
	\[
		|E_{\theta}|_{\delta}\geq \delta^{\eta}|E|_{\delta}  \quad \text{ and } \quad |P_{\theta}(E_{\theta})|_{\delta} \leq \delta^{-\beta^*-\eta}. 
	\]
Suppose $|\Lambda_{\mathrm{bad}}|_{\delta} \geq \delta^{\eta} |\Lambda|_{\delta}$.  Without loss of generality, we may assume $|E|_{\delta}\sim \delta^{-t}$. 

Decompose $E=\sqcup E_j \sqcup E_{\mathrm{small}}$ where $|E_{\mathrm{small}}|_{\delta} \leq \delta^{2\eta} |E|_{\delta}$ and each $E_j$ is uniform. For any $\theta \in \Lambda_{\mathrm{bad}}$, there exists $E_j$ such that 
\begin{equation}\label{eq: Ej}
	 |E_j\cap E_{\theta}|_{\delta} \gtrsim \delta^{\eta}|E_j|_{\delta}. 
	\end{equation} 
	 Let $\Lambda_j$ be the set of $\theta$ such that \eqref{eq: Ej} holds. By pigeonholing, there exists $j$ such that $|\Lambda_j|_{\delta} \gtrsim \delta^{2\eta}|\Lambda|_{\delta}$.
	 
	 To simplify the notation, we drop $j$ from the notation and use $\Lambda$ to denote $\Lambda_j$ and $E$ to denote $E_j$. From now on, $E$ is uniform.   Let $\gamma= t-\beta$. 
	 Then there is a  set of $\delta$-tubes  $\cT_{\theta}$  in direction $\theta$ such that 
\[
|\cup_{T\in \cT_{\theta} }T \cap E_\theta|_{\delta}  \geq  (1-\delta^{2\eta})|E_{\theta}|_{\delta} \text{ and  for any } T\in \cT_{\theta}, |T\cap E_{\theta}|_{\delta} \geq \delta^{-\gamma+\eta}. 
\]
Let $Y(T)\subset T\cap E_{\theta}$ be a uniform refinement.  Let $\cT=\bigcup_{\theta\in \Lambda} \cT_{\theta}$. By pigeonholing, there exists $\cT'\subset \cT, |\cT'|_{\delta}\gtrapprox |\cT|_{\delta}$ such that $Y(T)$ shares the same branching function as $T$ varies in $\cT'$. To simplify the notation, we use $\cT$ to denote $\cT'$.  Applying \cite[Theorem 2.13]{demeter2024szemer}, there exists a sequence of scales $\delta = \delta_J < \delta_{J-1} < \cdots \delta_1 < \delta_0=1$ such that $Y(T)$ is a $(\delta_j/\delta_{j-1}, \gamma_j, (\delta_j/\delta_{j-1})^{-\eta})$-set between scales $\delta_{j-1}$ and $\delta_j$ with $\gamma_J > \cdots > \gamma_1$. Let $\eta_1>0$ to be determined. If there exists $\gamma_j <\gamma-\eta_1$, then $\gamma_J> \gamma+10\eta$ when $\eta$ is sufficiently small compared to $\eta_1$ since $|Y(T)|_{\delta} \gtrapprox \delta^{-\gamma+\eta}$. But this can not happen by the assumption that Theorem~\ref{thm: proj} holds for $\beta=\beta^*$.  Since $E$ is uniform, for each $B_{\delta_{J-1}}\subset N_{\delta_{J-1}}E$, $E\cap B_{\delta_{J-1}}$ rescales to a Katz-Tao $(\delta_J/\delta_{J-1}, t, \delta^{-\eta})$-set $E_{\mathrm{re}}$. By taking the union of $\frac{(\delta_J/\delta_{J-1})^{-t} }{ |E\cap B_{\delta_{J-1}}|_{\delta_J}}$ random copies of $E_{\mathrm{re}}$, we can amplify $E_{\mathrm{re}}$ to be a  $(\delta_J/\delta_{J-1}, t, \delta^{-\eta})$-set and apply the assumption to conclude that $\gamma_J \leq \gamma$.  Thus $Y(T)$ is a $(\delta, \gamma, \delta^{-\eta_1})$-set and we apply Theorem~\ref{thm: proj2} to conclude the proof. 
\end{proof}

\subsection{Proofs of Theorem \ref{introthm:nDOrthProj}, Corollary \ref{introthm:nDOrthProjGeneral-j}, and Corollary \ref{cor:orth-exceptional}} \label{sec:integralgeometric}

In this section we prove Theorem \ref{introthm:nDOrthProj} and Corollary \ref{introthm:nDOrthProjGeneral-j}. We first prove Theorem \ref{introthm:nDOrthProj} and the first statement of Corollary \ref{introthm:nDOrthProjGeneral-j}, and then prove the second statement of Corollary \ref{introthm:nDOrthProjGeneral-j} and Corollary \ref{cor:orth-exceptional} by iterating Theorem \ref{introthm:nDOrthProj}.

We first deduce Theorem \ref{introthm:nDOrthProj} from Theorem \ref{thm: proj} by a discretization argument. For the convenience of the reader, we restate the first part of Theorem \ref{introthm:nDOrthProj}.

\begin{theorem} \label{thm: ctsproj}
    Let $s\in(0,n-1]$, $\kappa>0$, $C\geq 1$, and let $\sigma$ be a Borel probability measure on $\S^{n-1}$ which is $(s,\kappa,C)$-nonconcentrated on $(n-1)$-planes. Then for every Borel set $K\subset \R^n$,
    \[
    \dim P_\theta(K) \geq \beta_n(\dim K, s) \quad \text{ for $\sigma$-a.e. } \theta\in\S^{n-1}.
    \]
\end{theorem}

\begin{proof}
Write $t:=\dim K$. If $t=0$ there is nothing to prove, since $\beta_n(0,s)=0$, so assume $t>0$. Since $\beta_n$ is continuous and nondecreasing in its first argument and a countable union of $\sigma$-null sets is $\sigma$-null, it suffices to prove the following: for every $t'\in(0,t)$ and every $\epsilon>0$, the set
\[
N:=\{\theta\in \S^{n-1}: \dim P_\theta(K)<\beta-2\epsilon\}, \qquad \beta:=\beta_n(t',s),
\]
satisfies $\sigma^*(N)=0$, where $\sigma^*$ denotes the outer measure induced by $\sigma$. (Working with $\sigma^*$ allows us to avoid discussing the measurability of $N$ and of the sets below; we only use that $\sigma^*$ is monotone and countably subadditive, and that $\sigma^*(A)\leq \sigma(B)$ whenever $A\subset B$ with $B$ Borel.) We may assume $\beta-2\epsilon>0$, as otherwise $N=\emptyset$.

Suppose for the sake of contradiction that $\sigma^*(N)>0$. Let $\eta>0$ be given by Theorem \ref{thm: proj} applied with the parameters $n,\kappa,s,t'$ and $\epsilon$. By Frostman's lemma, there exists a Borel probability measure $\mu$ with compact support contained in $K$ such that $\mu(B(x,r))\leq r^{t'}$ for all $x\in\R^n$ and $r>0$. Let $k_0\in\N$ be large, to be determined later; in particular we require $\sum_{k\geq k_0}k^{-2}<\min\{1,\sigma^*(N)\}$.

\medskip

\noindent\emph{Step 1. Choosing a scale.} For $k\geq k_0$, let $N_k$ denote the set of $\theta\in N$ for which there exist at most $2^{(k+1)(\beta-2\epsilon)}$ closed balls of radius $2^{-k}$ in $\theta^\perp$ whose union $B$ satisfies $\mu(P_\theta^{-1}(B))\geq k^{-2}$. We claim $N=\bigcup_{k\geq k_0}N_k$. Indeed, if $\theta\in N$, then $\mathcal H^{\beta-2\epsilon}(P_\theta(K))=0$, so $P_\theta(K)$ can be covered by balls $B(y_i,r_i)\subset\theta^\perp$ with $r_i\leq 2^{-k_0}$ and $\sum_i r_i^{\beta-2\epsilon}\leq 1$. For $k\geq k_0$, let $\mathcal B_k$ be the family of balls $B(y_i,2^{-k})$ with $r_i\in(2^{-k-1},2^{-k}]$; then $|\mathcal B_k|\leq 2^{(k+1)(\beta-2\epsilon)}$. Since the sets $P_\theta^{-1}(\cup\mathcal B_k)$, $k\geq k_0$, cover $K$ and $\sum_{k\geq k_0}k^{-2}<1=\mu(K)$, there is some $k\geq k_0$ with $\mu(P_\theta^{-1}(\cup\mathcal B_k))\geq k^{-2}$, so $\theta\in N_k$.

By countable subadditivity and the choice of $k_0$, there exists $k\geq k_0$ with $\sigma^*(N_k)\geq k^{-2}$. Fix such $k$ and set $\delta:=2^{-k}$. For each $\theta\in N_k$, fix balls as in the definition of $N_k$ with union $B_\theta$, and let $K_\theta:=\supp\mu\cap P_\theta^{-1}(B_\theta)$. Then $K_\theta$ is Borel, $\mu(K_\theta)\geq k^{-2}$, and
\begin{equation}\label{eq:cts-small-proj}
|P_\theta(K_\theta)|_\delta\lesssim_n \delta^{-(\beta-2\epsilon)}.
\end{equation}

\medskip

\noindent\emph{Step 2. Discretizing $\mu$.} Since $\supp\mu$ is compact, $|\supp\mu|_\delta\lesssim \delta^{-n}$. Hence the cubes $Q\in\cD_\delta(\supp\mu)$ with $\mu(Q)\leq \delta^{2n}$ carry total mass $\lesssim\delta^{n}\leq k^{-2}/2$ (for $k_0$ large). Partition the remaining cubes into the at most $2nk$ classes $\cQ_j:=\{Q:\mu(Q)\in(2^{-j-1},2^{-j}]\}$. For each $\theta\in N_k$ there is $j=j(\theta)$ with $\mu(K_\theta\cap\bigcup\cQ_j)\geq (4nk^3)^{-1}$. By countable subadditivity, there exist $j$ and $\Theta\subset N_k$ with $\sigma^*(\Theta)\geq (2nk^3)^{-1}$ such that $j(\theta)=j$ for all $\theta\in\Theta$. Let $E:=\bigcup\cQ_j$. Then $|E|_\delta\leq 2^{j+1}$ and $|E|_\delta\geq 2^{j}\mu(E)\geq 2^j(4nk^3)^{-1}$. Moreover, for $x\in\R^n$ and $r\in[\delta,1]$,
\[
|E\cap B(x,r)|_\delta\leq 2^{j+1}\mu(B(x,r+\sqrt n\delta))\lesssim_n 2^{j}r^{t'}\lesssim_n k^3r^{t'}|E|_\delta,
\]
so $E$ is a $(\delta,t',\delta^{-\eta})$-set for $k_0$ large. For $\theta\in\Theta$, let $F_\theta\subset E$ be the union of the cubes in $\cQ_j$ which intersect $K_\theta$. Then
\[
|F_\theta|_\delta\geq 2^j\mu(F_\theta)\geq 2^{j}\mu(K_\theta\cap E)\geq \frac{2^j}{4nk^3}\geq \frac{|E|_\delta}{8nk^3}\geq\delta^\eta|E|_\delta
\]
for $k_0$ large, and since $P_\theta(F_\theta)$ is contained in the $\sqrt n\delta$-neighborhood of $P_\theta(K_\theta)$, \eqref{eq:cts-small-proj} gives
\begin{equation}\label{eq:cts-small-proj-F}
|P_\theta(F_\theta)|_\delta\lesssim_n \delta^{-(\beta-2\epsilon)}.
\end{equation}

\medskip

\noindent\emph{Step 3. Discretizing $\sigma$.} Let $\cQ'$ denote the family of cubes in $\cD_\delta(\R^n)$ intersecting $\S^{n-1}$; then $|\cQ'|\lesssim\delta^{-(n-1)}$, so the cubes $Q\in\cQ'$ with $\sigma^*(\Theta\cap Q)\leq\delta^{2n}$ contribute at most $\sigma^*(\Theta)/2$ in total (for $k_0$ large). Partition the remaining cubes into the at most $2nk$ classes $\cQ'_i:=\{Q\in\cQ':\sigma^*(\Theta\cap Q)\in(2^{-i-1},2^{-i}]\}$. By subadditivity, there is $i$ with
\[
\sum_{Q\in\cQ'_i}\sigma^*(\Theta\cap Q)\geq \frac{\sigma^*(\Theta)}{4nk}\geq \frac{1}{8n^2k^4}.
\]
For each $Q\in\cQ_i'$ choose a point $\theta_Q\in\Theta\cap Q$ and let $\Lambda:=\{\theta_Q:Q\in\cQ'_i\}\subset\Theta$. Then $|\Lambda|_\delta=|\cQ_i'|\geq 2^{i}(8n^2k^4)^{-1}$. Using that dyadic cubes are disjoint Borel sets, for $x\in\R^n$ and $r\in[\delta,1]$,
\begin{align*}
|\Lambda\cap B(x,r)|_\delta&\leq 2^{i+1}\sum_{\substack{Q\in\cQ'_i\\ Q\cap B(x,r)\neq\emptyset}}\sigma^*(\Theta\cap Q) \\
&\leq 2^{i+1}\sigma(B(x,r+\sqrt n\delta)) \\
&\lesssim_n C2^{i}r^{s} \\
&\lesssim_n Ck^4r^s|\Lambda|_\delta,
\end{align*}
where we used that $B(x,2\sqrt n r)\cap\S^{n-1}$ is contained in a ball of radius $4\sqrt nr$ centered on $\S^{n-1}$. Similarly, for every hyperplane $\Sigma$ through the origin and $r\in[\delta,1]$,
\[
|\Lambda\cap\Sigma^{(r)}|_\delta\leq 2^{i+1}\sigma(\Sigma^{(r+\sqrt n\delta)})\lesssim_n Ck^4r^{\kappa}|\Lambda|_\delta.
\]
Hence, for $k_0$ large, $\Lambda$ is a $(\delta,s,\delta^{-\eta})$-set satisfying \eqref{eq: nonconcentrationkappa}.

\medskip

\noindent\emph{Step 4. Conclusion.} For $k_0$ large, Theorem \ref{thm: proj} applies to $\Lambda$ and $E$ and yields $\Lambda'\subset\Lambda$ with $|\Lambda'|_\delta\geq(1-\delta^{20\eta})|\Lambda|_\delta>0$. Pick $\theta\in\Lambda'\subset\Theta$. Since $F_\theta\subset E$ and $|F_\theta|_\delta\geq\delta^\eta|E|_\delta$, Theorem \ref{thm: proj} gives $|P_\theta(F_\theta)|_\delta\geq\delta^{-(\beta-\epsilon)}$, which contradicts \eqref{eq:cts-small-proj-F} once $\delta=2^{-k}\leq 2^{-k_0}$ is sufficiently small. Hence $\sigma^*(N)=0$ as desired.
\end{proof}

\begin{proof}[Proof of Theorem \ref{introthm:nDOrthProj}]
The first statement is Theorem \ref{thm: ctsproj}. For the second, let $0<s<\dim\Lambda$ and let $\sigma$ be as in Definition \ref{def:nonconcentrated} (with $m=n-1$) with $\sigma(\Lambda)=1$. By Theorem \ref{thm: ctsproj}, $\sigma$-almost every $\theta\in\Lambda$ satisfies $\dim P_\theta(K)\geq\beta_n(\dim K,s)$; in particular, $\sup_{\theta\in\Lambda}\dim P_\theta(K)\geq \beta_n(\dim K,s)$. Letting $s\nearrow\dim\Lambda$ and using continuity of $\beta_n$ completes the proof.
\end{proof}

In the remainder of this section, we prove the first statement of Corollary \ref{introthm:nDOrthProjGeneral-j}, together with its second statement in the case $j=0$; the case $j\geq1$ is proved at the end of this section. We restate this part here for the convenience of the reader.

\begin{corollary}
    Let $1\leq m \leq n-1$, let $U\subset\R^n$ be an $(m+1)$-dimensional subspace, let $s\in(0,m]$, $\kappa>0$, $C\geq 1$, and let $\sigma$ be a Borel probability measure on $\S^{n-1}$ with $\sigma(U)=1$ which is $(s,\kappa,C)$-nonconcentrated on $m$-planes. Then for every Borel set $K\subset \R^n$,
    \[
    \dim P_\theta(K) \geq \beta_{m+1}(\dim K, s) \quad\text{ for $\sigma$-a.e. }\theta\in\S^{n-1}.
    \]
    Consequently, if $\Lambda\subset U\cap\S^{n-1}$ is a Borel set which is nonconcentrated on $m$-planes, then $\sup_{\theta \in \Lambda} \dim P_\theta(K) \geq \beta_{m+1}(\dim K, \dim \Lambda)$.
\end{corollary}

\begin{proof}
The second statement follows from the first exactly as in the proof of Theorem \ref{introthm:nDOrthProj}, so we prove the first. If $m=n-1$, then $U=\R^n$ and the statement is Theorem \ref{thm: ctsproj}. So let $1\leq m\leq n-2$.

We may assume $K$ is compact. Indeed, since $K$ is Borel, there exist compact sets $K_j\subset K$ with $\dim K_j\to\dim K$. If the conclusion holds for each $K_j$, then since $P_\theta(K_j)\subset P_\theta(K)$, a countable union of $\sigma$-null sets is $\sigma$-null, and $\beta_{m+1}$ is continuous and nondecreasing in its first argument, the conclusion holds for $K$. We proceed by applying Marstrand's projection onto a generic $m+1$-plane.

Marstrand's projection theorem states that for $\gamma_{n,m+1}$-a.e. $V\in \mathcal G(n,m+1)$,
\begin{equation} \label{eqn:MarstrandStep}
\dim \pi_V(K)  = \min\{\dim K, m+1\}
\end{equation}
where $\pi_V$ is orthogonal projection onto $V$. Let $\Sigma : \R^n \setminus \{0\} \to \mathbb{S}^{n-1}$ be defined via $\Sigma(y) = \frac{y}{|y|}$. Moreover, given $\theta \in \mathbb{S}^{n-1}$ such that $\pi_V(\theta) \neq 0$, let $\overline{\theta} := \Sigma(\pi_V(\theta)).$

\begin{claim} \label{cor:claim1}
For $\gamma_{n,m+1}$-a.e. $V\in\mathcal G(n,m+1)$, the map $\pi_V|_U:U\to V$ is a linear isomorphism. For such $V$, writing $\S^m:=V\cap\S^{n-1}$, the map
\[
g:=\Sigma\circ\pi_V: U\cap\S^{n-1}\to\S^m, \qquad g(\theta)=\overline\theta,
\]
is a bilipschitz bijection, and $\overline\sigma:=g_\#\sigma$ is a Borel probability measure on $\S^m$ which, viewed in $V\cong\R^{m+1}$, is $(s,\kappa,C_V)$-nonconcentrated on $m$-planes of $V$ for some $C_V\geq 1$.
\end{claim}

\noindent We verify this claim momentarily, and use them to complete the proof.

Fix $V$ such that both \eqref{eqn:MarstrandStep} and the conclusion of Claim \ref{cor:claim1} hold. Since $K$ is compact, $\pi_V(K)$ is compact and thus Borel. For $\omega\in\S^m$, let $P^V_\omega:V\to V\cap\omega^\perp$ denote orthogonal projection within $V$. Note that for all $t \geq 0$, \[
    \beta_{m+1}(\min\{t,m+1\}, s) = \beta_{m+1}(t,s).
    \]
Thus, applying Theorem \ref{thm: ctsproj} in $V\cong\R^{m+1}$ to $\pi_V(K)$ and $\overline\sigma$, for $\overline\sigma$-a.e. $\omega\in\S^m$,
\[
\dim P^V_{\omega}(\pi_V(K))\geq\beta_{m+1}(\min\{\dim K,m+1\},s)=\beta_{m+1}(\dim K,s).
\]
Since $g$ is a bijection and $\overline\sigma=g_\#\sigma$, it follows that $\dim P^V_{\overline\theta}(\pi_V(K))\geq\beta_{m+1}(\dim K,s)$ for $\sigma$-a.e. $\theta\in U\cap\S^{n-1}$.

\begin{claim} \label{cor:claim2}
For all $\theta$ with $\pi_V(\theta) \neq 0$,
\[
P^V_{\overline{\theta}}\circ\pi_V = P^V_{\overline{\theta}}\circ P_\theta,
\]
where the right-hand side is understood as $\pi_Z\circ P_\theta$ with $Z:=V\cap\overline\theta^{\perp}$.
\end{claim}
Since $\pi_V(\theta)\neq 0$ for all $\theta\in U\cap\S^{n-1}$ by Claim \ref{cor:claim1}, by Claim \ref{cor:claim2} and the Lipschitz property of $\pi_Z$, for $\sigma$-a.e. $\theta$,
\[
\dim P_\theta(K)\geq \dim \pi_Z(P_\theta(K))=\dim P^V_{\overline\theta}(\pi_V(K))\geq\beta_{m+1}(\dim K,s),
\]
which proves the corollary.

It now suffices to prove the claims. We first prove Claim \ref{cor:claim1}. Firstly, we show that for $\gamma_{n,m+1}$-a.e. $V\in \mathcal G(n,m+1),$ one has $U \cap V^\perp = \{0\}$ and thus $\pi_V\bigr|_{U} : U \to V$ is injective. To this end, since the map $V\mapsto V^\perp$ pushes $\gamma_{n,m+1}$ forward to $\gamma_{n,n-(m+1)}$, it suffices to show that 
\[
B := \{W \in \mathcal G(n,n-(m+1)) : W\cap U \neq \{0\}\}
\]
is $\gamma_{n,n-(m+1)}$-null. Indeed, as $n-(m+1) + (m+1) = n$, we have $W \cap U \neq \{0\}$ if and only if $U + W \neq \R^n$. Moreover, $\ker(\pi_U + \pi_W) = (U+W)^\perp$, and so
\[
B = \{W : \det (\pi_U + \pi_W) = 0\}.
\]
This is the zero set of a polynomial in the entries of $\pi_W$, and moreover this polynomial is not identically zero (take $W = U^\perp$ and thus $\pi_U + \pi_W = I$). Since $\gamma_{n,n-(m+1)}$ is absolutely continuous with Lebesgue measure on smooth charts and $\mathcal G(n,n-(m+1))$ is connected, the zero set of a non-identically zero polynomial on $\mathcal G(n,n-(m+1))$ must have null $\gamma_{n,n-(m+1)}$ measure. Thus, $B$ is $\gamma_{n,n-(m+1)}$-null as claimed, and thus $\pi_V\bigr|_U$ is injective. 

Fix one such $V\in \mathcal G(n,m+1)$. Since $\pi_V\bigr|_U$ is injective and maps the $m+1$-dimensional subspace $U$ to the $m+1$-dimensional subspace $V$, it is thus a linear isomorphism. In particular, $\pi_V\bigr|_U$ is bilipschitz, with
\[
c_V |u| \leq |\pi_V(u)| \leq |u| \quad \forall u \in U
\]
where $c_V := \min\{|\pi_V(u)| : u \in \mathbb{S}^{m}\subset U\}>0$. Notice that since $u \in \mathbb{S}^m$, $|u|>0$, and thus for all $\theta \in U\cap\S^{n-1}$, $|\pi_V(\theta)| >0$. This proves the first statement of the claim.

Write $A:=\pi_V|_U$, so that $\|A\|\leq 1$ and $\|A^{-1}\|=c_V^{-1}$. Since $|A\theta|\in[c_V,1]$ for $\theta\in U\cap\S^{n-1}$ and $\Sigma$ is Lipschitz on $\{y:|y|\geq c_V\}$ with constant $\lesssim c_V^{-1}$, the map $g$ is Lipschitz; its inverse $g^{-1}(\omega)=\Sigma(A^{-1}\omega)$ is Lipschitz for the same reason, since $|A^{-1}\omega|\in[1,c_V^{-1}]$ for $\omega\in\S^m$. Hence $g$ is a bilipschitz bijection with some constant $L=L(V)$. In particular, $\overline\sigma$ is a Borel probability measure on $\S^m$ with
\[
\overline\sigma(B(\omega,r))=\sigma(g^{-1}(B(\omega,r)))\leq\sigma(B(g^{-1}(\omega),Lr))\leq CL^sr^s.
\]
Now let $\overline W\subset V$ be an $m$-dimensional subspace and let $W:=A^{-1}(\overline W)$, an $m$-dimensional subspace of $U$. If $\theta\in U\cap\S^{n-1}$ satisfies $g(\theta)\in\overline W^{(r)}$, then $\dist(A\theta,\overline W)=|A\theta|\dist(g(\theta),\overline W)\leq r$, and hence $\dist(\theta,W)\leq\|A^{-1}\|\dist(A\theta,\overline W)\leq c_V^{-1}r$. Thus,
\[
\overline\sigma(\overline W^{(r)})\leq\sigma(W^{(c_V^{-1}r)})\leq Cc_V^{-\kappa}r^\kappa.
\]
Hence, $\overline\sigma$ is $(s,\kappa,C_V)$-nonconcentrated on $m$-planes of $V$ with $C_V:=C\max\{L^s,c_V^{-\kappa}\}$, finishing the proof of Claim \ref{cor:claim1}.

We now prove Claim \ref{cor:claim2}. Given $v \in V$, 
\[
\langle v, \theta\rangle = \langle v, \pi_V(\theta)\rangle = |\pi_V(\theta)| \langle v, \overline{\theta}\rangle.
\]
Since $\pi_V(\theta) \neq 0$, this implies that $v\bot \overline{\theta}$ if and only if $v \bot \theta$. Therefore, 
\[
V \cap \overline{\theta}^\perp = V\cap \theta^\perp.
\]
Hence, $Z=V\cap\overline{\theta}^\perp$ is contained in both $V$ and $\theta^\perp$. Since $W\subset W'$ implies $\pi_W = \pi_W \circ \pi_{W'},$ it follows that
\[
\pi_Z = \pi_Z\circ \pi_V \quad \text{ and } \quad 
\pi_Z = \pi_Z \circ P_\theta.
\]
Since $P^V_{\overline\theta}=\pi_Z|_V$, this proves the claim.
\end{proof}

We now prove the second statement of Corollary \ref{introthm:nDOrthProjGeneral-j} for $j\geq1$. The argument is an induction on the codimension. We first project along a well-chosen direction $\theta_0\in\Lambda$, and then apply the codimension one estimate again inside $\theta_0^\perp$, with $\sigma$ replaced by its radial projection from $\theta_0$. Theorem \ref{introthm:nDOrthProj} supplies the estimate at each step, while Corollary \ref{intro-cor:thin tubes sphere}, which plays the role of Beck's theorem, guarantees that $\theta_0$ can be chosen so that this radial projection is still nonconcentrated.

We use the projections $P_{\theta_0,\dots,\theta_j}$ and the exponents $\beta_n^{(j)}$ defined in \eqref{eq:iterated-exponent}, as well as the radial projections $p_{\theta_0}$ on the sphere from Section \ref{sec:intro-radial}. Recall that $p_{\theta_0}(\theta)$ is the unit vector in $\theta_0^\perp$ pointing towards $\theta$, so that $p_{\theta_0}(\theta)=p_{\theta_0}(\theta')$ exactly when $\theta,\theta'$ lie in the same half of a $2$-plane through $\theta_0$. For a linear subspace $W\subset\R^n$ we write $\pi_W$ for orthogonal projection onto $W$, and $\langle\theta_0,\dots,\theta_j\rangle$ for the span of $\theta_0,\dots,\theta_j$. We also write $s_i:=\min\{s,n-1-i\}$, so that \eqref{eq:iterated-exponent} reads $t_{i+1}=\beta_{n-i}(t_i,s_i)$. At step $i$ we work in $\R^{n-i}$ with directions in $\S^{n-1-i}$, and $s_i$ is the largest dimension that a set of directions there can have, so $s_i\in(0,n-1-i]$ lies in the range of \eqref{intro:beta-definition}.

The main step is the following theorem, which is the case $m=n-1$ of Corollary \ref{introthm:nDOrthProjGeneral-j} at the level of measures.

\begin{theorem}\label{thm:iterated}
Let $n\geq2$, $0\leq j\leq n-2$, $s\in(0,n-1]$, $\kappa>0$ and $C\geq1$, and let $\sigma$ be a Borel probability measure on $\S^{n-1}$ which is $(s,\kappa,C)$-nonconcentrated on $(n-1)$-planes. Then for every Borel set $K\subset\R^n$ and every Borel set $\Lambda\subset\S^{n-1}$ with $\sigma(\Lambda)=1$,
\[
\sup_{\theta_0,\dots,\theta_j\in\Lambda}\dim P_{\theta_0,\dots,\theta_j}(K)\geq\beta_n^{(j)}(\dim K,s).
\]
\end{theorem}

The case $j=0$ follows from Theorem \ref{thm: ctsproj}, since $\sigma(\Lambda)=1$. Before giving the proof, we show that the recursion \eqref{eq:iterated-exponent} has a closed form.

\begin{proposition}\label{prop:iterated-closed}
Let $n\geq2$, $s\in(0,n-1)$ and $0\leq t\leq n$, and let $k:=\lfloor s\rfloor\leq n-2$. Then for every $0\leq j\leq n-2-k$,
\[
\beta_n^{(j)}(t,s)=\min\left\{t,\ s+\frac{(n-k-1-j)(t-s)}{n-k},\ (k+1)+\frac{(n-k-2-j)(t-k-1)}{n-k-1}\right\}.
\]
More precisely, $\beta_n^{(j)}(t,s)$ equals the first term if $t\leq s$, the second term if $s<t$ and $t+(n-k-1)s\leq(n-k)(k+1)$, and the third term if $t+(n-k-1)s\geq(n-k)(k+1)$. Moreover, for $n-2-k<j\leq n-2$,
\[
\beta_n^{(j)}(t,s)=\min\{\beta_n^{(n-2-k)}(t,s),\,n-1-j\},
\]
and if $s=n-1$, then $\beta_n^{(j)}(t,s)=\min\{t,n-1-j\}$ for every $0\leq j\leq n-2$.
\end{proposition}

In the language of Section \ref{sec:sharp-heuristic}, write $m:=n-k$, $u:=t-k$ and $b:=s-k\in[0,1)$. Then the second term is $k+\frac{(m-1-j)u+(j+1)b}{m}$, which is the exponent for $s\leq1$ in dimension $m$ with $k$ full coordinates added, and the third term is $(k+1)+\frac{(m-2-j)(u-1)}{m-1}$, which is the same exponent with $k+1$ full coordinates and $b=0$. Thus the recursion \eqref{eq:iterated-exponent} uses the same number of full coordinates at every step. For $j=0$ the proposition reduces to Lemma \ref{lem:beta-structure}.

\begin{proof}[Proof of Proposition \ref{prop:iterated-closed}]
We first treat the last two statements. Let $d\geq2$ and $t'\in[0,d]$. For every $0\leq k'\leq d-1$ we have $\max\{d-1-k',0\}+k'=d-1$, so $\beta_{d,k'}(t',d-1)=t'+\frac{d-1-t'}{d-k'}$ lies between $t'$ and $d-1$, and hence $\beta_d(t',d-1)=\min\{t',d-1\}$. If $i>n-2-k$, then $n-1-i\leq k\leq s$, so $s_i=n-1-i$ is the dimension of the whole sphere $\S^{n-1-i}$ and $t_{i+1}=\min\{t_i,n-1-i\}$. Iterating gives $t_{j+1}=\min\{t_{n-1-k},n-1-j\}$ for $j>n-2-k$, since the numbers $n-1-i$ decrease in $i$. If $s=n-1$, the same argument applies with $k=n-1$ from $i=0$ onwards.

We now prove the first statement, and we may assume that $s\notin\Z$: both sides are continuous in $s$, since $\beta_n^{(j)}$ is a composition of continuous functions, and the case $s=k$ then follows by letting $s\searrow k$. Since $n-1-i\geq k+1>s$ for $i\leq n-2-k$, we have $s_i=s$ at every step. Let $d=n-i\geq k+2$ and $t'\in[0,d]$. By Lemma \ref{lem:beta-structure}, $\beta_d(t',s)=t'$ if $t'\leq s$, and otherwise $\beta_d(t',s)=\min\{\beta_{d,k}(t',s),\beta_{d,k+1}(t',s)\}$, where
\[
\beta_{d,k}(t',s)=t'-\frac{t'-s}{d-k},\qquad\beta_{d,k+1}(t',s)=t'-\frac{t'-k-1}{d-k-1},
\]
and
\[
\beta_{d,k+1}(t',s)-\beta_{d,k}(t',s)=\frac{(d-k)(k+1)-t'-(d-k-1)s}{(d-k)(d-k-1)}.
\]
In particular, for $t'>s$ the minimum is attained at $k$ if $t'+(d-k-1)s\leq(d-k)(k+1)$, and at $k+1$ if $t'+(d-k-1)s\geq(d-k)(k+1)$. Write
\[
b_i:=s+\frac{(n-k-i)(t-s)}{n-k},\qquad c_i:=(k+1)+\frac{(n-k-1-i)(t-k-1)}{n-k-1},
\]
so that $b_0=c_0=t$, $\beta_{n-i,k}(b_i,s)=b_{i+1}$ and $\beta_{n-i,k+1}(c_i,s)=c_{i+1}$. We treat the three regimes in turn.

If $t\leq s$, then $\beta_d(t,s)=t$ for every $d$, so $t_i=t$ for all $i$.

If instead $s<t$ and $t+(n-k-1)s\leq(n-k)(k+1)$, we show by induction on $i$ that $t_i=b_i$, $s<b_i$ and $b_i+(n-i-k-1)s\leq(n-i-k)(k+1)$; the case $i=0$ is the hypothesis. By the previous paragraph, $t_{i+1}=\beta_{n-i,k}(b_i,s)=b_{i+1}$. Moreover, with $d=n-i$, $b_{i+1}-s=\frac{d-k-1}{d-k}(b_i-s)>0$, and using $b_i\leq(d-k)(k+1)-(d-k-1)s$,
\begin{align*}
b_{i+1}=\frac{(d-k-1)b_i+s}{d-k}&\leq\frac{(d-k-1)(d-k)(k+1)-\big((d-k-1)^2-1\big)s}{d-k} \\
&=(d-k-1)(k+1)-(d-k-2)s,
\end{align*}
which is the inductive condition at step $i+1$.

If finally $t+(n-k-1)s\geq(n-k)(k+1)$, then $t\geq(n-k)(k+1)-(n-k-1)s>k+1>s$, and we show by induction that $t_i=c_i$, $c_i\geq k+1$ and $c_i+(n-i-k-1)s\geq(n-i-k)(k+1)$. Since $c_i>s$, the inductive condition gives $t_{i+1}=\beta_{n-i,k+1}(c_i,s)=c_{i+1}$. Moreover, with $d=n-i$, $c_{i+1}-(k+1)=\frac{d-k-2}{d-k-1}(c_i-k-1)\geq0$, and using $c_i\geq(d-k)(k+1)-(d-k-1)s$,
\begin{align*}
c_{i+1}&=\frac{(d-k-2)c_i+k+1}{d-k-1}\\
&\geq\frac{\big((d-k-2)(d-k)+1\big)(k+1)-(d-k-2)(d-k-1)s}{d-k-1}\\
&=(d-k-1)(k+1)-(d-k-2)s,
\end{align*}
which is the inductive condition at step $i+1$.

It remains to identify the minimum. A direct computation gives
\[
c_{j+1}-b_{j+1}=\frac{(j+1)\big((n-k)(k+1)-t-(n-k-1)s\big)}{(n-k)(n-k-1)}.
\]
Since $b_{j+1}$ lies between $s$ and $t$ and $c_{j+1}$ lies between $k+1$ and $t$, the minimum equals $t$ when $t\leq s$, equals $b_{j+1}$ when $s<t$ and $t+(n-k-1)s\leq(n-k)(k+1)$, and equals $c_{j+1}$ when $t+(n-k-1)s\geq(n-k)(k+1)$.
\end{proof}

When $k=0$, $s<t$ and $t+(n-1)s\leq n$, Theorem \ref{introthm:nDOrthProj} is exactly sharp by Theorem \ref{thm:sharp-cts}(i) with $\lfloor s\rfloor=0$. At scale $\delta$, with $|\Lambda|=\delta^{-s}$ and $|X|=\delta^{-t}$ the numbers of $\delta$-balls needed to cover the supports of $\sigma$ and $K$, the exponent $\frac{(n-1-j)t+(j+1)s}{n}$ then corresponds to the count $|\Lambda|^{\frac{j+1}{n}}|X|^{\frac{n-1-j}{n}}$.

The proof of Theorem \ref{thm:iterated} rests on three facts. The first is an exact identity, which says that projecting along $\theta_0$ first costs nothing when $\theta_0$ is one of the directions being projected out.

\begin{lemma}\label{lem:iterated-identity}
Let $\theta_0\in\S^{n-1}$ and $\theta_1,\dots,\theta_j\in\S^{n-1}\setminus\{\pm\theta_0\}$, and put $\bar\theta_i:=p_{\theta_0}(\theta_i)$ and $W:=\langle\bar\theta_1,\dots,\bar\theta_j\rangle^\perp\cap\theta_0^\perp$. Then for every $K\subset\R^n$,
\[
P_{\theta_0,\theta_1,\dots,\theta_j}(K)=\pi_W\big(P_{\theta_0}(K)\big).
\]
\end{lemma}

\begin{proof}
Since $\theta_i=\langle\theta_i,\theta_0\rangle\theta_0+|P_{\theta_0}(\theta_i)|\,\bar\theta_i$ with $P_{\theta_0}(\theta_i)\neq0$, we have $\langle\theta_0,\theta_1,\dots,\theta_j\rangle=\langle\theta_0,\bar\theta_1,\dots,\bar\theta_j\rangle$. As each $\bar\theta_i$ is orthogonal to $\theta_0$, the orthogonal complement of this span is $W$. Since $W\subset\theta_0^\perp$, we have $\pi_W=\pi_W\circ P_{\theta_0}$, and the claim follows.
\end{proof}

The second fact says that radial projection from $\theta_0$ does not move points closer to subspaces. Consequently, non-concentration on hyperplanes passes to the radial projection of $\sigma$ with the same exponent and no loss.

\begin{lemma}\label{lem:iterated-inherit}
Let $\theta_0\in\S^{n-1}$, let $W\subset\theta_0^\perp$ be a linear subspace, and put $V:=\langle\theta_0\rangle\oplus W$. Then
\[
\dist(\theta,V)\leq\dist(p_{\theta_0}(\theta),W)\qquad\text{for all }\theta\in\S^{n-1}\setminus\{\pm\theta_0\}.
\]
In particular, $p_{\theta_0}^{-1}(W^{(r)})\subset V^{(r)}$ for every $r>0$.
\end{lemma}

\begin{proof}
Write $u:=P_{\theta_0}(\theta)$, so that $\theta=\langle\theta,\theta_0\rangle\theta_0+u$ and $p_{\theta_0}(\theta)=u/|u|$. Let $W'$ be the orthogonal complement of $W$ inside $\theta_0^\perp$, so that $V^\perp=W'$. Since $\theta_0\perp W'$ and $u/|u|\in\theta_0^\perp$,
\[
\dist(\theta,V)=|\pi_{W'}(\theta)|=|\pi_{W'}(u)|=|u|\,\big|\pi_{W'}(u/|u|)\big|=|u|\dist(p_{\theta_0}(\theta),W),
\]
and $|u|\leq1$.
\end{proof}

We will apply Lemma \ref{lem:iterated-inherit} in two ways. When $W$ is a hyperplane of $\theta_0^\perp$, $V$ is a hyperplane of $\R^n$, and the lemma transfers the hyperplane condition. When $W=\langle\phi\rangle$ is a line, $V=\langle\theta_0,\phi\rangle$ is a $2$-plane, and the lemma shows that the preimage of the ball $B(\phi,r)$ lies in the $r$-neighborhood of $V$, since $\dist(p_{\theta_0}(\theta),\langle\phi\rangle)\leq|p_{\theta_0}(\theta)-\phi|$. In other words, preimages of balls under $p_{\theta_0}$ are contained in neighborhoods of great circles through $\theta_0$.

The third fact is the analogue of Beck's theorem. In the discrete setting, Beck's theorem shows that for a positive proportion of $\theta_0\in\Lambda$, radial projection from $\theta_0$ does not collapse $\Lambda$. In the continuum, we need that for a positive measure set of $\theta_0$, the radial projection of a large part of $\sigma$ from $\theta_0$ is still a Frostman measure with nearly the same exponent. By the previous paragraph, this is a statement about thin great circle tubes, and we deduce it from Corollary \ref{cor:thin tubes sphere}.

\begin{lemma}\label{lem:iterated-beck}
Let $n\geq3$, and let $\sigma$ be $(s,\kappa,C)$-nonconcentrated on $(n-1)$-planes. Put $s_1:=\min\{s,n-2\}$. For every $\epsilon>0$ there exist $c>0$, $A\geq1$, a Borel set $\Theta\subset\S^{n-1}$ with $\sigma(\Theta)\geq c$, and for each $\theta_0\in\Theta$ a Borel set $G_{\theta_0}\subset\S^{n-1}$ with $\dist(G_{\theta_0},\{\pm\theta_0\})\geq c$ and $\sigma(G_{\theta_0})\geq c$, such that
\[
\sigma\big(G_{\theta_0}\cap p_{\theta_0}^{-1}(B(\phi,r))\big)\leq A\,r^{s_1-\epsilon}\qquad\text{for all }\phi\in\S^{n-1}\cap\theta_0^\perp\text{ and }r>0.
\]
\end{lemma}

\begin{proof}
We may assume $\epsilon<s_1$. Let $m:=\lceil s_1\rceil$, so that $1\leq m\leq n-2$ and $s_1\in(m-1,m]$, and let $s':=s_1-\epsilon/2$; shrinking $\epsilon$, we may assume $s'>m-1$. Since $\sigma(B(\theta,r))\leq Cr^s$ and $s'<s$, we have $\cE_{s'}(\sigma)<\infty$. Moreover, every $(m+1)$-dimensional subspace $V$ is contained in a hyperplane, and $\sigma$ gives zero mass to every hyperplane through $0$ since $\sigma(V^{(r)})\leq Cr^\kappa$, so $\sigma(V)=0$. Applying Corollary \ref{cor:thin tubes sphere} with $\mu=\nu=\sigma$ and $s=t=s'$, and noting that $s_1-\epsilon<s'=\min\{s',m\}$, we find $K_1,c_1>0$ and a Borel set $G\subset\S^{n-1}\times\S^{n-1}$ with $(\sigma\times\sigma)(G)\geq c_1$ such that
\[
\sigma(\Gamma^{(r)}\cap G|_{\theta_0})\leq K_1r^{s_1-\epsilon}
\]
for all $\theta_0$, all $r>0$ and all $2$-dimensional subspaces $\Gamma\ni\theta_0$.

We next remove the pairs with $\theta$ close to $\pm\theta_0$. Since $\sigma$ has no atoms, Fubini's theorem shows that the set $\{(\theta_0,\theta):\theta=\pm\theta_0\}$ is $(\sigma\times\sigma)$-null, so we may choose $\rho>0$ such that $D_\rho:=\{(\theta_0,\theta):\dist(\theta,\{\pm\theta_0\})<\rho\}$ satisfies $(\sigma\times\sigma)(D_\rho)\leq c_1/2$. Let $G':=G\setminus D_\rho$, so that $(\sigma\times\sigma)(G')\geq c_1/2$, and let $\Theta:=\{\theta_0:\sigma(G'|_{\theta_0})\geq c_1/4\}$, which is Borel by Fubini's theorem. Since $c_1/2\leq(\sigma\times\sigma)(G')\leq\sigma(\Theta)+c_1/4$, we have $\sigma(\Theta)\geq c_1/4$. For $\theta_0\in\Theta$ we put $G_{\theta_0}:=G'|_{\theta_0}$, so that $\dist(G_{\theta_0},\{\pm\theta_0\})\geq\rho$.

It remains to verify the ball condition. Fix $\theta_0\in\Theta$, $\phi\in\S^{n-1}\cap\theta_0^\perp$ and $r>0$, and let $\Gamma:=\langle\theta_0,\phi\rangle$. By Lemma \ref{lem:iterated-inherit} and the paragraph following it, $p_{\theta_0}^{-1}(B(\phi,r))\subset\Gamma^{(r)}$, and therefore
\[
\sigma\big(G_{\theta_0}\cap p_{\theta_0}^{-1}(B(\phi,r))\big)\leq\sigma(\Gamma^{(r)}\cap G|_{\theta_0})\leq K_1r^{s_1-\epsilon}.
\]
Taking $c:=\min\{c_1/4,\rho\}$ and $A:=\max\{K_1,1\}$ completes the proof.
\end{proof}

\begin{proof}[Proof of Theorem \ref{thm:iterated}]
We induct on $j$, and claim the statement simultaneously for every ambient dimension $n\geq j+2$, every $(s,\kappa,C)$ and every $\Lambda$. The case $j=0$ is Theorem \ref{thm: ctsproj}, so let $j\geq1$; then $n\geq3$. Write $t:=\dim K$. Since $\beta_n^{(j)}$ is continuous and nondecreasing in each argument, being a composition of such functions, and since every Borel set contains compact subsets of dimension arbitrarily close to its own, we may assume that $K$ is compact. Fix $\epsilon>0$.

We first choose $\theta_0$, which must be good for $K$ and good for $\sigma$ at the same time. By Theorem \ref{thm: ctsproj}, the set of $\theta$ with $\dim P_\theta(K)<\beta_n(t,s)-\epsilon$ is $\sigma$-null. Let $c$, $A$, $\Theta$ and $G_{\theta_0}$ be as in Lemma \ref{lem:iterated-beck}. Since $\sigma(\Theta)\geq c>0$ and $\sigma(\Lambda)=1$, we may choose $\theta_0\in\Theta\cap\Lambda$ with $\dim P_{\theta_0}(K)\geq\beta_n(t,s)-\epsilon=t_1-\epsilon$. By inner regularity, there is a compact set $G\subset G_{\theta_0}\cap\Lambda$ with $\sigma(G)\geq c/2$. Put
\[
Y:=P_{\theta_0}(K)\subset\theta_0^\perp\cong\R^{n-1},\qquad\bar\sigma:=\frac{(p_{\theta_0})_\#(\sigma|_{G})}{\sigma(G)},\qquad\bar\Lambda:=p_{\theta_0}(G).
\]
Then $Y$ is compact with $\dim Y\geq t_1-\epsilon$, and $\bar\sigma$ is a Borel probability measure on $\S^{n-1}\cap\theta_0^\perp\cong\S^{n-2}$. Since $G$ is compact and stays away from $\pm\theta_0$, the map $p_{\theta_0}$ is continuous on $G$, so $\bar\Lambda$ is compact and $\bar\sigma(\bar\Lambda)=1$.

We next check that $\bar\sigma$ satisfies the hypothesis of the theorem in $\theta_0^\perp$. By Lemma \ref{lem:iterated-beck}, $\bar\sigma(B(\phi,r))\leq(2A/c)\,r^{s_1-\epsilon}$ for all $\phi$ and $r>0$. If $W$ is a hyperplane of $\theta_0^\perp$, then $V=\langle\theta_0\rangle\oplus W$ is a hyperplane of $\R^n$, so by Lemma \ref{lem:iterated-inherit},
\[
\bar\sigma(W^{(r)})\leq\frac{\sigma(V^{(r)})}{\sigma(G)}\leq\frac{2C}{c}\,r^\kappa.
\]
Thus $\bar\sigma$ is $(s_1-\epsilon,\kappa,C')$-nonconcentrated on hyperplanes of $\theta_0^\perp$, with $C'=2\max\{A,C\}/c$ and the same exponent $\kappa$.

We now apply the inductive hypothesis at level $j-1$ in $\theta_0^\perp\cong\R^{n-1}$ to $Y$, $\bar\sigma$ and $\bar\Lambda$. Since $s_1-\epsilon\leq n-2$, the recursion \eqref{eq:iterated-exponent} for $(n-1,\,j-1)$ starts from $(\dim Y,\,s_1-\epsilon)$ and uses the exponents $\min\{s_1-\epsilon,n-2-i\}$, which differ from $s_{i+1}$ by at most $\epsilon$. By continuity and monotonicity of $\beta$, we obtain $\bar\theta_1,\dots,\bar\theta_j\in\bar\Lambda$ with
\[
\dim\pi_W(Y)\geq t_{j+1}-\omega(\epsilon),\qquad W:=\langle\bar\theta_1,\dots,\bar\theta_j\rangle^\perp\cap\theta_0^\perp,
\]
where $\omega(\epsilon)\to0$ as $\epsilon\to0$. By definition of $\bar\Lambda$, we may choose $\theta_1,\dots,\theta_j\in G\subset\Lambda\setminus\{\pm\theta_0\}$ with $p_{\theta_0}(\theta_i)=\bar\theta_i$. By Lemma \ref{lem:iterated-identity},
\[
\dim P_{\theta_0,\theta_1,\dots,\theta_j}(K)=\dim\pi_W(Y)\geq\beta_n^{(j)}(t,s)-\omega(\epsilon),
\]
and letting $\epsilon\to0$ completes the induction. 
\end{proof}

As for the first statement of Corollary \ref{introthm:nDOrthProjGeneral-j}, Theorem \ref{thm:iterated} extends to measures supported on a lower dimensional subspace.

\begin{corollary}\label{cor:iterated-subspace}
Let $1\leq m\leq n-1$, $0\leq j\leq m-1$, let $U\subset\R^n$ be an $(m+1)$-dimensional subspace, let $s\in(0,m]$, $\kappa>0$, $C\geq1$, and let $\sigma$ be a Borel probability measure on $\S^{n-1}$ with $\sigma(U)=1$ which is $(s,\kappa,C)$-nonconcentrated on $m$-planes. Then for every Borel set $K\subset\R^n$ and every Borel set $\Lambda\subset\S^{n-1}$ with $\sigma(\Lambda)=1$,
\[
\sup_{\theta_0,\dots,\theta_j\in\Lambda}\dim P_{\theta_0,\dots,\theta_j}(K)\geq\beta_{m+1}^{(j)}(\dim K,s).
\]
\end{corollary}

\begin{proof}
If $m=n-1$, then $U=\R^n$ and the statement is Theorem \ref{thm:iterated}, so let $1\leq m\leq n-2$. Replacing $\Lambda$ by $\Lambda\cap U$, we may assume $\Lambda\subset U$. As in the proof of Corollary \ref{introthm:nDOrthProjGeneral-j}, we may assume that $K$ is compact, and we fix $V\in\mathcal G(n,m+1)$ such that \eqref{eqn:MarstrandStep} and the conclusion of Claim \ref{cor:claim1} hold. Let $g=\Sigma\circ\pi_V$ and $\overline\sigma=g_\#\sigma$ be as there, so that $\overline\sigma$ is $(s,\kappa,C_V)$-nonconcentrated on $m$-planes of $V\cong\R^{m+1}$. Since $g$ is a homeomorphism from $U\cap\S^{n-1}$ onto $\S^m=V\cap\S^{n-1}$, the set $\overline\Lambda:=g(\Lambda)$ is Borel with $\overline\sigma(\overline\Lambda)=1$. For $\omega_0,\dots,\omega_j\in\S^m$, let $P^V_{\omega_0,\dots,\omega_j}:V\to V\cap\langle\omega_0,\dots,\omega_j\rangle^\perp$ denote orthogonal projection within $V$.

The first step of the recursion \eqref{eq:iterated-exponent} satisfies $\beta_{m+1}(\min\{t,m+1\},s)=\beta_{m+1}(t,s)$, and the remaining steps depend on $t$ only through $t_1$, so $\beta^{(j)}_{m+1}(\min\{t,m+1\},s)=\beta^{(j)}_{m+1}(t,s)$ for all $t\geq0$. Hence, applying Theorem \ref{thm:iterated} in $V\cong\R^{m+1}$ to $\pi_V(K)$, $\overline\sigma$ and $\overline\Lambda$, and using \eqref{eqn:MarstrandStep}, for every $\epsilon>0$ we find $\omega_0,\dots,\omega_j\in\overline\Lambda$ with
\[
\dim P^V_{\omega_0,\dots,\omega_j}(\pi_V(K))\geq\beta_{m+1}^{(j)}(\dim K,s)-\epsilon.
\]
Let $\theta_i:=g^{-1}(\omega_i)\in\Lambda$, so that $\omega_i=\overline{\theta_i}$.

It remains to compare the two projections, which is the analogue of Claim \ref{cor:claim2}. For $v\in V$ and each $i$, $\langle v,\theta_i\rangle=|\pi_V(\theta_i)|\langle v,\omega_i\rangle$ with $\pi_V(\theta_i)\neq0$, so
\[
Z:=V\cap\langle\omega_0,\dots,\omega_j\rangle^\perp=V\cap\langle\theta_0,\dots,\theta_j\rangle^\perp.
\]
Since $Z$ is contained in both $V$ and $\langle\theta_0,\dots,\theta_j\rangle^\perp$, we have $$\pi_Z=\pi_Z\circ\pi_V=\pi_Z\circ P_{\theta_0,\dots,\theta_j},$$ and $P^V_{\omega_0,\dots,\omega_j}=\pi_Z|_V$. Therefore, as $\pi_Z$ is Lipschitz,
\[
\dim P_{\theta_0,\dots,\theta_j}(K)\geq\dim\pi_Z\big(P_{\theta_0,\dots,\theta_j}(K)\big)=\dim P^V_{\omega_0,\dots,\omega_j}(\pi_V(K))\geq\beta_{m+1}^{(j)}(\dim K,s)-\epsilon,
\]
and letting $\epsilon\to0$ completes the proof.
\end{proof}

\begin{proof}[Proof of the second statement of Corollary \ref{introthm:nDOrthProjGeneral-j}]
Let $0<s<\dim\Lambda$, and let $\sigma$ be as in Definition \ref{def:nonconcentrated} with $\sigma(\Lambda)=1$. Then $\sigma(U)=1$ since $\Lambda\subset U$, and $s\leq m$ since $\Lambda\subset U\cap\S^{n-1}$. By Corollary \ref{cor:iterated-subspace}, $\sup_{\theta_0,\dots,\theta_j\in\Lambda}\dim P_{\theta_0,\dots,\theta_j}(K)\geq\beta_{m+1}^{(j)}(\dim K,s)$. Letting $s\nearrow\dim\Lambda$ and using the continuity of $\beta^{(j)}_{m+1}$ completes the proof.
\end{proof}

\begin{proof}[Proof of Corollary \ref{cor:orth-exceptional}]
Write $\beta:=\beta_{m+1}^{(j)}(\dim K,\dim\Lambda)$, and suppose for contradiction that $\dim(\Lambda\setminus E_\epsilon)<\dim\Lambda$. By continuity of $\beta^{(j)}_{m+1}$, we may choose $s$ with $\dim(\Lambda\setminus E_\epsilon)<s<\dim\Lambda$ and $\beta_{m+1}^{(j)}(\dim K,s)>\beta-\epsilon$. Let $\sigma$ be as in Definition \ref{def:nonconcentrated} with $\sigma(\Lambda)=1$, which is $(s,\kappa,C)$-nonconcentrated on $m$-planes for some $\kappa>0$ and $C\geq1$. Since $\mathcal H^s(\Lambda\setminus E_\epsilon)=0$ and $\sigma(B(\theta,r))\leq Cr^s$, the set $\Lambda\setminus E_\epsilon$ can be covered by balls $B(\theta_i,r_i)$ with $\sum_i\sigma(B(\theta_i,r_i))\leq C\sum_ir_i^s$ arbitrarily small. Hence there is a Borel set $N\supset\Lambda\setminus E_\epsilon$ with $\sigma(N)=0$, and $\Lambda':=\Lambda\setminus N$ is a Borel subset of $E_\epsilon$ with $\sigma(\Lambda')=1$. Since $\sigma(U)=1$ and $s\leq m$, Corollary \ref{cor:iterated-subspace} applied to $\Lambda'$ gives $\theta_0,\dots,\theta_j\in\Lambda'$ with $\dim P_{\theta_0,\dots,\theta_j}(K)>\beta-\epsilon$. As $\theta_0\in E_\epsilon$ and $\theta_1,\dots,\theta_j\in\Lambda$, this contradicts the definition of $E_\epsilon$.
\end{proof}

\section{Sharp Examples} \label{sec:sharpexamples}

In this section we show that Theorem \ref{introthm:nDOrthProj} is sharp, and deduce the sharpness of Corollary \ref{introthm:nDOrthProjGeneral-j}, of \eqref{intro:cholakequiveqn}, and of Theorem \ref{thm:intro radial nD}. The same construction, carried out at a single scale, shows that the discretized Theorem \ref{introthm:discretized-OP} is sharp; see Corollary \ref{cor:sharp-disc}. Throughout, $s\in(0,n-1]$ and $t\in(0,n]$, and ``non-concentrated" refers to Definition \ref{def:nonconcentrated}. 

\begin{definition}
We say that Theorem \ref{introthm:nDOrthProj} is \emph{sharp at $(t,s)$} if for every $\epsilon>0$ there exist a compact set $K\subset\R^n$ with $\dim K=t$ and a compact set $\Lambda\subset\S^{n-1}$ with $\dim\Lambda=s$ which is non-concentrated on hyperplanes, such that
\[
\sup_{\theta\in\Lambda}\dim P_\theta(K)\leq\beta_n(t,s)+\epsilon.
\]
If this holds with $\epsilon=0$, we say that Theorem \ref{introthm:nDOrthProj} is \emph{exactly sharp at $(t,s)$}. By Theorem \ref{introthm:nDOrthProj}, in that case $\sup_{\theta\in\Lambda}\dim P_\theta(K)=\beta_n(t,s)$.
\end{definition}

We will show that Theorem \ref{introthm:nDOrthProj} is sharp at every $(t,s)$, and exactly sharp unless $\beta_n(t,s)$ is attained only at an index $k\geq s$ in \eqref{intro:beta-definition} (see Theorem \ref{thm:sharp-cts} for the precise statement). 

The section is organized as follows. In Section \ref{sec:sharp-heuristic} we describe the construction heuristically, at a single scale. In Section \ref{sec:sharp-reductions} we reduce the problem, using the structure of $\beta_n$ and a fibration argument, to the construction of a single family of examples. In Section \ref{sec:sharp-lattice} we construct these examples from lattices and rational directions, deduce the sharpness of Theorem \ref{introthm:nDOrthProj}, and carry out the same construction at a single scale to show that Theorem \ref{introthm:discretized-OP} is sharp. Finally, in Section \ref{sec:sharp-radial} we transfer these examples to radial projections.

\subsection{Heuristic construction} \label{sec:sharp-heuristic}

Throughout this section, for $m \ge 2$ and $f \in \S^{m-1}$ we write $\Pi_f : \R^m \to f^\perp$ for the orthogonal projection within $\R^m$, for $N \in \mathbb{N}$ we let $G_N := N^{-1}\Z^m \cap [0,1]^m$, and we write $e_1, \dots, e_m$ for standard basis vectors of $\R^m$.

We begin by describing the mechanism behind our examples in its simplest form. Let $A_1, \dots, A_m \subset \R$ be compact sets of equal Hausdorff and upper box dimension with $\dim A_i = u/m$, and let
\[
  L = A_1 \times \cdots \times A_m .
\]
By the product inequality for Hausdorff dimension \cite[Chapter 8]{mattila_1995}, using that the $A_i$ have equal Hausdorff and upper box dimension, it follows that $\dim L = u$. Moreover, for each coordinate direction $f = e_j$,
\[
  \Pi_f(L) = A_1 \times \cdots \times \widehat{A_j} \times \cdots \times A_m,
  \qquad\text{so}\qquad
  \dim \Pi_f(L) \le \frac{(m-1)u}{m}.
\]
At a fixed scale $\delta$, the model for $L$ is the $\delta$-neighborhood of the grid $G_N$ with $N^m = \delta^{-u}$. Each line parallel to $e_j$ that meets $G_N$ does so in $N+1$ equally spaced points, forming an arithmetic progression with step $e_j/N$, and $\Pi_{e_j}$ collapses each such progression to a single point. Hence
\[
  |\Pi_{e_j}(G_N)| \approx \frac{|G_N|}{N} = N^{m-1} = \delta^{-\frac{(m-1)u}{m}},
\]
so the projection deletes exactly one coordinate's worth of dimension, namely $u/m$. This is exactly the endpoint $\beta_m(u, 0) = \beta_{m,0}(u,0) = \frac{(m-1)u}{m}$ of \eqref{intro:beta-definition}.

Since there are only $m$ coordinate directions, we next replace them by rational directions. We call $v \in \Z^m \setminus \{0\}$ \emph{primitive} if its entries have no common factor, so that $v$ is the shortest nonzero lattice vector on the line $\R v$, and we call $|v|_\infty$ its \emph{height}. The coordinate directions $e_j$ are the primitive vectors of height one, and there are only finitely many of them. To obtain a set of directions $F \subset \S^{m-1}$ of positive dimension, we instead use
\[
  \mathrm{Rat}(Q) := \{ v/|v| : v \in \Z^m \text{ primitive},\ |v|_\infty \le Q \},
\]
the directions of height at most $Q$. Along a primitive vector $v$, consecutive points of $N^{-1}\Z^m$ on a line parallel to $v$ differ by exactly $v/N$; that is, each fiber of $\Pi_{v/|v|}$ meets $G_N$ in an arithmetic progression with common difference $v/N$, a vector of length $|v|/N$. Such a progression is short, with $\lesssim N/|v|_\infty$ terms, and counting its first terms (those $x \in G_N$ with $x - v/N \notin [0,1]^m$) gives
\[
  |\Pi_{v/|v|}(G_N)| \lesssim |v|_\infty\, N^{m-1} \le Q N^{m-1}.
\]
Thus each such direction still collapses $G_N$, now by a factor of $\approx N/Q$ rather than $N$, while $|\mathrm{Rat}(Q)| \approx Q^m$ and $\mathrm{Rat}(Q)$ is well spread on the sphere. Choosing $N^m = \delta^{-u}$ and $Q^m = \delta^{-b}$ with $b < u$, so that $|G_N| = \delta^{-u}$ and $|\mathrm{Rat}(Q)| \approx \delta^{-b}$, gives
\[
  |\Pi_f(G_N)| \lesssim \delta^{-\frac{(m-1)u + b}{m}}, \qquad f \in \mathrm{Rat}(Q).
\]
For $b \in (0,1)$, Lemma~\ref{lem:beta-structure} shows that the minimum in \eqref{intro:beta-definition} is attained at $k = 0$ or $k = 1$; in the former case (the case of Theorem~\ref{thm:sharp-cts}(i) with $\lfloor s \rfloor = 0$),
\[
  \beta_{m,0}(u, b) = u + \frac{-u + b}{m} = \frac{(m-1)u + b}{m},
\]
so this single-scale exponent is exactly $\beta_m(u,b)$, the bound of Theorem~\ref{introthm:nDOrthProj}, and it matches Theorem~\ref{thm:lattice}\ref{it:latc-proj}. Compared with the coordinate directions, each direction loses $b/m$, and in exchange the set of directions has dimension $b$; the case $b = 0$ recovers the product example above. Theorem~\ref{thm:lattice} is a continuum version of this single-scale picture, obtained by gluing such grids together along a rapidly increasing sequence of scales.

It remains to pass from directions $F \subset \S^{m-1}$ to directions $\Lambda \subset \S^{n-1}$ in a higher dimensional space. Fix $0 \le k \le n-2$, set $m := n-k$, and write $x = (x', x'') \in \R^k \times \R^m$. The guiding observation is that thickening a set by full cubes in the first $k$ coordinates allows one to tilt the directions into those coordinates for free.

Again we begin with the coordinate directions. Let $L = A_1 \times \cdots \times A_m$ be as above and set $K := [0,1]^k \times L$, so that $\dim K = k + u$. For $1 \le j \le m$, consider directions of the form
\[
  \theta = \frac{(w, e_j)}{|(w, e_j)|}, \qquad w \in [-1,1]^k,
\]
which lie in $\mathrm{span}(\R^k, e_j)$. The line through $x$ in direction $\theta$ moves the $j$-th coordinate of $x''$ and shears the first $k$ coordinates, but leaves the remaining coordinates of $x''$ fixed. Since $[0,1]^k$ is already full, the shear costs nothing, and $P_\theta(K)$ is, up to a bilipschitz map, contained in $[-2n,2n]^k \times \Pi_{e_j}(L)$. Hence
\[
  \dim P_\theta(K) \le k + \frac{(m-1)u}{m},
\]
while these directions form $m$ spherical caps of dimension $k$. In other words, the $k$ extra coordinates add $k$ to the dimension of $K$, to the dimension of the set of directions, and to the dimension of every projection.

The same holds with $e_j$ replaced by any $f \in \S^{m-1}$. Define
\[
  \Theta : [-1,1]^k \times \S^{m-1} \to \S^{n-1}, \qquad \Theta(w,f) := \frac{(w,f)}{|(w,f)|},
\]
which is bilipschitz onto its image. For $\theta = \Theta(w,f)$, the projection $P_\theta(K)$ is bilipschitz equivalent to a subset of $[-2n,2n]^k \times \Pi_f(L)$ (Lemma~\ref{lem:fibration}). At a single scale, with $K_\delta = [0,1]^k \times G_N$ and $\Lambda_\delta = \Theta(W \times \mathrm{Rat}(Q))$ for a $\delta$-net $W \subset [-1,1]^k$, this gives
\[
  |P_\theta(K_\delta)|_\delta \lesssim \delta^{-k}\, Q N^{m-1} = \delta^{-k - \frac{(m-1)u + b}{m}}, \qquad \theta \in \Lambda_\delta,
\]
with $|K_\delta|_\delta \approx \delta^{-(k+u)}$ and $|\Lambda_\delta|_\delta \approx \delta^{-(k+b)}$. Writing $t = k + u$ and $s = k + b$, the exponent is
\[
  k + \frac{(m-1)u + b}{m} = t - \frac{t - k - (s-k)}{n-k} = \beta_{n,k}(t,s),
\]
which is $\beta_n(t,s)$ whenever the minimum in \eqref{intro:beta-definition} is attained at $k = \lfloor s \rfloor$. Taking $W$ to be a Cantor set of dimension $a < k$ instead of a full cube gives $s = a + b$ with the same bound on the projections; this is used in Theorem~\ref{thm:sharp-cts}(ii). Finally, since the factors $W$ and $F$ are each non-concentrated, so is $\Lambda = \Theta(W \times F)$ (Lemma~\ref{lem:fibered-nonconc}).

The computation above takes place at a single scale $\delta$, and it is compared with $\beta_n(t,s)$ only in the case where the minimum in \eqref{intro:beta-definition} is attained at $k = \lfloor s\rfloor$. Turning it into a proof of the sharpness of Theorem~\ref{introthm:nDOrthProj} therefore requires four further ingredients, which Section~\ref{sec:sharp-lattice} carries out.

The most basic of these is that the construction must work at all scales simultaneously. The bound on $|P_\theta(K_\delta)|_\delta$ is an upper bound, so for the projections it suffices to have it along a sequence of scales $\delta_j \to 0$, since this bounds the lower box dimension of $P_\theta(K)$, and hence its Hausdorff dimension. The lower bounds $\dim L \ge u$ and $\dim F \ge b$, and the non-concentration of $F$, must instead hold at every scale. In Theorem~\ref{thm:lattice} we therefore choose heights $Q_1 < Q_2 < \cdots$ growing so fast (see (\ref{eq:growth})) that every quantity depending only on the stages before $j$ is at most $\delta_j^{-o(1)}$. We then build $L$ by placing a copy of the grid $G_{N_j}$ inside each $\delta_{j-1}$-ball of the previous stage, and $F$ by placing the points of $\Rat(Q_j)$ inside each $\delta_{j-1}$-cap of the previous stage, as in a construction of Jarn\'ik type \cite{Jarnik1931}. Every $f \in F$ is then within $\delta_j$ of a point of $\Rat(Q_j)$ for every $j$, so the count of first terms above applies to $f$ at every scale $\delta_j$, provided that it is stable under such perturbations; this is Lemma~\ref{lem:lattice-single}\ref{it:lat-proj}.

Working at all scales in turn requires Frostman bounds for $\Rat(Q)$ below scale $1/Q$, where $\Rat(Q)$ is not uniformly distributed. At scales $r \ge Q^{-1}$, a ball $B(f,r)$ contains $\approx r^{m-1}Q^m \le r^b |\Rat(Q)|$ points of $\Rat(Q)$, by counting primitive vectors in a cone. Below scale $1/Q$, however, the points of $\Rat(Q)$ nearest to $e_1$ are at distance $\approx 1/Q$ (for example $(Q,1,0,\dots,0)/|(Q,1,0,\dots,0)|$), while points of height $\approx Q$ have neighbours at distance $\approx Q^{-2}$. In this range we therefore use only that $\Rat(Q)$ is $\approx Q^{-2}$-separated, which gives $|\Rat(Q) \cap B(f,r)| \lesssim \max\{(rQ^2)^{m-1}, 1\}$. This is at most $r^b Q^m$ precisely for $r \ge Q^{-m/b}$, so $\Rat(Q)$ satisfies a $b$-dimensional Frostman bound exactly down to the scale $\delta_Q := Q^{-m/b}$, which is the reason for the choice $Q^m = \delta^{-b}$ above (Lemma~\ref{lem:lattice-single}\ref{it:lat-frost}). In the continuum construction the same count is made relative to each parent cap, and the losses from earlier stages give the $\epsilon$ in Theorem~\ref{thm:lattice}\ref{it:latc-frost}.

Similarly, the non-concentration of $\Rat(Q)$ on hyperplanes has a floor at $1/Q$. Indeed, the primitive vectors $v$ with $v_m = 0$ give $\approx Q^{m-1}$ points of $\Rat(Q)$ lying on the hyperplane $\{x_m = 0\}$, so $|\Rat(Q) \cap H^{(r)}| \gtrsim Q^{-1}|\Rat(Q)|$ for this $H$ and every $r > 0$. Thus the best possible single-scale bound has the form $|\Rat(Q)\cap H^{(r)}| \lesssim (r + Q^{-1})|\Rat(Q)|$, and since $Q^{-1} = \delta_Q^{b/m}$, this gives non-concentration with exponent $b/m$ on $[\delta_Q, 1]$ (Lemma~\ref{lem:lattice-single}\ref{it:lat-nonc}). In the continuum construction, the proportion of the children of a cap of radius $\delta_{j-1}$ that lie near a hyperplane has the floor $Q_j^{-1}/\delta_{j-1} \le Q_j^{-1/2}$ at each stage, and combining the stages gives the exponent $b/(4m)$ in Theorem~\ref{thm:lattice}\ref{it:latc-nonc}. Since Theorem~\ref{introthm:nDOrthProj} only requires some $\kappa > 0$, the value of this exponent plays no role.

Finally, the comparison with $\beta_n(t,s)$ determines whether the examples are exactly sharp or only sharp up to $\epsilon$. The construction produces the exponent $\beta_{n,k}(t,s)$, where $k$ is the number of full coordinates and $b = s - k \in (0,1)$ is the dimension of $F$; we need $b > 0$ for $F$, and hence $\Lambda$, to be non-concentrated. If $s \notin \Z$ and the minimum in \eqref{intro:beta-definition} is attained at $k = \lfloor s \rfloor$, this is exactly $\beta_n(t,s)$, and the $\epsilon$ in Theorem~\ref{thm:lattice}\ref{it:latc-frost} costs nothing, since $\dim F = b$ exactly. Otherwise $\beta_n(t,s) = \beta_{n,k}(t,s)$ with $k \ge s$, and the directions must have dimension $s \le k$. In that case we take $W$ of dimension $a = s - b < k$ as above, and $F$ of small dimension $b > 0$; the exponent becomes $\beta_{n,k}(t,s) + \frac{b}{n-k}$, and letting $b \to 0$ gives sharpness up to $\epsilon$ (Theorem~\ref{thm:sharp-cts}(ii)).

\subsection{Reductions} \label{sec:sharp-reductions}

We begin by recording the structure of $\beta_n$, which reduces matters to two values of $k$, and by disposing of the trivial regimes.

\begin{lemma}\label{lem:beta-structure}
Let $s<t$. Then $k\mapsto\beta_{n,k}(t,s)$ is nonincreasing on $\{0,\dots,\lfloor s\rfloor\}$ and nondecreasing on $\{\lceil s\rceil,\dots,n-1\}$. In particular,
\[
\beta_n(t,s)=\min\{\beta_{n,\lfloor s\rfloor}(t,s),\,\beta_{n,\lceil s\rceil}(t,s)\}.
\]
Moreover, $\beta_{n,n-1}(t,s)=n-1$, and if $t<k$ then $\beta_{n,k}(t,s)>t$.
\end{lemma}

\begin{proof}
For $k\leq s$ we have $\beta_{n,k}(t,s)=t-\frac{t-s}{n-k}$, which is nonincreasing in $k$ since $t>s$. For $k\geq s$ we have $\beta_{n,k}(t,s)=t-h(k)$ with $h(k)=\frac{t-k}{n-k}$, and $h'(k)=\frac{t-n}{(n-k)^2}\leq0$, so $\beta_{n,k}$ is nondecreasing. Since $s<t$ we have $\beta_{n,k}(t,s)\leq t$ for $k\le \lfloor s\rfloor$, so the minimum in \eqref{intro:beta-definition} is attained at $\lfloor s\rfloor$ or $\lceil s\rceil$. The identity $\beta_{n,n-1}(t,s)=n-1+\max\{s-(n-1),0\}=n-1$ uses $s\leq n-1$, and for $t<k$ we have $\beta_{n,k}(t,s)\geq t+\frac{k-t}{n-k}>t$.
\end{proof}

Lemma \ref{lem:beta-structure} has a direct interpretation in terms of Section \ref{sec:sharp-heuristic}, where $k$ is the number of full coordinates and $m=n-k$. Writing $t=k+u$, for $k\leq s$ we have $s=k+b$ with $b=s-k$, and
\[
\beta_{n,k}(t,s)=k+\frac{(m-1)u+b}{m},
\]
which is the exponent of the construction with $k$ full coordinates and a $b$-dimensional set $F$ of rational directions. For $k\geq s$ we instead have $\beta_{n,k}(t,s)=k+\frac{(m-1)u}{m}$, which is the exponent of the coordinate directions $e_j$ with $k$ full coordinates, that is, the case $b=0$. Lemma \ref{lem:beta-structure} therefore says that the number of full coordinates should be as close to $s$ as possible: either $k=\lfloor s\rfloor$ with $b=s-\lfloor s\rfloor$, or $k=\lceil s\rceil$, where the exponent is that of the case $b=0$. In particular, in the single-scale computation of Section \ref{sec:sharp-heuristic}, where $s=b\in(0,1)$ and $m$ plays the role of $n$, the exponent $\frac{(m-1)u+b}{m}$ is $\beta_{m,0}(u,b)$.

\begin{lemma}\label{lem:trivial}
\begin{enumerate}[label=(\roman*)]
\item For every $s\in(0,n-1]$ there is a compact set $\Lambda\subset\S^{n-1}$ with $\dim\Lambda=s$ which is non-concentrated on hyperplanes.
\item Theorem \ref{introthm:nDOrthProj} is exactly sharp at $(t,s)$ whenever $t\leq s$ or $\beta_n(t,s)=n-1$.
\end{enumerate}
\end{lemma}

\begin{proof}
(i) For $1\leq i\leq n-1$, let $W_i\subset[0,1]$ be a self-similar Cantor set of dimension $s/(n-1)$ (or $W_i=[0,1]$ if $s=n-1$), with natural measure $\mu_{W_i}$, so that
\[
\mu_{W_i}(I)\lesssim|I|^{\frac{s}{n-1}}\qquad\text{for every interval }I\subset\R.
\]
Let $W:=W_1\times\cdots\times W_{n-1}\subset[0,1]^{n-1}$ and $\nu:=\mu_{W_1}\times\cdots\times\mu_{W_{n-1}}$, a measure on $W$. One should think of $W$ as the set $W$ of Section \ref{sec:sharp-heuristic}: it is the product of Cantor sets used in the proof of Proposition \ref{prop:sharp-family}, with $k=n-1$ and $a=s$. Let
\[
\Psi:[0,1]^{n-1}\to\S^{n-1},\qquad\Psi(w):=\frac{(w,1)}{|(w,1)|},
\]
which is bilipschitz onto its image. We take
\[
\Lambda:=\Psi(W),\qquad\sigma:=\Psi_\#\nu.
\]
This is the fibred construction of Section \ref{sec:sharp-heuristic} in the extreme case $k=n-1$, $m=1$, with the single direction $f=1$; that is, $\Psi(w)=\Theta(w,1)$.
Then $\dim\Lambda=\dim W=s$ and $\nu(B(w,r))\lesssim r^{s}$, so $\sigma$ satisfies the Frostman condition with exponent $s$.

It remains to verify the hyperplane condition, which we do by the same two-case argument as in Lemma \ref{lem:fibered-nonconc} below. Let $\Sigma=v^\perp$ with $v=(v',v_n)\in\R^{n-1}\times\R$ and $|v|=1$; since the condition is trivial for $r\gtrsim1$, we may assume $r<(4\sqrt n)^{-1}$. If $\Psi(w)\in\Sigma^{(r)}$, then
\[
|\langle w,v'\rangle+v_n|\leq\sqrt n\,r.
\]
If $|v'|<(2\sqrt n)^{-1}$, then
\[
|\langle w,v'\rangle|\leq\sqrt{n-1}\,|v'|<\tfrac12\qquad\text{and}\qquad|v_n|\geq\big(1-\tfrac1{4n}\big)^{1/2}>\tfrac34,
\]
so $|\langle w,v'\rangle+v_n|>\frac14>\sqrt n\,r$, and hence $\Psi^{-1}(\Sigma^{(r)})=\emptyset$. Otherwise $|v'|\geq(2\sqrt n)^{-1}$, and we may choose $i$ with $|v_i'|\geq|v'|/\sqrt{n-1}\gtrsim1$. For fixed values of the coordinates $w_j$, $j\neq i$, the coordinate $w_i$ then lies in an interval of length $\lesssim r$, so by Fubini,
\[
\nu\big(\Psi^{-1}(\Sigma^{(r)})\big)\lesssim\sup_{|I|\lesssim r}\mu_{W_i}(I)\lesssim r^{\frac{s}{n-1}}.
\]
Hence $\sigma$ is $\big(s,\frac{s}{n-1},C\big)$-non-concentrated on hyperplanes for some $C=C(n,s)$.

(ii) If $t\leq s$, then $\beta_n(t,s)=t$, and $\dim P_\theta(K)\leq\dim K=t$ for every $K$ and every $\theta$. If $\beta_n(t,s)=n-1$, then $\dim P_\theta(K)\leq n-1$ trivially, since $P_\theta(K)\subset\theta^\perp$. In both cases, any compact set $K\subset\R^n$ with $\dim K=t$, together with $\Lambda$ from (i), is an exactly sharp pair.
\end{proof}

By Lemmas \ref{lem:beta-structure} and \ref{lem:trivial}, it remains to treat $s<t$ and $\beta_n(t,s)<n-1$, in which case $\beta_n(t,s)=\beta_{n,k}(t,s)$ for some $k\in\{\lfloor s\rfloor,\lceil s\rceil\}$ with $k\leq\min\{t,n-2\}$. In particular $m=n-k\geq2$ and $u=t-k\in[0,m]$, so the construction of Section \ref{sec:sharp-heuristic} applies with this number $k$ of full coordinates.

To treat the remaining cases, we reduce to a lower-dimensional problem by the fibration argument of Section \ref{sec:sharp-heuristic}. Fix $0\leq k\leq n-2$, and let $m=n-k$, $x=(x',x'')$ and $\Theta$ be as in Section \ref{sec:sharp-heuristic}. (When $k=0$, $\Theta$ is the identity of $\S^{n-1}$.) The map $\Theta$ is a smooth injection whose inverse $\theta\mapsto(\theta'/|\theta''|,\theta''/|\theta''|)$ is smooth on $\{|\theta''|\geq(k+1)^{-1/2}\}$, so $\Theta$ is bilipschitz onto its image with a constant depending only on $n$.

In Section \ref{sec:sharp-heuristic} we observed, for the coordinate directions $\theta=\Theta(w,e_j)$, that projecting $K=[0,1]^k\times L$ along $\theta$ only sees the projection of $L$ along $e_j$, because the shear into the first $k$ coordinates costs nothing. The next lemma proves this for every $f\in\S^{m-1}$ in place of $e_j$.

\begin{lemma}\label{lem:fibration}
There is $C=C(n)$ such that the following holds. Let $L\subset[0,1]^m$, $K:=[0,1]^k\times L$, and $\theta=\Theta(w,f)$ with $(w,f)\in[-1,1]^k\times\S^{m-1}$. Then $P_\theta(K)$ is $C$-bilipschitz equivalent to a subset of $[-2n,2n]^k\times\Pi_f(L)$. Consequently,
\[
\dim P_\theta(K)\leq k+\dim\Pi_f(L)\quad\text{ and }\quad |P_\theta(K^{(\delta)})|_\delta\leq C\delta^{-k}|\Pi_f(L^{(\delta)})|_\delta\quad(0<\delta\le1).
\]
\end{lemma}

\begin{proof}
Define the linear map $A=A_{w,f}:\R^n\to\R^k\times f^\perp$ by $A(x',x''):=(x'-\langle x'',f\rangle w,\ \Pi_fx'')$. If $A(x)=0$, then $x''=\lambda f$ and $x'=\lambda w$ for some $\lambda\in\R$, so $\ker A=\R\theta$. The two components of $A$ are the two effects of moving along $\theta$ described in Section \ref{sec:sharp-heuristic}: the first undoes the shear of the first $k$ coordinates, and the second is the projection of $L$ along $f$. Hence $A=\widetilde A\circ P_\theta$, where $\widetilde A:\theta^\perp\to\R^k\times f^\perp$ is a linear isomorphism (both spaces have dimension $n-1$). Since $(w,f)\mapsto\widetilde A_{w,f}$ is continuous on the compact set $[-1,1]^k\times\S^{m-1}$, $\|\widetilde A\|$ and $\|\widetilde A^{-1}\|$ are bounded by a constant $C(n)$. Finally, $A(K)\subset[-2n,2n]^k\times\Pi_f(L)$ because $|\langle x'',f\rangle w|_\infty\leq|x''|\leq\sqrt m$ for $x''\in[0,1]^m$ and $w\in[-1,1]^k$. The dimension bound follows from the product formula $\dim([-2n,2n]^k\times\Pi_f(L))=k+\dim\Pi_f(L)$, which holds because the cube has equal Hausdorff and upper box dimension, and the covering bound from the same inclusion applied to $K^{(\delta)}\subset[0,1]^{k,(\delta)}\times L^{(\delta)}$.
\end{proof}

It remains to check that fibred direction sets inherit the non-concentration hypothesis from their factors; this is the last assertion of Section \ref{sec:sharp-heuristic}. In our application, $\lambda$ will be the natural measure on the set $W$ of Section \ref{sec:sharp-heuristic}, either a full cube or a product of Cantor sets, and $\sigma_F$ the measure on the set $F$ of rational directions from Theorem \ref{thm:lattice}.

\begin{lemma}\label{lem:fibered-nonconc}
Let $a\in[0,k]$, $b\in(0,1]$, $\kappa_1,\kappa_2\in(0,1]$ and $C\geq1$. Let $\lambda$ be a Borel probability measure on $[-1,1]^k$ and $\sigma_F$ a Borel probability measure on $\S^{m-1}$ such that for all $r>0$:
\begin{itemize}
\item $\lambda(B(w,r))\leq Cr^a$ for $w\in\R^k$, and $\lambda(S)\leq Cr^{\kappa_1}$ for every slab $S\subset\R^k$ of width $r$ (vacuous if $k=0$);
\item $\sigma_F(B(f,r))\leq Cr^b$ for $f\in\S^{m-1}$, and $\sigma_F(H^{(r)})\leq Cr^{\kappa_2}$ for every hyperplane $H\subset\R^m$ through the origin.
\end{itemize}
Then $\sigma:=\Theta_\#(\lambda\times\sigma_F)$ is $(a+b,\kappa,C')$-non-concentrated on hyperplanes, with $\kappa:=\min\{\kappa_1,\kappa_2\}/2$ and $C'=C'(n,C)$. 
\end{lemma}

\begin{proof}
The Frostman bound follows since $\Theta$ is bilipschitz and $B((w,f),r)\subset B(w,r)\times B(f,r)$. Let $\Sigma=v^\perp$ with $v=(v',v'')$, $|v|=1$, and let $r\leq 1/4$. If $\Theta(w,f)\in\Sigma^{(r)}$, then
\[
|\langle w,v'\rangle+\langle f,v''\rangle|\leq r|(w,f)|\leq\sqrt{k+1}\,r.
\]
The two cases below correspond to the two factors: if the normal $v$ has a substantial component in the first $k$ coordinates, the condition constrains $w$ to a slab, and otherwise it constrains $f$ to a neighborhood of a hyperplane in $\R^m$. If $|v'|\geq r^{1/2}$, then for each fixed $f$ the point $w$ lies in a slab of width $\lesssim r/|v'|\leq r^{1/2}$, which has $\lambda$-measure $\lesssim r^{\kappa_1/2}$; by Fubini, $\sigma(\Sigma^{(r)})\lesssim r^{\kappa_1/2}$. If $|v'|<r^{1/2}$, then $|v''|\geq1/2$ and $|\langle f,v''\rangle|\lesssim r^{1/2}$, so $f$ lies in the $Cr^{1/2}$-neighborhood of the hyperplane $(v'')^\perp\subset\R^m$, which has $\sigma_F$-measure $\lesssim r^{\kappa_2/2}$. (If $k=0$, only the second case occurs.)
\end{proof}

\subsection{Orthogonal Projections} \label{sec:sharp-lattice}

We now carry out the single-scale computation of Section \ref{sec:sharp-heuristic} rigorously. Recall from there the grid $G_N=N^{-1}\Z^m\cap[0,1]^m$, the projections $\Pi_f$, and the set $\Rat(Q)\subset\S^{m-1}$ of directions of primitive vectors of height at most $Q$. The basic mechanism is that the projection of the grid $G_N$ in a rational direction $v/|v|$ of height $|v|_\infty\leq Q$ has only $\lesssim QN^{m-1}$ points, much fewer than $N^m$, while the set $\Rat(Q)$ of all such directions is well spread on the sphere. The following theorem is a continuum version of this mechanism. Its proof combines single-scale lattice point estimates with a construction of Jarn\'ik type, as outlined at the end of Section \ref{sec:sharp-heuristic}.

\begin{theorem}[Lattice examples]\label{thm:lattice}
Let $m\geq2$, $b\in(0,1)$ and $u\in[0,m]$. There exist a compact set $L\subset[0,1]^m$ with $\dim L=u$, a compact set $F\subset\S^{m-1}$ with $\dim F=b$, and a Borel probability measure $\sigma_F$ on $F$ such that:
\begin{enumerate}[label=(\alph*)]
\item\label{it:latc-frost} for every $\epsilon>0$, $\sigma_F(B(f,r))\leq C_\epsilon r^{b-\epsilon}$ for all $f\in\S^{m-1}$ and $r>0$;
\item\label{it:latc-nonc} $\sigma_F(H^{(r)})\leq Cr^{b/(4m)}$ for all hyperplanes $H\subset\R^m$ through $0$ and $r>0$;
\item\label{it:latc-proj} $\dim\Pi_f(L)\leq\frac{(m-1)u+b}{m}$ for every $f\in F$.
\end{enumerate}
\end{theorem}

Here \ref{it:latc-proj} is the continuum form of the bound $|\Pi_f(G_N)|\lesssim QN^{m-1}$ from Section \ref{sec:sharp-heuristic}, while \ref{it:latc-frost} and \ref{it:latc-nonc} are the Frostman and non-concentration bounds discussed at the end of that section.

We first prove Theorem \ref{thm:lattice}, beginning with lattice point estimates at a single scale. We use two standard facts about lattice points. First, if $v,v'\in\Z^m$ are primitive and not parallel, then $v\wedge v'$ is a nonzero integer bivector, so
\begin{equation}\label{eq:rat-sep}
\Big|\frac{v}{|v|}-\frac{v'}{|v'|}\Big|\geq\frac{|v\wedge v'|}{|v||v'|}\geq\frac{1}{|v||v'|}.
\end{equation}
Second, $|\Z^m\cap S|\leq\mathrm{vol}(S+[-\frac12,\frac12]^m)$ for every convex set $S$, and conversely, if $S$ is a convex cone segment $\{x:|x|\leq R,\ |x/|x|-f|\leq\rho\}$ with $\rho R\geq C_m$, then $S$ contains $\gtrsim_m\rho^{m-1}R^m$ primitive vectors (by Davenport's lattice point count \cite{Davenport1951} and M\"obius inversion). In particular $|\Rat(Q)|\approx Q^m$.

\begin{lemma}\label{lem:lattice-single}
Let $m\geq2$, $b\in(0,1)$, $Q\geq Q_0(m,b)$, and $\delta_Q:=Q^{-m/b}$, so that $Q^m=\delta_Q^{-b}$ as in the choice of scale in Section \ref{sec:sharp-heuristic}. Then $|\Rat(Q)|\approx Q^m$, and:
\begin{enumerate}[label=(\alph*)]
\item\label{it:lat-sep} $\Rat(Q)$ is $(mQ^2)^{-1}$-separated, hence $\delta_Q$-separated;
\item\label{it:lat-frost} $|\Rat(Q)\cap B(f,r)|\lesssim r^b|\Rat(Q)|$ for all $f\in\S^{m-1}$ and $r\in[\delta_Q,1]$;
\item\label{it:lat-nonc} $|\Rat(Q)\cap H^{(r)}|\lesssim r^{b/m}|\Rat(Q)|$ for all hyperplanes $H\subset\R^m$ through $0$ and $r\in[\delta_Q,1]$;
\item\label{it:lat-proj} for every $N\in\N$, every $f_0\in\Rat(Q)$, every $f\in\S^{m-1}$ with $|f-f_0|\leq\rho$ and every $\rho'\geq\rho$,
\[
|\Pi_f(G_N^{(\rho')})|_{\rho'}\lesssim QN^{m-1}.
\]
\end{enumerate}
All implicit constants depend only on $m$ and $b$.
\end{lemma}

In the language of Section \ref{sec:sharp-heuristic}, part \ref{it:lat-frost} is the Frostman bound down to $\delta_Q$, part \ref{it:lat-nonc} is the hyperplane bound with the $1/Q$ floor, and part \ref{it:lat-proj} is the count of first terms, made stable under replacing $f_0$ by a nearby direction $f$ so that it can be used at all scales.

\begin{proof}
\ref{it:lat-sep} follows from \eqref{eq:rat-sep}, since $|v|\leq\sqrt mQ$, and $\delta_Q\leq(mQ^2)^{-1}$ for $Q$ large because $m/b>2$.

\ref{it:lat-frost} We consider three ranges of $r$. If $r<(2mQ^2)^{-1}$, then by \ref{it:lat-sep} the ball $B(f,r)$ contains at most one point, and $1\leq r^bQ^m$ since $r\geq\delta_Q$. If $(2mQ^2)^{-1}\leq r\leq Q^{-1}$, then by \ref{it:lat-sep} and a packing argument $|\Rat(Q)\cap B(f,r)|\lesssim(rQ^2)^{m-1}$, and $(rQ^2)^{m-1}\leq r^bQ^m$ is equivalent to $r^{m-1-b}\leq Q^{2-m}$, which holds since $r\leq Q^{-1}$ and $m-1-b\geq m-2$. If $r\geq Q^{-1}$, every primitive $v$ with $v/|v|\in B(f,r)$ lies in the convex cylinder $\{x:0\leq\langle x,f\rangle\leq\sqrt mQ,\ |x-\langle x,f\rangle f|\leq r\sqrt mQ\}$, so the count is $\lesssim Q(rQ+1)^{m-1}\lesssim r^{m-1}Q^m\leq r^bQ^m$.

\ref{it:lat-nonc} Let $H=\nu^\perp$. If $v/|v|\in H^{(r)}$, then $|\langle v,\nu\rangle|\leq r\sqrt mQ$, so $v$ lies in the convex set $\{x\in[-Q,Q]^m:|\langle x,\nu\rangle|\leq r\sqrt mQ\}$. Hence the count is $\lesssim(rQ+1)Q^{m-1}\lesssim(r+Q^{-1})|\Rat(Q)|$, and $Q^{-1}=\delta_Q^{b/m}\leq r^{b/m}$.

\ref{it:lat-proj} Write $f_0=v/|v|$ with $v$ primitive and $|v|_\infty\leq Q$. The fibers of $\Pi_{f_0}$ restricted to $N^{-1}\Z^m$ are the lines $x+\R v$, and each such line meets $G_N$ in an arithmetic progression with step $v/N$. Thus, as in Section \ref{sec:sharp-heuristic}, $|\Pi_{f_0}(G_N)|$ is at most the number of first terms of these progressions, that is, of $x\in G_N$ with $x-v/N\notin[0,1]^m$, which is at most $\sum_i|v_i|(N+1)^{m-1}\leq mQ(N+1)^{m-1}$. For $y\in[0,1]^m$ we have $|\Pi_fy-\Pi_{f_0}y|\leq2|f-f_0||y|\leq2\sqrt m\rho$ (viewing both projections as maps into $\R^m$), so $\Pi_f(G_N^{(\rho')})$ is contained in the $3\sqrt m\rho'$-neighborhood of $\Pi_{f_0}(G_N)$, and the claim follows.
\end{proof}

We now deduce the continuum examples of Theorem \ref{thm:lattice} from Lemma \ref{lem:lattice-single}, using rational approximation along a rapidly increasing sequence of heights, as described at the end of Section \ref{sec:sharp-heuristic}.

\begin{proof}[Proof of Theorem \ref{thm:lattice}]
If $u=0$, take $L$ to be a point; if $u=m$, take $L=[0,1]^m$; in both cases \ref{it:latc-proj} is trivial. So let $0<u<m$. We construct $F$ and $\sigma_F$ first, since they do not depend on $u$.

We first fix the parameters. Choose integers $Q_1<Q_2<\cdots$ and set $\delta_j:=\delta_{Q_j}=Q_j^{-m/b}$, $\delta_0:=1$, subject to the growth condition
\begin{equation}\label{eq:growth}
Q_j\geq\delta_{j-1}^{-j}\qquad(j\geq2),
\end{equation}
and $Q_1$ large. In particular $\delta_{j-1}Q_j\geq Q_j^{1/2}$ for $j\geq2$, and every quantity depending only on stages $<j$ is at most $\delta_j^{-o(1)}$ as $j\to\infty$. Let $N_j:=\lceil\delta_j^{-u/m}\rceil$. Thus $(\delta_j,N_j,Q_j)$ is the triple $(\delta,N,Q)$ of Section \ref{sec:sharp-heuristic} at the $j$-th scale, with $N_j^m\approx\delta_j^{-u}$ and $Q_j^m=\delta_j^{-b}$.

Next we construct $F$. Let $F_0:=\S^{m-1}$. Given $F_{j-1}$, a disjoint union of closed caps of radius $\delta_{j-1}$, let $F_j$ be the union of the caps $\overline B(f_0,\delta_j)\cap\S^{m-1}$ with $f_0\in\Rat(Q_j)$ and $\overline B(f_0,\delta_j)$ contained in (the middle half of) a cap of $F_{j-1}$. By Lemma \ref{lem:lattice-single}\ref{it:lat-sep} these caps are disjoint. By the lower lattice point count (applicable since $\delta_{j-1}Q_j\geq Q_j^{1/2}$), each cap of $F_{j-1}$ contains $c_j\approx\delta_{j-1}^{m-1}Q_j^m$ caps of $F_j$; by refining, we may assume the number is the same for every parent. Let $F:=\bigcap_jF_j$, and let $\sigma_F$ be the measure which gives each cap of $F_j$ mass $M_j^{-1}:=\prod_{i\leq j}c_i^{-1}$.

We now verify the Frostman bound \ref{it:latc-frost}. Let $r\in[\delta_j,\delta_{j-1}]$ and $f\in\S^{m-1}$. Since caps of $F_{j-1}$ are $(mQ_{j-1}^2)^{-1}$-separated and $\delta_{j-1}\ll(mQ_{j-1}^2)^{-1}$, the ball $B(f,r)$ meets at most one cap of $F_{j-1}$. The number of caps of $F_j$ meeting $B(f,r)$ is therefore at most $|\Rat(Q_j)\cap B(f,2r)|$, which we bound as in the proof of Lemma \ref{lem:lattice-single}\ref{it:lat-frost}, but now relative to the parent cap. If $r\geq Q_j^{-1}$, the count is $\lesssim r^{m-1}Q_j^m$, so $\sigma_F(B(f,r))\lesssim(r/\delta_{j-1})^{m-1}M_{j-1}^{-1}\leq(r/\delta_{j-1})^bM_{j-1}^{-1}$. If instead $(2mQ_j^2)^{-1}\leq r\leq Q_j^{-1}$, the count is $\lesssim(rQ_j^2)^{m-1}\leq r^bQ_j^m\cdot Q_j^{b-1}$, and if $\delta_j\leq r<(2mQ_j^2)^{-1}$, the count is $\leq1\leq r^bQ_j^m$.
In the last two cases $\sigma_F(B(f,r))\lesssim r^bQ_j^m/M_j\approx r^b/(\delta_{j-1}^{m-1}M_{j-1})$. Inductively, $M_{j-1}^{-1}\leq C_\epsilon\delta_{j-1}^{b-\epsilon}$; by \eqref{eq:growth} the factor $(\delta_{j-1}^{m-1}M_{j-1})^{-1}$ is at most $r^{-\epsilon}$ for $r\leq Q_j^{-1}$ once $j$ is large. In all cases $\sigma_F(B(f,r))\leq C_\epsilon r^{b-\epsilon}$. In particular $\dim F\geq b$. Conversely, $F\subset F_j$ is covered by $M_j$ caps of radius $\delta_j$, and $\log M_j/\log(1/\delta_j)\to b$ by \eqref{eq:growth}, so $\dim F=b$.

Next we prove the non-concentration bound \ref{it:latc-nonc}. Heuristically, at each stage of the construction only a small proportion of the mass of each cap can lie near a given hyperplane, and these proportions multiply over the stages. To make this precise, for $j\geq1$ and $r>0$ let
\[
\mathrm{frac}_j(r):=\sup_{D,H}\frac{\#\{D'\subset D:\ D'\text{ a cap of }F_j\text{ with }D'\cap H^{(r)}\neq\emptyset\}}{c_j},
\]
where the supremum is over caps $D$ of $F_{j-1}$ and hyperplanes $H\subset\R^m$ through $0$. Thus $\mathrm{frac}_j(r)$ is the largest proportion of the caps of $F_j$ inside a single cap $D$ of $F_{j-1}$ that can meet $H^{(r)}$. Since $D$ contains exactly $c_j$ caps of $F_j$, each of mass $M_j^{-1}=c_j^{-1}\sigma_F(D)$, the caps of $F_j$ inside $D$ which meet $H^{(r)}$ satisfy
\begin{equation}\label{eq:frac-mass}
\sigma_F\Big(\bigcup\{D'\subset D:\ D'\text{ a cap of }F_j\text{ with }D'\cap H^{(r)}\neq\emptyset\}\Big)\leq\mathrm{frac}_j(r)\,\sigma_F(D).
\end{equation}
In particular $\sigma_F(D\cap H^{(r)})\leq\mathrm{frac}_j(r)\,\sigma_F(D)$.

We first bound $\mathrm{frac}_j(r)$ for $r\leq\delta_{j-1}$. Let $H=\nu^\perp$ and let $D$ be a cap of $F_{j-1}$. The caps of $F_j$ inside $D$ which meet $H^{(r)}$ correspond to primitive $v$ with $|v|_\infty\leq Q_j$ lying in the intersection of a cylinder of length $\sqrt mQ_j$ and radius $2\delta_{j-1}\sqrt mQ_j$ with the slab $\{|\langle x,\nu\rangle|\leq2r\sqrt mQ_j\}$. This set is convex, so their number is $\lesssim Q_j^{m-1}\delta_{j-1}^{m-2}(rQ_j+1)$. Dividing by $c_j\approx\delta_{j-1}^{m-1}Q_j^m$ gives
\[
\mathrm{frac}_j(r)\lesssim\min\Big\{1,\frac{r+Q_j^{-1}}{\delta_{j-1}}\Big\}.
\]
This is the $1/Q$ floor discussed in Section \ref{sec:sharp-heuristic}, now measured inside a single cap of radius $\delta_{j-1}$: the term $Q_j^{-1}/\delta_{j-1}$ does not decrease with $r$. Let $C_0$ be the implicit constant in this bound.

We now combine the stages. Let $r\in[\delta_j,\delta_{j-1}]$. A cap of $F_{j-1}$ which contains a cap of $F_j$ meeting $H^{(r)}$ meets $H^{(2\delta_{j-1})}$, and for each $i<j-1$ the cap of $F_i$ containing it then meets $H^{(2\delta_i)}$. Applying \eqref{eq:frac-mass} at each stage $i<j$ with $r=2\delta_i$, where $\mathrm{frac}_i(2\delta_i)\leq3C_0Q_i^{-1}\delta_{i-1}^{-1}\leq3C_0Q_i^{-1/2}$ by \eqref{eq:growth} (as $\delta_i\leq Q_i^{-1}$), we obtain that the caps of $F_{j-1}$ meeting $H^{(2\delta_{j-1})}$ have total mass at most $\prod_{i<j}3C_0Q_i^{-1/2}\leq Q_{j-1}^{-1/4}=\delta_{j-1}^{b/(4m)}$, provided $Q_1\geq(3C_0)^4$. Applying \eqref{eq:frac-mass} once more at stage $j$, we conclude that
\[
\sigma_F(H^{(r)})\lesssim\delta_{j-1}^{b/(4m)}\min\Big\{1,\frac{r+Q_j^{-1}}{\delta_{j-1}}\Big\}.
\]
If $r\geq Q_j^{-1}$, this is $\lesssim\delta_{j-1}^{b/(4m)}\min\{1,r/\delta_{j-1}\}\leq r^{b/(4m)}$. If $\delta_j\leq r<Q_j^{-1}$, it is $\lesssim\delta_{j-1}^{-1}Q_j^{-1}\leq Q_j^{-1/2}\leq r^{b/(2m)}$, since $r\geq\delta_j=Q_j^{-m/b}$. This proves \ref{it:latc-nonc}.

We now turn to the construction of $L$. Let $L_0:=[0,1]^m$ and let $L_j$ be the union of the closed balls $\overline B(x,\delta_j)$ with $x\in G_{N_j}$ and $\overline B(x,\delta_j)$ contained in a ball of $L_{j-1}$; set $L:=\bigcap_jL_j$. Thus, inside each ball of $L_{j-1}$, the set $L_j$ is the $\delta_j$-neighborhood of the grid $G_{N_j}$, which is the model for $L$ at the scale $\delta_j$ described in Section \ref{sec:sharp-heuristic}. Since $\delta_j\ll N_j^{-1}\ll\delta_{j-1}$ (as $u<m$ and by \eqref{eq:growth}), each ball of $L_{j-1}$ contains $\approx(\delta_{j-1}N_j)^m$ balls of $L_j$. These balls are $N_j^{-1}$-separated. Let $\mu_L$ be the natural measure, giving each ball of $L_j$ mass $m_j$, so $m_j\approx m_{j-1}(\delta_{j-1}N_j)^{-m}$. Now let $r\in[\delta_j,\delta_{j-1}]$. If $r\leq N_j^{-1}$, then $B(x,r)$ meets $\lesssim1$ balls of $L_j$, so $\mu_L(B(x,r))\lesssim m_j\approx m_{j-1}\delta_{j-1}^{-m}\delta_j^{u}\leq\delta_j^{u-\epsilon}\leq r^{u-\epsilon}$ for $j$ large, by \eqref{eq:growth}. If instead $N_j^{-1}\leq r\leq\delta_{j-1}$, then $B(x,r)$ meets $\lesssim1$ balls of $L_{j-1}$ and $\lesssim(rN_j)^m$ balls of $L_j$, so using the previous case at stage $j-1$,
\[
\mu_L(B(x,r))\lesssim(r/\delta_{j-1})^mm_{j-1}\leq(r/\delta_{j-1})^u\delta_{j-1}^{u-\epsilon}\leq r^{u-\epsilon}.
\]
Hence $\dim L\geq u$. Covering $L$ by the balls of $L_j$ and using \eqref{eq:growth} gives $\dim L\leq u$.

Finally, we prove \ref{it:latc-proj}. Let $f\in F$. For each $j$, $f\in F_j$, so $|f-f_0|\leq\delta_j$ for some $f_0\in\Rat(Q_j)$, and $L\subset L_j\subset G_{N_j}^{(\delta_j)}$. By Lemma \ref{lem:lattice-single}\ref{it:lat-proj} with $\rho=\rho'=\delta_j$,
\[
|\Pi_f(L)|_{\delta_j}\lesssim Q_jN_j^{m-1}\approx\delta_j^{-\frac bm-\frac{(m-1)u}m}.
\]
This is the single-scale bound of Section \ref{sec:sharp-heuristic} at the scale $\delta_j$, and hence $\dim\Pi_f(L)\leq\underline{\dim}_B\Pi_f(L)\leq\frac{(m-1)u+b}m$.
\end{proof}

Combining Theorem \ref{thm:lattice} with Lemmas \ref{lem:fibration} and \ref{lem:fibered-nonconc}, we obtain the continuum version of the construction of Section \ref{sec:sharp-heuristic}.

\begin{proposition}\label{prop:sharp-family}
Let $0\leq k\leq n-2$, $m:=n-k$, $t\in[k,n]$, $b\in(0,1)$, and $a\in[0,k]$ with $a>0$ if $k\geq1$. Set $s:=a+b$ and
\[
\gamma:=t-\frac{t-k-b}{n-k}.
\]
Then there are compact sets $K\subset\R^n$ with $\dim K=t$ and $\Lambda\subset\S^{n-1}$ with $\dim\Lambda=s$, non-concentrated on hyperplanes, such that $\dim P_\theta(K)\leq\gamma$ for every $\theta\in\Lambda$.
\end{proposition}

\begin{proof}
Let $m=n-k$ and $u=t-k\in[0,m]$, and let $L$, $F$, $\sigma_F$ be as in Theorem \ref{thm:lattice}. Let $W$ be a single point with $\lambda$ the Dirac mass if $k=0$; let $W:=[-1,1]^k$ with normalized Lebesgue measure $\lambda$ if $a=k\geq1$; and if $0<a<k$, let $W:=W_1\times\cdots\times W_k$, where each $W_i\subset[-1,1]$ is a self-similar Cantor set of dimension $a/k$ with natural measure $\mu_{W_i}$, and let $\lambda:=\mu_{W_1}\times\cdots\times\mu_{W_k}$. In all cases $\lambda$ is $a$-Frostman. Moreover, if $k\geq1$ then $\lambda(S)\lesssim r^{\kappa_1}$ for every slab $S\subset\R^k$ of width $r$, with $\kappa_1=1$ if $a=k$ and $\kappa_1=a/k$ if $a<k$. In the latter case, choose a coordinate $i$ in which the unit normal of $S$ has a component $\gtrsim1$; for fixed values of the other coordinates, $w_i$ lies in an interval of length $\lesssim r$, which has $\mu_{W_i}$-measure $\lesssim r^{a/k}$. Put
\[
K:=[0,1]^k\times L \quad \text{ and } \quad \Lambda:=\Theta(W\times F).
\]
Then $\dim K=k+u=t$. Since $W$ has equal Hausdorff and upper box dimension $a$ and $\Theta$ is bilipschitz, $\dim\Lambda=a+\dim F=s$. By Theorem \ref{thm:lattice}\ref{it:latc-frost},\ref{it:latc-nonc} and Lemma \ref{lem:fibered-nonconc}, for every $\epsilon>0$ the measure $\Theta_\#(\lambda\times\sigma_F)$ is $(s-\epsilon,\kappa,C_\epsilon)$-non-concentrated on hyperplanes, with $\kappa=\min\{\kappa_1,b/(4m)\}/2$ independent of $\epsilon$. So $\Lambda$ is non-concentrated on hyperplanes. Finally, for $\theta=\Theta(w,f)\in\Lambda$, Lemma \ref{lem:fibration} and Theorem \ref{thm:lattice}\ref{it:latc-proj} give
\[
\dim P_\theta(K)\leq k+\frac{(m-1)u+b}m
=\gamma,
\]
exactly as in the computation of Section \ref{sec:sharp-heuristic}.
\end{proof}

As in Section \ref{sec:sharp-heuristic}, $\gamma=\beta_{n,k}(t,a+b)$ when $a=k$; when $a<k$ the directions have dimension $s=a+b$ but the projections are no smaller. We can now prove the main result of this section. Part (i) is the case in which the minimum in \eqref{intro:beta-definition} is attained at $k=\lfloor s\rfloor$, where the heuristic of Section \ref{sec:sharp-heuristic} already gives the exact exponent, while part (ii) is the remaining case described at the end of Section \ref{sec:sharp-heuristic}.

\begin{theorem}\label{thm:sharp-cts}
Let $s<t$ with $\beta_n(t,s)<n-1$.
\begin{enumerate}[label=(\roman*)]
\item If $s\notin\Z$ and $\beta_n(t,s)=\beta_{n,\lfloor s\rfloor}(t,s)$, there are compact sets $K\subset\R^n$ with $\dim K=t$ and $\Lambda\subset\S^{n-1}$ with $\dim\Lambda=s$, non-concentrated on hyperplanes, such that $\sup_{\theta\in\Lambda}\dim P_\theta(K)=\beta_n(t,s)$.
\item Otherwise, for every $\epsilon>0$ there are such sets with $\sup_{\theta\in\Lambda}\dim P_\theta(K)\leq\beta_n(t,s)+\epsilon$.
\end{enumerate}
In particular, together with Lemma \ref{lem:trivial}, Theorem \ref{introthm:nDOrthProj} is sharp at every $(t,s)$, and exactly sharp at every $(t,s)$ with $t\leq s$, with $\beta_n(t,s)=n-1$, or with $s\notin\Z$ and $\beta_n(t,s)=\beta_{n,\lfloor s\rfloor}(t,s)$.
\end{theorem}

\begin{proof}
(i) Let $k=a=\lfloor s\rfloor$ and $b=s-\lfloor s\rfloor\in(0,1)$. Then $k\leq s<t$, and $k\leq n-2$ since $s<n-1$. Proposition \ref{prop:sharp-family} gives $K,\Lambda$ with $\sup_\theta\dim P_\theta(K)\leq t-\frac{t-k-(s-k)}{n-k}=\beta_{n,k}(t,s)=\beta_n(t,s)$, and equality holds by Theorem \ref{introthm:nDOrthProj}.

(ii) By Lemma \ref{lem:beta-structure}, $\beta_n(t,s)=\beta_{n,k}(t,s)$ for some $k\in\{\lfloor s\rfloor,\lceil s\rceil\}$ with $k\geq s$ (if $s\in\Z$, take $k=s$; otherwise we are in the case $\beta_n(t,s)=\beta_{n,\lceil s\rceil}(t,s)$). Moreover $k\leq n-2$, since $\beta_{n,n-1}(t,s)=n-1>\beta_n(t,s)$, and $k\leq t$, since otherwise $\beta_{n,k}(t,s)>t\geq\beta_n(t,s)$. Also $k\geq s>0$. Let $b\in(0,\min\{1,s\})$ with $\frac b{n-k}\leq\epsilon$ and $a:=s-b\in(0,k]$. Since $\max\{s-k,0\}=0$, we have $\beta_{n,k}(t,s)=t-\frac{t-k}{n-k}$, so Proposition \ref{prop:sharp-family} gives $K,\Lambda$ with
\[
\sup_{\theta\in\Lambda}\dim P_\theta(K)\leq t-\frac{t-k-b}{n-k}=\beta_n(t,s)+\frac b{n-k}\leq\beta_n(t,s)+\epsilon.\qedhere
\]
\end{proof}

The same construction, carried out at a single scale, shows that the discretized Theorem \ref{introthm:discretized-OP} is sharp; this is the computation of Section \ref{sec:sharp-heuristic} with $W$ and $F=\Rat(Q)$ finite. Combining Lemma \ref{lem:lattice-single} with Lemmas \ref{lem:fibration} and \ref{lem:fibered-nonconc-disc}, we obtain the discretized analogue of Proposition \ref{prop:sharp-family}.

\begin{lemma}\label{lem:fibered-nonconc-disc}
Let $a,b,\kappa_1,\kappa_2,C$ be as in Lemma \ref{lem:fibered-nonconc}, and let $\delta\in(0,1]$. Let $W\subset[-1,1]^k$ and $F\subset\S^{m-1}$ be finite $\delta$-separated sets whose normalized counting measures satisfy the hypotheses of Lemma \ref{lem:fibered-nonconc} for all $r\in[\delta,1]$. Then $\Lambda:=\Theta(W\times F)$ is a $(\delta,a+b,C')$-set, and
\[
|\Lambda\cap\Sigma^{(r)}|_\delta\leq C'r^{\kappa}|\Lambda|_\delta
\]
for all hyperplanes $\Sigma\subset\R^n$ through the origin and all $r\in[\delta,1]$, where $\kappa$ and $C'$ are as in Lemma \ref{lem:fibered-nonconc}.
\end{lemma}

\begin{proof}
The proof of Lemma \ref{lem:fibered-nonconc} applies verbatim, with $\lambda$ and $\sigma_F$ replaced by the normalized counting measures on $W$ and $F$ and with $r$ restricted to $[\delta,1]$. Since $\Theta$ is bilipschitz, $\Lambda$ is $\delta/C$-separated, so $|\Lambda|_\delta\approx|W||F|$, and $|(W\times F)\cap B(r)|\leq|W\cap B(r)|\,|F\cap B(r)|$.
\end{proof}

\begin{proposition}\label{prop:sharp-disc}
Let $0\leq k\leq n-2$, $m:=n-k$, $t\in[k,n]$, $b\in(0,1)$, and $a\in[0,k]$ with $a>0$ if $k\geq1$. Set $s:=a+b$ and
\[
\gamma:=t-\frac{t-k-b}{n-k}.
\]
There exist $\kappa>0$ and $C\geq1$, depending only on $n,a,b$, such that for arbitrarily small $\delta>0$ there are a $(\delta,t,C)$-set $E\subset\R^n$ which is a union of $\delta$-balls, and a $(\delta,s,C)$-set $\Lambda\subset\S^{n-1}$ with
\[
|\Lambda\cap\Sigma^{(r)}|_\delta\leq Cr^\kappa|\Lambda|_\delta\qquad\text{for all hyperplanes $\Sigma\ni 0$ and $r\in[\delta,1]$,}
\]
such that $|P_\theta(E)|_\delta\leq C\delta^{-\gamma}$ for every $\theta\in\Lambda$.
\end{proposition}

\begin{proof}
We realize the single-scale configuration of Section \ref{sec:sharp-heuristic}. Let $Q$ be large, $\delta:=\delta_Q=Q^{-m/b}$, and $F:=\Rat(Q)$. By Lemma \ref{lem:lattice-single}, $F$ is a $\delta$-separated $(\delta,b,C)$-set satisfying the hyperplane condition with exponent $\kappa_2=b/m$. Let $W\subset[-1,1]^k$ be a single point if $k=0$, a maximal $\delta$-separated subset of $[-1,1]^k$ (the $\delta$-net of Section \ref{sec:sharp-heuristic}) if $a=k$ (so $\kappa_1=1$), and, if $0<a<k$, the set $W=W_{1,\delta}\times\cdots\times W_{k,\delta}$, where $W_{i,\delta}$ is a maximal $\delta$-separated subset of the set $W_i$ from the proof of Proposition \ref{prop:sharp-family}. In the last case, $|W_{i,\delta}\cap I|\lesssim|I|^{a/k}|W_{i,\delta}|$ for intervals $|I|\geq\delta$. Hence $W$ is a $(\delta,a,C)$-set, and a slab of width $r$ meets $\lesssim r^{a/k}|W|$ points of $W$. Indeed, choose a coordinate $i$ in which the normal of the slab is $\gtrsim1$, and note that for fixed other coordinates $w_i$ lies in an interval of length $\lesssim r$. So $\kappa_1=a/k$. Let $\Lambda:=\Theta(W\times F)$, which is the set $\Lambda_\delta$ of Section \ref{sec:sharp-heuristic}. By Lemma \ref{lem:fibered-nonconc-disc}, $\Lambda$ is a $(\delta,s,C)$-set satisfying the hyperplane condition with $\kappa=\min\{\kappa_1,b/m\}/2$.

Let $u:=t-k$, let $N:=\lfloor\delta^{-u/m}\rfloor\leq\delta^{-1}$, so that $N^m\approx\delta^{-u}$, and let $E:=K_\delta^{(\delta)}$, where $K_\delta=[0,1]^k\times G_N$ is as in Section \ref{sec:sharp-heuristic}. Then $|E|_\delta\approx\delta^{-k}N^m\approx\delta^{-t}$, and we check the Frostman condition at $x\in\R^n$. If $r\geq1/N$, then $|E\cap B(x,r)|_\delta\lesssim(r/\delta)^k(rN)^m\lesssim r^{n}|E|_\delta\leq r^t|E|_\delta$. On the other hand, if $\delta\leq r\leq1/N$, then $|E\cap B(x,r)|_\delta\lesssim(r/\delta)^k\leq r^t|E|_\delta$, because $r^{k-t}\leq\delta^{k-t}\approx N^m$.
So $E$ is a $(\delta,t,C)$-set. For $\theta=\Theta(w,f)\in\Lambda$, Lemma \ref{lem:fibration} and Lemma \ref{lem:lattice-single}\ref{it:lat-proj} (with $\rho=0$, $\rho'=\delta$) give
\[
|P_\theta(E)|_\delta\lesssim\delta^{-k}|\Pi_f(G_N^{(\delta)})|_\delta\lesssim\delta^{-k}QN^{m-1}\lesssim\delta^{-k-\frac{(m-1)u+b}m}=\delta^{-\gamma},
\]
which is the bound on $|P_\theta(K_\delta)|_\delta$ from Section \ref{sec:sharp-heuristic}.
\end{proof}

As in the continuum case, this shows that the exponent in Theorem \ref{introthm:discretized-OP} is sharp.

\begin{corollary}\label{cor:sharp-disc}
The exponent $\beta_n(t,s)$ in Theorem \ref{introthm:discretized-OP} cannot be increased. More precisely, let $s<t$ with $\beta_n(t,s)<n-1$.
\begin{enumerate}[label=(\roman*)]
\item If $s\notin\Z$ and $\beta_n(t,s)=\beta_{n,\lfloor s\rfloor}(t,s)$, then Proposition \ref{prop:sharp-disc} with $k=a=\lfloor s\rfloor$ and $b=s-\lfloor s\rfloor$ gives examples with $\gamma=\beta_n(t,s)$.
\item Otherwise, let $k\in\{\lfloor s\rfloor,\lceil s\rceil\}$ with $k\geq s$ and $\beta_n(t,s)=\beta_{n,k}(t,s)$. Then for every $b\in(0,\min\{1,s\})$, Proposition \ref{prop:sharp-disc} with this $k$ and $a=s-b$ gives examples with $\gamma=\beta_n(t,s)+\frac{b}{n-k}$.
\end{enumerate}
\end{corollary}

\begin{proof}
The choice of parameters is the same as in the proof of Theorem \ref{thm:sharp-cts}, and we only recall the computation. In both cases $k\leq\min\{t,n-2\}$ by Lemma \ref{lem:beta-structure}. In (i), $k=\lfloor s\rfloor\leq n-2$ because $s<n-1$; if $k\geq1$ then $a=k>0$; and $\gamma=t-\frac{t-k-(s-k)}{n-k}=\beta_{n,k}(t,s)$. In (ii), $k\geq s>0$ so $k\geq1$; also $a=s-b\in(0,k]$, and since $\max\{s-k,0\}=0$ we have $\beta_{n,k}(t,s)=t-\frac{t-k}{n-k}$, so $\gamma=\beta_{n,k}(t,s)+\frac b{n-k}$.
\end{proof}

We conclude our discussion of orthogonal projections with two remarks. Firstly, if $s\in(n-2,n-1)$ and $s<t\leq2(n-1)-s$, then $\beta_n(t,s)=\frac{t+s}2=\beta_{n,n-2}(t,s)$. In this case Theorem \ref{thm:sharp-cts} applies with $k=n-2$ and $m=2$, and produces exactly sharp pairs. Here $\Lambda=\Theta([-1,1]^{n-2}\times F)$ with $F\subset\S^1$, which is the fibered structure of the examples of Cholak et al. \cite[Section 2]{cholak2026}, and Theorem \ref{thm:lattice} with $m=2$ is a planar sharp example for the exceptional set estimate of Orponen--Shmerkin and Ren--Wang  \cite{orponen2023projections,KWFurstenberg}; see also \cite{FraserdeOrellana}.

Secondly, we can deduce the sharpness of Corollary \ref{introthm:nDOrthProjGeneral-j}. Let $U\subset\R^n$ be an $(m+1)$-dimensional subspace. Placing the examples of Theorem \ref{thm:sharp-cts} (with $n$ replaced by $m+1$) inside $U$, we have $P_\theta(K)=P^U_\theta(K)$ for $\theta\in U$ and $K\subset U$. If $W\subset\R^n$ is an $m$-dimensional subspace, then $W^{(r)}\cap U\subset(\pi_UW)^{(r)}$ and $\pi_UW$ is contained in an $m$-dimensional subspace of $U$. So non-concentration on hyperplanes of $U$ implies non-concentration on $m$-planes of $\R^n$. Hence Corollary \ref{introthm:nDOrthProjGeneral-j} is sharp in the same sense for $j=0$, and \eqref{intro:cholakequiveqn} is exactly sharp, as shown in \cite{cholak2026}.

\subsection{Radial Projections} \label{sec:sharp-radial}

We now demonstrate the sharpness of Theorem \ref{thm:intro radial nD} using the sharpness of Theorem \ref{introthm:nDOrthProj}. It suffices to prove sharpness in the case $\dim X>n-2$ (if $\dim X\in(m-1,m]$ for some $1\leq m\leq n-2$, the sharp example takes $X,Y\subset\R^{m+1}$). 

Let $s\in(n-2,n-1)$ and $s<t\leq 2(n-1)-s$, so that $\beta_n(t,s)=\frac{t+s}{2}=\beta_{n,n-2}(t,s)$, and let $(K,\Lambda)$ be the pair given by Theorem \ref{thm:sharp-cts}(i) with $k=n-2$. Thus $K$ is compact, $\dim K=t$, $\dim\Lambda=s>n-2$, and $\sup_{\theta\in\Lambda}\dim P_\theta(K)=\beta_n(t,s)$. Letting $H:=\{x_n=0\}$, it follows that $\Lambda$ avoids $H$ in the sense that $\dim(\Lambda\setminus H)=\dim\Lambda$, as $\dim\Lambda>n-2$. Moreover, by fixing $\Lambda$ and translating $K$ by a vector $v$, we may assume without loss of generality that $K\subset\R^n\setminus H$. Indeed, since $P_\theta(K+v)=P_\theta(K)+P_\theta(v)$ for all $\theta\in\S^{n-1}$, it follows that
\[
\sup_{\theta\in\Lambda}\dim P_\theta(K+v)=\sup_{\theta\in\Lambda}\dim P_\theta(K)=\beta_n(\dim K,\dim\Lambda).
\]
Thus, there exists a projective transformation $F_H:\R^n\setminus H\to\R^n\setminus H$ such that
\[
\dim\pi_x(Y)=\dim P_{e(x)}(F_H(Y)),\qquad x\in H,\ Y\subset\R^n\setminus H,
\]
where the map $x\mapsto e(x)\in\S^{n-1}$ is locally bilipschitz. Take $X=e^{-1}(\Lambda\setminus H)\subset H$ and $Y=F_H^{-1}(K)$, noting that $\dim X=\dim(\Lambda\setminus H)>n-2$ and $\dim Y=\dim K$. Moreover, while $X$ is contained in the hyperplane $H$, we have $\dim(Y\setminus H)=\dim Y$. Since $\dim X>n-2$, $\beta_n(\dim Y,\dim X)=\min\{\dim Y,\frac{\dim X+\dim Y}2,n-1\}$, and it follows from Theorem \ref{thm:intro radial nD} that
\[
\beta_n(\dim Y,\dim X)\leq\sup_{x\in X}\dim\pi_x(Y)=\sup_{\theta\in\Lambda\setminus H}\dim P_\theta(K)\leq\beta_n(\dim Y,\dim X).
\]
Hence we have obtained sharp examples for Theorem \ref{thm:intro radial nD} whenever $\dim X<\dim Y\leq 2(n-1)-\dim X$. In the remaining ranges the bound is trivially sharp, since $\dim\pi_x(Y\setminus\{x\})\leq\min\{\dim Y,n-1\}$. Based on this projective transformation approach, it is reasonable to conjecture the following analogue of Corollary \ref{introthm:nDOrthProjGeneral-j}.

\begin{conjecture}\label{radial:conjecture}
Let $1\leq m\leq n-1$. Let $X,Y\subset\R^n$ be Borel sets with $\dim X>0$ such that for every $0<s'<\dim X$, $X$ supports a Borel probability measure $\mu$ with $\mu(B(x,r))\leq Cr^{s'}$ and $\mu(P^{(r)})\leq Cr^{\kappa}$ for all $x\in\R^n$, $r>0$ and all affine $(m-1)$-planes $P$ (for some $C,\kappa>0$ depending on $s'$). Suppose that for every $m$-plane $P$ containing $X$, $\dim(Y\setminus P)=\dim Y$. Then
\[
\sup_{x\in X}\dim\pi_x(Y\setminus\{x\})\geq\beta_{m+1}(\dim Y,\dim X).
\]
\end{conjecture}

The non-concentration hypothesis on $X$ is the radial counterpart of Definition \ref{def:nonconcentrated}. Transporting Remark \ref{rmk:hyperplane-counterexample} through the projective transformation above suggests that the qualitative assumption that $X$ is not contained in an $(m-1)$-plane does not suffice. Through carefully writing out the projective transformation, one can also verify that the sharpness of Theorem \ref{introthm:nDOrthProj} implies the sharpness of Conjecture \ref{radial:conjecture} when $m=n-1$. In particular, one needs to verify the concentration conditions on $X=e^{-1}(\Lambda\setminus H)$ and $Y=F_H^{-1}(K)$ given the corresponding condition on $\Lambda$ and an appropriate choice of $H$.

\bibliographystyle{abbrv}
\bibliography{ref}

\end{document}